\ifdefined\XeTeXversion\else\pdfoutput=1\fi
\documentclass[letterpaper,11pt]{article}
\usepackage[margin=1in]{geometry}
\usepackage{amsmath,amssymb,amsfonts,amsthm,mathtools}
\usepackage{microtype,xcolor,enumitem,booktabs,tabularx,array,longtable}
\usepackage{needspace,graphicx,float}
\usepackage{tikz}
\usetikzlibrary{arrows.meta,patterns,calc,positioning}
\mathtoolsset{showonlyrefs}
\usepackage[CJKbookmarks=true,
            bookmarksnumbered=true,
            bookmarksopen=true,
            colorlinks=true,
            citecolor=red,
            linkcolor=blue,
            anchorcolor=red,
            urlcolor=blue,
            pdfusetitle]{hyperref}

\newif\ifdraftlabels
\ifdefined\RGGReadingVersion
\draftlabelsfalse
\else
\draftlabelsfalse
\fi
\ifdraftlabels
\usepackage[inline]{showlabels}
\renewcommand{\RGGReadingVersion}[1]{\fbox{#1}}
\fi

\newtheorem{theorem}{Theorem}[section]
\newtheorem{lemma}[theorem]{Lemma}
\newtheorem{proposition}[theorem]{Proposition}

\newtheorem{definition}{Definition}[section]
\theoremstyle{definition}
\newtheorem{remark}{Remark}[section]
\theoremstyle{plain}
\numberwithin{equation}{section}
\numberwithin{figure}{section}

\newcommand{\E}{\mathbb{E}}
\renewcommand{\P}{\mathbb{P}}
\newcommand{\chg}[1]{#1}
\newcommand{\R}{\mathbb{R}}

\newcommand{\op}{\mathrm{op}}

\newcommand{\Tr}{\operatorname{tr}}

\newcommand{\Cov}{\operatorname{Cov}}
\newcommand{\Var}{\operatorname{Var}}
\newcommand{\gram}{\operatorname{gram}}

\newcommand{\1}{\mathbf{1}}
\newcommand{\id}{\mathrm{id}}

\newcommand{\ov}{\operatorname{ov}}

\DeclareMathOperator{\Unif}{Unif}

\DeclareMathOperator*{\argmax}{argmax}
\DeclareMathOperator*{\argmin}{argmin}
\allowdisplaybreaks[2]

\newcounter{rggalgorithm}[section]
\renewcommand{\therggalgorithm}{\thesection.\arabic{rggalgorithm}}
\newenvironment{rggalgorithm}[1]{%
 \par\medskip\noindent\begin{minipage}{\linewidth}
 \refstepcounter{rggalgorithm}\hrule\smallskip
 \noindent\textbf{Algorithm \therggalgorithm. #1}\par\smallskip
}{\par\smallskip\hrule\end{minipage}\par\medskip}

\definecolor{rggline}{RGB}{31,90,150}
\definecolor{rggfill}{RGB}{218,232,247}
\definecolor{rggimp}{RGB}{243,241,238}
\definecolor{rggtext}{RGB}{105,100,94}
\definecolor{rggaxis}{RGB}{70,74,80}
\definecolor{rggstrip}{RGB}{226,228,232}

\title{Graph Matching in Random Geometric Graphs II: Information-Theoretic Limits}
\author{Dong Huang\thanks{Department of Statistics and
Data Science, Tsinghua University. Email:
\href{mailto:hd23@mails.tsinghua.edu.cn}{\color{black}\nolinkurl{hd23@mails.tsinghua.edu.cn}}.}
\and Ankang Jiao\thanks{School of Mathematical Sciences,
Peking University. Email:
\href{mailto:jiaoankang@proton.me}{\color{black}\nolinkurl{jiaoankang@proton.me}}.}
\and Shuangping Li\thanks{Department of Statistics and
Data Science, Yale University. Email:
\href{mailto:shuangping.li@yale.edu}{\color{black}\nolinkurl{shuangping.li@yale.edu}}.}
\and Zhangsong Li\thanks{School of Mathematical Sciences,
Peking University. Email:
\href{mailto:ramblerlzs@pku.edu.cn}{\color{black}\nolinkurl{ramblerlzs@pku.edu.cn}}.}}
\date{\today}
\hypersetup{
  pdfsubject={Information-theoretic limits of matching random geometric graphs},
  pdfkeywords={Graph matching, random geometric graphs, exact recovery, partial recovery, information-theoretic limits, spherical harmonics, MSC primary 62H12, 05C80, MSC secondary 60D05, 94A15}
}

\begin{document}
\maketitle

\begin{abstract}
    This paper studies the problem of matching two graphs with edge weights correlated through latent geometries, extending a recent line of research on random graph matching to geometric models. 
    Specifically, consider two correlated random geometric graphs such that each graph is generated from $n$ latent unit vectors in $\mathbb R^d$, where vectors matched by an unknown permutation have inner product $\rho$. 
    We determine the information-theoretic limits of recovering the hidden vertex correspondence.
    When the edge density is bounded away from zero and one and $d\ge C(\log n)^3$, we show that the recovery threshold is
    \[
        \rho^2 \asymp \max\left\{ \frac{\log d}{d}, \sqrt{\frac{\log n}{n}} \right\}.
    \]
    Precisely, above a large constant multiple of this scale the correspondence can be recovered exactly, and below a small constant multiple no estimator recovers a positive fraction of the vertices. 
    The upper bound combines three estimators across the dimension range: maximizing common edges when $d$ is large, matching inner products estimated from common-neighbor counts when $d$ is moderate, and reconstructing and aligning the latent vectors when $d$ is small. 
    The lower bound combines a geometric construction of many equally likely matchings in low dimensions with a bound on the overlap of posterior samples in high dimensions.
\end{abstract}

\tableofcontents

\section{Introduction}
\label{sec:introduction}

\subsection{Motivation and background}
\label{subsec:motivation}

Graph matching asks for a hidden vertex correspondence between two networks after the labels of one have been permuted. It arises across a wide range of applications, including the de-anonymization of social networks \cite{NS2008, NarayananShmatikov2009}, three-dimensional shape and object alignment in computer vision \cite{berg2005shape, cour2006balanced, AG2014,  LRB+2016}, the alignment of protein interaction networks \cite{SinghXuBerger2008, vogelstein2015fast}, and textual inference \cite{HNM2005}. In the statistical formulation, one observes two random graphs coupled through an unknown vertex bijection $\pi$ and seeks to recover $\pi$ from their unlabeled adjacency matrices alone. Over the past decade, most theoretical work has focused on the correlated Erd\H{o}s--R\'enyi model \cite{PG2011}, where the two graphs are obtained by independently subsampling the edges of a common parent graph. For that model, many work has now settled the sharp information-theoretic thresholds for detection and recovery \cite{CK2016, WXY2022, WXY2023, DD2023a, DD2023b}, polynomial-time algorithms \cite{MRT2023, MWXYTrees2024, DL2023, MWXY2022}, and evidence of computational barriers \cite{DDL2025}.

A fundamental limitation of this theory is its reliance on independent edges.
Existing graph-matching theory beyond Erd\H{o}s--R\'enyi graphs has dealt primarily with models such as correlated stochastic block models \cite{RS2021, GRS2022, CDGL2025, CDGL2026} and inhomogeneous random graphs \cite{DFW2025, Vassaux2026}.
However, in social, biological, and spatial networks, edges are driven by unobserved vertex attributes, creating clustering, transitivity, and strong dependence among edges sharing an endpoint. Indeed, latent space models \cite{HRH2002} capture this structure by placing each vertex at an unobserved point in a metric space and connecting nearby pairs. One typical example is the \emph{random geometric graph} \cite{Penrose2003, DC2002}. 
A separate literature studies geometric alignment when the latent point clouds or their full Gram matrices are observed directly \cite{WWXY2022, EGMM2024, NSX2026}. In a random geometric graph, by contrast, each edge reveals only whether the corresponding inner product exceeds a threshold, which is more challenging. We ask how strong the latent correlation must be to recover the hidden correspondence from the adjacency matrices alone.

\subsection{Model and main results}
\label{subsec:model-results}

We now formalize the correlated random geometric graph model and state our main results.

\begin{definition}[Correlated random geometric graphs]\label{def:correlated-RGG}
    Let $n\ge 2$, $d\ge 2$, $p\in(0,1)$, and $\rho\in[0,1]$. Let $\tau_{p,d}\in[-1,1]$ be the threshold such that $\chg{\P[\langle U,U'\rangle\ge\tau_{p,d}]}=p$ for independent uniform points $U,U'\in\mathbb S^{d-1}$. For each $i\in[n]=\{1,\ldots,n\}$, independently draw $u_i^A\sim\Unif(\mathbb S^{d-1})$ and, conditional on $u_i^A$, draw $u_i^B$ uniformly from the set $\{v\in\mathbb S^{d-1}:\langle u_i^A,v\rangle=\rho\}$, so that
    \begin{equation}\label{eq:model-fixed-angle}
        \langle u_i^A,u_i^B\rangle=\rho.
    \end{equation}
    Equivalently, $u_i^B=\rho u_i^A+\sqrt{1-\rho^2}\,w_i$, where $w_i$ is uniform on the unit sphere orthogonal to $u_i^A$ and independent across $i$. Let $\pi$ be drawn uniformly at random from the set $\mathfrak S_n$ of all permutations of $\{1,\ldots,n\}$, independent of the latent vectors. We observe the adjacency matrices $A,B\in\{0,1\}^{n\times n}$ of the two graphs, i.e., $A_{ii}=B_{ii}=0$ for all $i$ and, for $i\ne j$,
    \begin{equation}\label{eq:observed-graphs}
        A_{ij}=\1_{ \{\langle u_i^A,u_j^A\rangle\ge\tau_{p,d}\} }, \qquad B_{\pi(i),\pi(j)}=\1_{ \{\langle u_i^B,u_j^B\rangle\ge\tau_{p,d}\} }.
    \end{equation}
\end{definition}

Each of $A$ and $B$ is a spherical random geometric graph of edge density $p$, with vertex $i$ of $A$ corresponding to vertex $\pi(i)$ of $B$. The parameter $\rho$ controls how strongly the two graphs are correlated. When $\rho=1$, we have $u_i^B=u_i^A$ and $B$ is a relabeled copy of $A$; when $\rho=0$, corresponding latent vectors are orthogonal and hence linearly uncorrelated.
Our goal is to estimate $\pi$ from $(A,B)$. We consider two standard notions of recovery throughout the paper.

\begin{definition}[Exact and partial recovery]\label{def:recovery-notions}
    For an estimator $\widehat\pi=\widehat\pi(A,B)\in\mathfrak S_n$, define its vertex overlap with $\pi$ by
    \begin{equation}\label{def:recovery}
        \ov(\widehat\pi,\pi)=\frac1n\sum_{i=1}^n \1_{ \{\widehat\pi(i)=\pi(i)\} }.
    \end{equation}
    As $n\to\infty$ (with $d$, $p$, and $\rho$ allowed to depend on $n$), we say that $\widehat\pi$ achieves
    \begin{itemize}[leftmargin=2em, itemsep=1pt, topsep=3pt]
        \item \textbf{exact recovery} if $\chg{\P[\widehat\pi=\pi]}\to 1$;
        \item \textbf{partial recovery} if $\liminf_{n\to\infty}\E[\ov(\widehat\pi,\pi)]>0$.
    \end{itemize}
\end{definition}

Our main results show that exact and partial recovery share the same threshold scale
\begin{equation}\label{eq:information-threshold}
    \rho^2 \asymp \alpha(n,d) := \max\left\{\frac{\log d}{d},\sqrt{\frac{\log n}{n}} \right\}.
\end{equation}
The first theorem establishes exact recovery above a large constant multiple of this threshold.
\begin{theorem}\label{thm:information-main}\label{thm:information-improved}
    Fix $p_0\in(0,1/2]$. There is a constant $C=C(p_0)>0$ such that the following holds for all $p\in[p_0,1-p_0]$. Suppose that
    \begin{equation}\label{eq:main-information-condition}
        d\ge C\log n,\qquad \rho^2\ge C\max\left\{\frac{\log d}{d},\sqrt{\frac{\log n}{n}}\right\}.
    \end{equation}
    Then there exists an estimator $\widehat\pi=\widehat\pi(A,B)$ that achieves exact recovery, uniformly over $p\in[p_0,1-p_0]$ and over the hidden permutation.
\end{theorem}
Conversely, the second theorem shows that even partial recovery is impossible below a small constant multiple of the same threshold.
\begin{theorem}\label{thm:intro-fixed-angle-converse}
    There are absolute constants $c,C>0$ such that the following holds. Suppose that
    \begin{equation}\label{eq:main-information-impossibility}
        d\ge C(\log n)^3,\qquad \rho^2\le c\max\left\{\frac{\log d}{d},\sqrt{\frac{\log n}{n}}\right\}.
    \end{equation}
    Then
    \[
        \sup_{\widehat\pi}\E\left[ \ov(\widehat\pi(A,B),\pi) \right] \to 0.
    \]
    In particular, partial recovery is information-theoretically impossible.
\end{theorem}

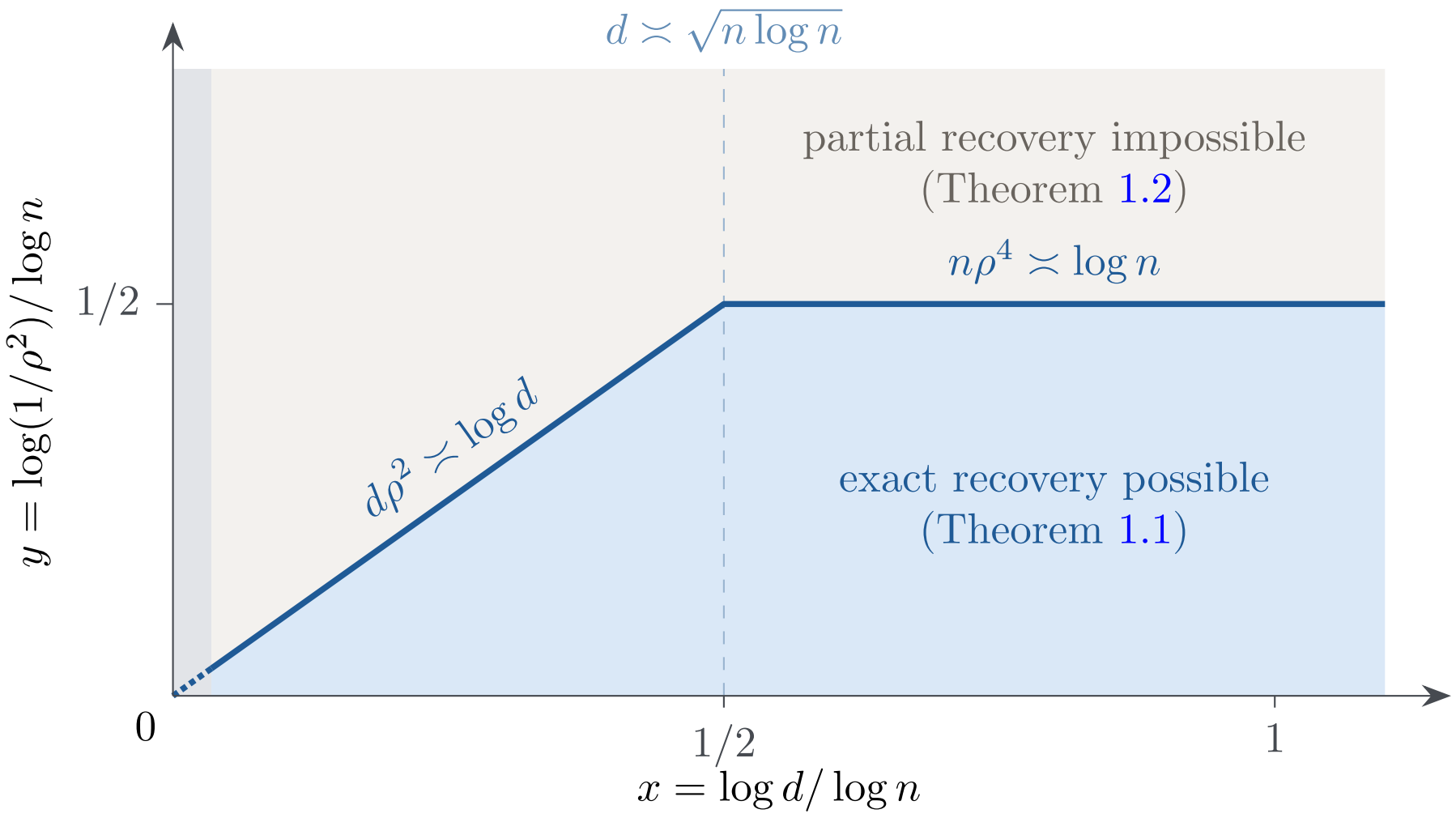
\begin{figure}[htbp]
\centering
\begin{tikzpicture}[x=9cm,y=6.4cm,font=\small]
 \fill[rggimp] (0,0)--(0.5,0.5)--(1.1,0.5)--(1.1,0.8)--(0,0.8)--cycle;
 \fill[rggfill] (0,0)--(0.5,0.5)--(1.1,0.5)--(1.1,0)--cycle;
 \fill[rggstrip] (0,0) rectangle (0.035,0.8);
 \draw[dashed,rggline!45] (0.5,0)--(0.5,0.8)
   node[above,text=rggline!70] {$d\asymp\sqrt{n\log n}$};
 \draw[line width=1.4pt,rggline,line join=round]
   (0.035,0.035)--(0.5,0.5)--(1.1,0.5);
 \draw[densely dotted,line width=1.4pt,rggline] (0,0)--(0.035,0.035);
 \node[rotate={atan(6.4/9)},above=1pt,text=rggline] at (0.27,0.27)
   {$d\rho^2\asymp\log d$};
 \node[above=1pt,text=rggline] at (0.8,0.5) {$n\rho^4\asymp\log n$};
 \node[align=center,text=rggline] at (0.8,0.24)
   {exact recovery possible\\(Theorem~\ref{thm:information-main})};
 \node[align=center,text=rggtext] at (0.8,0.675)
   {partial recovery impossible\\(Theorem~\ref{thm:intro-fixed-angle-converse})};
 \draw[-{Stealth[length=2.4mm]},rggaxis] (0,0)--(1.16,0);
 \draw[-{Stealth[length=2.4mm]},rggaxis] (0,0)--(0,0.86);
 \draw[rggaxis] (0.5,0)--(0.5,-0.015) node[below] {$1/2$};
 \draw[rggaxis] (1,0)--(1,-0.015) node[below] {$1$};
 \draw[rggaxis] (0,0.5)--(-0.015,0.5) node[left] {$1/2$};
 \node[below left] at (0,0) {$0$};
 \node at (0.55,-0.12) {$x=\log d/\log n$};
 \node[rotate=90] at (-0.13,0.4) {$y=\log(1/\rho^2)/\log n$};
\end{tikzpicture}
\caption{Recovery regimes with $d=n^x$ and $\rho^2=n^{-y}$, ignoring logarithmic factors. Exact recovery is possible below the boundary $y=\min\{x,1/2\}$, and partial recovery is impossible above it. The dashed line marks the crossover between the two terms in \eqref{eq:information-threshold}. The gray strip marks $d<C(\log n)^3$, where the lower bound is not proved.}
\label{fig:threshold}
\end{figure}

Theorems~\ref{thm:information-main} and~\ref{thm:intro-fixed-angle-converse} establish the first information-theoretic characterization of graph matching in a network model with continuous latent geometry. 
Beyond settling the two-regime phase diagram (displayed in Figure~\ref{fig:threshold}), our results bring out two phenomena. 
\begin{itemize}
\item Even though each binary edge discards continuous distances and keeps only one bit per pair, the recovery threshold retains the same two-regime form as aligning the full latent Gram matrices \cite{NSX2026}, showing that thresholding loses little statistical information.
\item  Whereas our companion paper \cite{HJLL2026} gives polynomial-time algorithms requiring fixed $\rho>0$ alongside low-degree evidence of growing computational cost as $\rho\to 0$, unrestricted estimators succeed even when $\rho$ decays polynomially in $n$ down to $(\log n/n)^{1/4}$, pointing to a wide statistical--computational gap.
\end{itemize}

The two terms in \eqref{eq:information-threshold} reflect two distinct obstructions to recovery that cross over at $d\asymp\sqrt{n\log n}$ (the dashed line in Figure~\ref{fig:threshold}). When $d\ll\sqrt{n\log n}$, recovery is limited by local geometry. Even if the latent vectors are resolved as accurately as the binary graphs allow (to accuracy of order $1/n$), the correlation $\rho$ must be large enough that each vertex's true partner stands out from unrelated vertices on $\mathbb S^{d-1}$ that fall by chance near the same angle $\rho$, which occurs at $d\rho^2\asymp\log d$. When $d\gg\sqrt{n\log n}$, by contrast, the geometric dependence weakens and $(A,B)$ behaves like a pair of correlated Erd\H{o}s--R\'enyi graphs whose corresponding edges have correlation of order $\rho^2$ (inherited from the correlation $\rho^2$ between the latent inner products $\langle u_i^A,u_j^A\rangle$ and $\langle u_i^B,u_j^B\rangle$). In this regime, recovery is limited by global edge noise, reproducing the correlated Erd\H{o}s--R\'enyi threshold $n\rho^4\asymp\log n$ \cite{WXY2022}. Raising $d$ therefore lowers the required correlation until $d\asymp\sqrt{n\log n}$, after which increasing the dimension further brings no additional statistical gain. Section~\ref{subsec:overview} develops both mechanisms in detail.


\begin{remark}[Comparison with point-cloud and Gram-matrix matching]\label{rem:gram-comparison}
    Observing the two latent point clouds directly (up to separate orthogonal rotations), or equivalently their full Gram matrices $(\langle u_i^A,u_j^A\rangle)_{i,j}$ and $(\langle u_i^B,u_j^B\rangle)_{i,j}$, leads to the Procrustes--Wasserstein matching problem \cite{WWXY2022, GL2024, EGMM2024, Li2026, NSX2026}, which is already challenging with continuous observations. Earlier theory focused largely on low dimensions (for instance, \cite{WWXY2022} established sharp thresholds for correlated Gaussian vectors when $d=o(\log n)$, and \cite{GL2024} analyzed the Umeyama algorithm in low dimensions); only recently did \cite[Theorem~2.3]{NSX2026} establish exact recovery from two correlated Gaussian Gram matrices when $d\gg\log n$ under
    \begin{equation}{\label{eq:Gaussian-version-threshold}}
        \rho^2 \gtrsim \max\left\{ \frac{\log n}{d}, \sqrt{\frac{\log n}{n}} \right\}.
    \end{equation}
    Our binary-graph threshold \eqref{eq:information-threshold} matches the high-dimensional $\sqrt{\log n/n}$ term of \eqref{eq:Gaussian-version-threshold}, while the low-dimensional term improves from $\log n/d$ to $\log d/d$. That sharper low-dimensional scaling reflects spherical geometry rather than thresholding: on $\mathbb S^{d-1}$, every vector has unit norm and every true pair obeys $\langle u_i^A,u_i^B\rangle=\rho$ with zero fluctuation, whereas Gaussian vectors have random norms whose true inner products fluctuate on scale $d^{-1/2}$.   Indeed, our methods also apply to the thresholded Gaussian model and would yield \eqref{eq:Gaussian-version-threshold}, though we do not pursue that extension here.
\end{remark}

\begin{remark}[All-or-nothing transition and open questions]\label{rem:all-or-nothing}
Theorems~\ref{thm:information-main} and~\ref{thm:intro-fixed-angle-converse} show that exact and partial recovery occur at the same scale \eqref{eq:information-threshold} up to constant factors, which shows all-or-nothing phenomenon in high-dimensional inference \cite{RXZ19}. Two natural questions remain open: whether a sharp constant-level transition holds in either regime, and what the threshold is inside the low-dimensional regime $d<C(\log n)^3$.
\end{remark}

\begin{remark}[Information-theoretic versus computational limits]\label{rem:comp-gap}
    Our companion paper \cite{HJLL2026} constructs polynomial-time algorithms that achieve exact recovery for every fixed $\rho\in(0,1]$ once $d\ge(\log n)^L$ (with $L$ depending on $\rho$ and $p_0$), together with low-degree polynomial lower bounds indicating that testing correlation requires degree of order at least $\min\{\rho^{-2},d\}$. By contrast, Theorem~\ref{thm:information-main} achieves exact recovery down to $\rho\asymp(\log n/n)^{1/4}$ once $d\gtrsim\sqrt{n\log n}$, pointing to a wide gap between statistical and computational thresholds in this model.
\end{remark}

\subsection{Related work}
\label{subsec:related}

In the correlated Erd\H{o}s--R\'enyi model \cite{PG2011}, sharp information-theoretic thresholds have been established for exact and almost-exact recovery \cite{CK2016, CK2017, WXY2022}, for partial recovery \cite{GML2021, HM2023, DD2023b}, and for correlation detection \cite{WXY2023, DD2023a}. On the algorithmic side, an extensive literature has developed polynomial-time matching algorithms and detection tests \cite{BCLSS2019, DMWX2021, FMWX2023a, FMWX2023b, GM2020, GMS2024, MRT2023, MWXYTrees2024, DL2023, DL2025,huang2025testing,huang2025information, MWXY2022}, complemented by low-degree hardness results \cite{DDL2025}. Beyond Erd\H{o}s--R\'enyi graphs, graph matching has been studied for correlated stochastic block models \cite{RS2021, GRS2022, CDGL2025, CDGL2026}, inhomogeneous random graphs \cite{DFW2025, Vassaux2026}, and correlated randomly growing graphs and trees \cite{RS2022, BRRS2026}. In all of these models, however, edges are independent or conditionally independent given discrete community labels or growth histories, rather than coupled through a continuous latent geometry.

Beyond the Procrustes--Wasserstein results \cite{WWXY2022, GL2024, EGMM2024, NSX2026} discussed in Remark~\ref{rem:gram-comparison}, related alignment problems with continuous observations include matching Gaussian-weighted graph databases \cite{Ganassali2022}, simultaneously aligning multiple Gaussian graphs \cite{EvenGanassali2026}, and multivariate shuffled linear regression \cite{Li2026}.

Random geometric graphs themselves have also been studied extensively in single-graph testing and estimation. Distinguishing a random geometric graph from an Erd\H{o}s--R\'enyi graph of the same density has been analyzed across dense and sparse regimes \cite{BDER2016, BBN2020, LMSY2024, BB2024, MWX2026, DMSWX2026a, DMSWX2026b,huang2026detecting}, alongside detecting a hidden geometric community inside an Erd\H{o}s--R\'enyi graph \cite{BLY2026}. Recovering latent vectors, pairwise inner products, or communities from a single geometric graph is studied in \cite{ArayaDeCastro2019, EMP2022, LS2023, MZ2024, FZ2026}. Our low-dimensional upper bound contributes directly to this estimation literature by reconstructing every latent vector uniformly to accuracy $Cd^4(\log n)^2/n$ up to a global rotation (Proposition~\ref{prop:graph-pointwise-reconstruction}), improving substantially upon the $O(\sqrt{\log n/n})$ rate of common-neighbor inner-product estimators.

\subsection{Overview of the proofs}
\label{subsec:overview}

We now sketch the proofs of Theorems~\ref{thm:information-main} and~\ref{thm:intro-fixed-angle-converse}. By relabeling the vertices of $B$ according to $\pi$, we assume without loss of generality that $\pi=\id$. Thus vertex $i$ carries $u_i^A$ in $A$ and $u_i^B$ in $B$.

\begin{figure}[htbp]
\centering
\providecolor{rggaxis}{RGB}{65,70,76}
\providecolor{rggline}{RGB}{29,92,150}
\providecolor{rggtext}{RGB}{102,97,90}
\providecolor{rggfill}{RGB}{218,231,246}
\providecolor{rggimp}{RGB}{244,242,239}
\resizebox{\textwidth}{!}{%
\begin{tikzpicture}[font=\footnotesize, >=Stealth,
  span/.style={line width=2.2pt,line cap=butt},
  end tick/.style={line width=0.9pt}]
  \fill[rggfill!38!white] (1.1,0.08) rectangle (14.8,2.65);
  \fill[rggimp!60!white] (1.1,-2.52) rectangle (14.8,-0.08);
  \draw[->,line width=0.9pt,rggaxis] (0.9,0) -- (15.1,0)
    node[right,font=\small,text=rggaxis] {$d$};
  \foreach \x in {1.3,2.55,6.1,8.8,11.4}
    \draw[rggaxis,line width=0.7pt] (\x,-0.08) -- (\x,0.08);
  \node[below,font=\scriptsize,text=rggaxis] at (1.3,-0.09) {$C\log n$};
  \node[below,font=\scriptsize,text=rggaxis] at (2.55,-0.09) {$C(\log n)^3$};
  \node[below,font=\scriptsize,text=rggaxis] at (6.1,-0.09) {$(n/\log n)^{1/7}$};
  \node[below,font=\scriptsize,text=rggaxis] at (8.8,-0.09) {$\sqrt{n\log n}$};
  \node[below,font=\scriptsize,text=rggaxis] at (11.4,-0.09) {$c_0n$};
  \node[rotate=90,font=\scriptsize\bfseries,text=rggline] at (0.65,1.30)
    {Upper (\S\ref{sec:upper-bound})};
  \node[rotate=90,font=\scriptsize\bfseries,text=rggtext] at (0.65,-1.30)
    {Lower (\S\ref{sec:information-converses})};

  \draw[rggline,span,dash pattern=on 3pt off 2.5pt] (1.3,1.94) -- (4.85,1.94);
  \draw[rggline,span] (4.85,1.94) -- (11.4,1.94);
  \foreach \x in {1.3,11.4}
    \draw[rggline,end tick] (\x,1.82) -- (\x,2.06);
  \node[above=3pt,text=rggline] at (6.35,1.94)
    {\textbf{Reference-map Gram matching} (\S\ref{sec:information-algorithm})
     \quad {\scriptsize $\min\{d\rho^2,n\rho^4\}\ge C\log n$}};
  \node[below=1pt,font=\scriptsize,text=rggline] at (3.075,1.94) {$\log d=o(\log n)$};
  \node[below=1pt,font=\scriptsize,text=rggline] at (8.125,1.94) {$\log d\asymp\log n$};

  \draw[rggline,span] (1.3,0.66) -- (6.1,0.66);
  \foreach \x in {1.3,6.1}
    \draw[rggline,end tick] (\x,0.54) -- (\x,0.78);
  \node[above=3pt,anchor=south west,text=rggline] at (1.28,0.66)
    {\textbf{Reconstruction \& alignment} (\S\ref{subsec:information-reconstruction})};
  \node[below=1pt,font=\scriptsize,text=rggline] at (3.7,0.66)
    {$d\rho^2\ge C\log d$};

  \draw[rggline,span,->] (10.5,0.66) -- (14.75,0.66);
  \draw[rggline,end tick] (10.5,0.54) -- (10.5,0.78);
  \node[above=3pt,anchor=south east,text=rggline] at (14.75,0.66)
    {\textbf{Max edge overlap} (\S\ref{sec:upbd-high-dimensional})};
  \node[below=1pt,font=\scriptsize,text=rggline] at (12.625,0.66)
    {$n\rho^4\ge C\log n$};

  \draw[rggtext,span] (2.55,-0.82) -- (12.8,-0.82);
  \foreach \x in {2.55,12.8}
    \draw[rggtext,end tick] (\x,-0.94) -- (\x,-0.70);
  \node[below=3pt,text=rggtext] at (7.68,-0.82)
    {\textbf{Short-cycle reflections} (\S\ref{subsec:geometric-converse})
     \quad {\scriptsize $d\rho^2\le c\log d$, given $(u^A,B)$}};

  \draw[rggtext,span,->] (7.5,-1.78) -- (14.75,-1.78);
  \draw[rggtext,end tick] (7.5,-1.90) -- (7.5,-1.66);
  \node[below=3pt,anchor=north east,text=rggtext] at (14.75,-1.78)
    {\textbf{Gram likelihoods} (\S\ref{rotc-subsec-converse})
     \quad {\scriptsize $n\rho^4\le c\log n$, given $(A^{\mathsf{Gram}},B^{\mathsf{Gram}})$}};
\end{tikzpicture}}
\caption{Ranges of $d$ for exact recovery (upper bars) and for impossibility of partial recovery (lower bars).
For $d=n^{o(1)}$, the method of \S\ref{sec:information-algorithm} (dashed) needs $d\rho^2\gtrsim\log n$.
The method of \S\ref{subsec:information-reconstruction} works down to $d\rho^2\gtrsim\log d$ for $0<\rho\le 1/2$.
For $\log d\asymp\log n$, the method of \S\ref{sec:information-algorithm} (solid) attains the rate in \eqref{eq:information-threshold}.}
\label{fig:proof-map}
\end{figure}
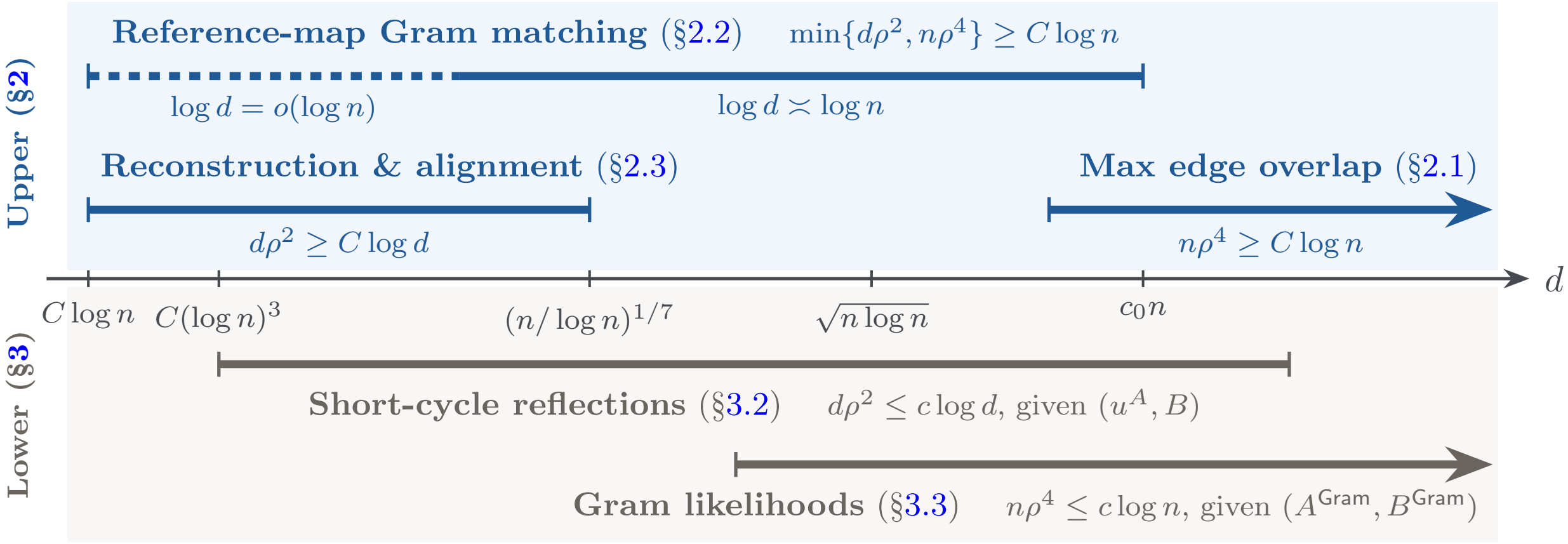

The latent geometry causes several difficulties. First, edges that share a vertex are dependent through its latent vector. So we cannot use concentration bounds for independent edges. Second, each graph determines its latent cloud only up to a global orthogonal transformation in $O(d)$. So the two clouds differ by an unknown rotation with $d(d-1)/2$ parameters. Third, different obstacles limit recovery at the two ends of the range of $d$. For small $d$, the obstacle is the local geometry. For large $d$, it is the noise in the edges. No single estimator or lower bound argument covers all $d$. We therefore use three estimators for the upper bound and two constructions for the lower bound. Figure~\ref{fig:proof-map} shows the range of $d$ covered by each of them.

\paragraph{The reconstruction error and the $\log d/d$ threshold.}
When $d\ll\sqrt{n\log n}$, it is significant to reconstruct the latent vector $u_i$. Suppose that we move $u_i$ on $\mathbb S^{d-1}$ by $\varepsilon$. For a typical vertex $j$, the inner product $\langle u_i,u_j\rangle$ then changes by order $\varepsilon/\sqrt d$. Near the edge threshold $\tau_{p,d}$, the density of $\langle u_i,u_j\rangle$ is of order $\sqrt d$. Therefore, each edge at $i$ flips with probability $\Theta(\varepsilon/\sqrt{d} \cdot \sqrt{d}) = \Theta(\varepsilon)$, and about $n\varepsilon$ edges flip in total. Thus, if $\varepsilon=o(1/n)$, the graph remains unchanged
with high probability, suggesting that the reconstruction
error cannot be smaller than order $1/n$.
Indeed, Proposition~\ref{prop:graph-pointwise-reconstruction}
shows that this accuracy is attainable up to
$\operatorname{poly}(d,\log n)$ factors, with reconstruction
error at most $Cd^4(\log n)^2/n$ uniformly over all vertices.

Now fix a vertex $i$. We count the vertices $j\ne i$ with $|\langle u_i^A,u_j^B\rangle-\rho|\le\varepsilon$, while such a $j$ looks like the true partner of $i$. For $j\ne i$, the vector $u_j^B$ is uniform on $\mathbb S^{d-1}$ and independent of $u_i^A$. So $\langle u_i^A,u_j^B\rangle$ is approximately centered Gaussian with variance $1/d$, and
\begin{align}\label{eq:counting-intuition}
    \P\big[|\langle u_i^A,u_j^B\rangle-\rho|\le\varepsilon\big]\approx\sqrt{\frac{2d}{\pi}}\varepsilon e^{-d\rho^2/2}.
\end{align}
Summing over $j\ne i$, we expect about $n\varepsilon\sqrt d e^{-d\rho^2/2}$ such false partners. Now take $\varepsilon\asymp 1/n$ up to $\operatorname{poly}(d,\log n)$ factors. Since $\log n\le d/C$, these factors are $\operatorname{poly}(d)$. The factor $n$ cancels, and the expected count becomes $\operatorname{poly}(d)e^{-d\rho^2/2}$. This count changes from $o(1)$ to $\omega(1)$ at $d\rho^2\asymp\log d$. This is the first term in~\eqref{eq:information-threshold}.

\paragraph{Upper bounds in high and moderate dimensions.}
In high dimensions, namely $d\ge c_*n$ (Section~\ref{sec:upbd-high-dimensional}), the geometric dependence is weak. Here we maximize the centered edge overlap $\sum_{i<j}(A_{ij}-p)(B_{\sigma(i),\sigma(j)}-p)$ over permutations $\sigma$. This is the maximum likelihood estimator for correlated Erd\H{o}s--R\'enyi graphs \cite{WXY2022}. For large $\rho$, we use the algorithm of \cite{HJLL2026} instead. Proposition~\ref{prop:upbd-high-dimensional} shows that this gives exact recovery when $n\rho^4\ge C\log n$ when $d\ge c_* n$. When $d\ll n$, we have $\sum_{i=1}^n u_i^B(u_i^B)^\top\approx (n/d)I_d$. This matrix couples the edges at each vertex. It makes the variance of the score difference between $\id$ and a wrong permutation larger by a factor of $n/d$. As a result, edge overlap estimator needs $d\rho^4\gtrsim\log n$ when $d\ll n$, which is suboptimal compared with~\eqref{eq:information-threshold}.

One key reason why the overlap estimator fail to achieve the optimal threshold when $d\ll n$
is that correlated random geometric graphs no longer behave like
correlated Erd\H{o}s--R\'enyi graphs as in high dimensions.
One must therefore characterize the geometric structure more accurately.
To obtain optimal threshold in moderate dimensions $d\le c_0 n$ (Section~\ref{sec:information-algorithm}), we first estimate the Gram matrix of each latent cloud. For a reference set $T$ of size $r\asymp d$, we use the centered common neighbor count
\[
    \frac{1}{r}\sum_{k\in T}(A_{ik}-p)(A_{jk}-p).
\]
When $r=\lceil K_0 d\rceil$ for a large constant $K_0$, the reference vectors are nearly isotropic. The linear part of the edge kernel then makes this average a noisy estimate of $\lambda^2 d\langle u_i^A,u_j^A\rangle$. Here $\lambda\asymp d^{-1/2}$ is the coefficient of this linear part. 
In each graph separately, we choose three disjoint reference sets. Every pair $\{i,j\}$ avoids at least one of them, and we average over the sets that it avoids. We then maximize the Frobenius inner product of the two estimated Gram matrices (Algorithm~\ref{alg:unrestricted-matching}). Proposition~\ref{itu-prop-complete-low-dimensional-recovery} shows that this succeeds when $\min\{d\rho^2,n\rho^4\}\ge C\log n$. This matches \eqref{eq:information-threshold} except when $\log d=o(\log n)$.

In both regimes, we must deal with all $n^m$ permutations that move $m$ vertices, although the edges are dependent. We do this in two steps. First, we work on one spectral event that does not depend on the permutation, such as $\|\sum_i u_i^B(u_i^B)^\top\|_{\op}\le C_0(1+n/d)$. This event rules out large clusters of nearly collinear latent vectors. Second, we condition on part of the latent vectors to recover independence. In Section~\ref{sec:information-algorithm}, we fix the reference vectors and apply the Hanson--Wright inequality. In Section~\ref{sec:upbd-high-dimensional}, we split the vertices by a random cut and apply a product inequality on the sphere.

\paragraph{Reconstruction and alignment in low dimensions.}
The hardest regime for the upper bound is $\log d=o(\log n)$. Here the threshold drops from $\log n/d$ to $\log d/d$. Section~\ref{subsec:information-reconstruction} treats this regime under the condition $n\ge Cd^7\log n$. We first reconstruct every latent vector of each graph from its own adjacency matrix. Up to a global orthogonal transformation, the error is at most $Cd^4(\log n)^2/n$ for all vertices (Proposition~\ref{prop:graph-pointwise-reconstruction}). This is the $1/n$ resolution up to $\operatorname{poly}(d,\log n)$ factors. It improves the $O(\sqrt{\log n/n})$ error of common neighbor estimates by nearly a factor of $\sqrt n$.

We then align the two reconstructed clouds. Their relative rotation is unknown, so we replace it by a matrix $M$ with $\|M\|_{\op}\le 1$. We choose the permutation and $M$ together to minimize the largest angle error:
\[
    \widehat\pi\in\argmin_{\sigma\in\mathfrak S_n}\ \min_{\|M\|_{\op}\le 1}\ \max_{i\le n}\big|\langle\widehat u_i^A, M\widehat u_{\sigma(i)}^B\rangle-\rho\big|.
\]
This step is similar to the alignment in \cite{WWXY2022}. Since the objective is a maximum over all vertices, a wrong permutation must make every moved pair match $\rho$ to precision about $1/n$, up to $\operatorname{poly}(d,\log n)$ factors. Proposition~\ref{ial-prop-small-dimension-alignment} shows exact recovery when $d\rho^2\ge C\log d$.

\begin{figure}[htbp]
\centering
\begin{tikzpicture}[font=\footnotesize, >=Stealth]
 \begin{scope}
  \node[font=\footnotesize\bfseries, text=rggaxis] at (0,2.45) {(a) A short cycle of near-matches};
  \def\R{1.70}
  \foreach \k/\ang in {1/90, 2/30, 3/-30, 4/-90, 5/-150, 6/150}{\coordinate (v\k) at (\ang:\R);}
  \foreach \a/\b in {1/2,2/3,3/4,6/1}
   \draw[->, rggline, line width=1.1pt, bend left=16, shorten <=9pt, shorten >=9pt] (v\a) to (v\b);
  \foreach \a/\b in {4/5,5/6}
   \draw[->, rggline, line width=1.1pt, bend left=16, dashed, shorten <=9pt, shorten >=9pt] (v\a) to (v\b);
  \foreach \k/\lbl in {1/$j_1$, 2/$j_2$, 3/$j_3$, 4/$j_4$, 6/$j_L$}{
    \filldraw[fill=rggfill, draw=rggline, line width=0.9pt] (v\k) circle (0.28);
    \node[text=rggline, font=\scriptsize] at (v\k) {\lbl};}
  \node[text=rggline] at (v5) {$\cdots$};
  \node[align=center, font=\scriptsize, text=rggtext] at (0,0)
    {each step $j\to k$:\\[2pt] $|\langle u_j^A,u_k^B\rangle-\rho|\le\varepsilon$};
 \end{scope}

 \begin{scope}[shift={(6.1,0)}]
  \node[font=\footnotesize\bfseries, text=rggaxis] at (1.55,2.45) {(b) Reflection for one step $j\to k$};
  \def\SR{1.6}
  \coordinate (X) at (0,0.586);          
  \coordinate (C) at (3.55,0.45);       
  \fill[rggimp] (0,0) circle (\SR);
  \draw[rggaxis!55, line width=0.7pt] (0,0) circle (\SR);
  \draw[dashed, rggaxis!70, line width=0.8pt] (0,-\SR) -- (0,\SR);
  \draw[rggline, line width=1.2pt] (197.54:\SR) -- (52.46:\SR);   
  \draw[rggtext, line width=1.2pt] (127.46:\SR) -- (-17.54:\SR);  
  \fill[rggline] (125:\SR) circle (2.1pt);
  \fill[rggtext] (55:\SR) circle (2.1pt);
  \node[anchor=south east, text=rggline, inner sep=1.5pt] at (125:\SR) {$u_j^A$};
  \node[anchor=south west, text=rggtext, inner sep=1.5pt] at (55:\SR) {$u_k^A$};
  \draw[rggaxis!70, densely dotted, line width=0.7pt] (X) circle (0.28);
  \draw[rggaxis!45, line width=0.5pt] ($(X)+(25:0.28)$) -- ($(C)+(155:1.45)$);
  \draw[rggaxis!45, line width=0.5pt] ($(X)+(-25:0.28)$) -- ($(C)+(205:1.45)$);
  \fill[white] (C) circle (1.45);
  \begin{scope}
   \clip (C) circle (1.45);
   \draw[dashed, rggaxis!70, line width=0.8pt] ($(C)+(0,-1.5)$) -- ($(C)+(0,1.5)$);
   \draw[rggline, line width=1.2pt] ($(C)+(215:1.6)$) -- ($(C)+(35:1.6)$);
   \draw[rggtext, line width=1.2pt] ($(C)+(145:1.6)$) -- ($(C)+(-35:1.6)$);
  \end{scope}
  \draw[rggaxis!70, densely dotted, line width=0.7pt] (C) circle (1.45);
  \coordinate (kB) at ($(C)+(-35:0.62)$);
  \coordinate (jB) at ($(C)+(215:0.62)$);
  \draw[->, rggline, line width=1.2pt, shorten <=3pt, shorten >=3pt] (kB) -- (jB);
  \filldraw[fill=white, draw=rggtext, line width=1pt] (kB) circle (2.3pt);
  \filldraw[fill=rggline, draw=rggline, line width=1pt] (jB) circle (2.3pt);
  \node[anchor=south west, text=rggtext, inner sep=3pt] at (kB) {$u_k^B$};
  \node[anchor=south east, text=rggline, inner sep=3pt] at (jB) {$(u_j^B)'$};
  \node[fill=white, inner sep=1pt, text=rggline, font=\scriptsize] at ($(C)+(0,-0.85)$) {move $O(\varepsilon)$};
  \begin{scope}[shift={(-1.55,-2.05)}, font=\scriptsize]
   \draw[rggline, line width=1.2pt] (0,0) -- (0.45,0);
   \node[anchor=west, text=rggline] at (0.5,0) {$\langle u_j^A,v\rangle=\rho$};
   \draw[rggtext, line width=1.2pt] (2.55,0) -- (3.0,0);
   \node[anchor=west, text=rggtext] at (3.05,0) {$\langle u_k^A,v\rangle=\rho$};
   \draw[dashed, rggaxis!70, line width=0.8pt] (0,-0.42) -- (0.45,-0.42);
   \node[anchor=west, text=rggaxis] at (0.5,-0.42) {mirror that swaps $u_j^A$ and $u_k^A$};
  \end{scope}
 \end{scope}
\end{tikzpicture}
\caption{The geometric lower bound of Section~\ref{subsec:geometric-converse}. (a) A cycle of length $L\asymp\log n/\log d$. Each step $j\to k$ satisfies $|\langle u_j^A,u_k^B\rangle-\rho|\le\varepsilon=d^{-1/3}/n$. (b) The vector $u_k^B$ lies on the set $\langle u_k^A,v\rangle=\rho$ and within $\varepsilon$ of the set $\langle u_j^A,v\rangle=\rho$. So it lies near the intersection of the two sets. This intersection lies on the mirror that swaps $u_j^A$ and $u_k^A$ (magnified on the right). Reflecting $u_k^B$ across the mirror moves it by $O(\varepsilon)\ll 1/n$ onto the set $\langle u_j^A,v\rangle=\rho$.}
\label{fig:cycle-reflection}
\end{figure}
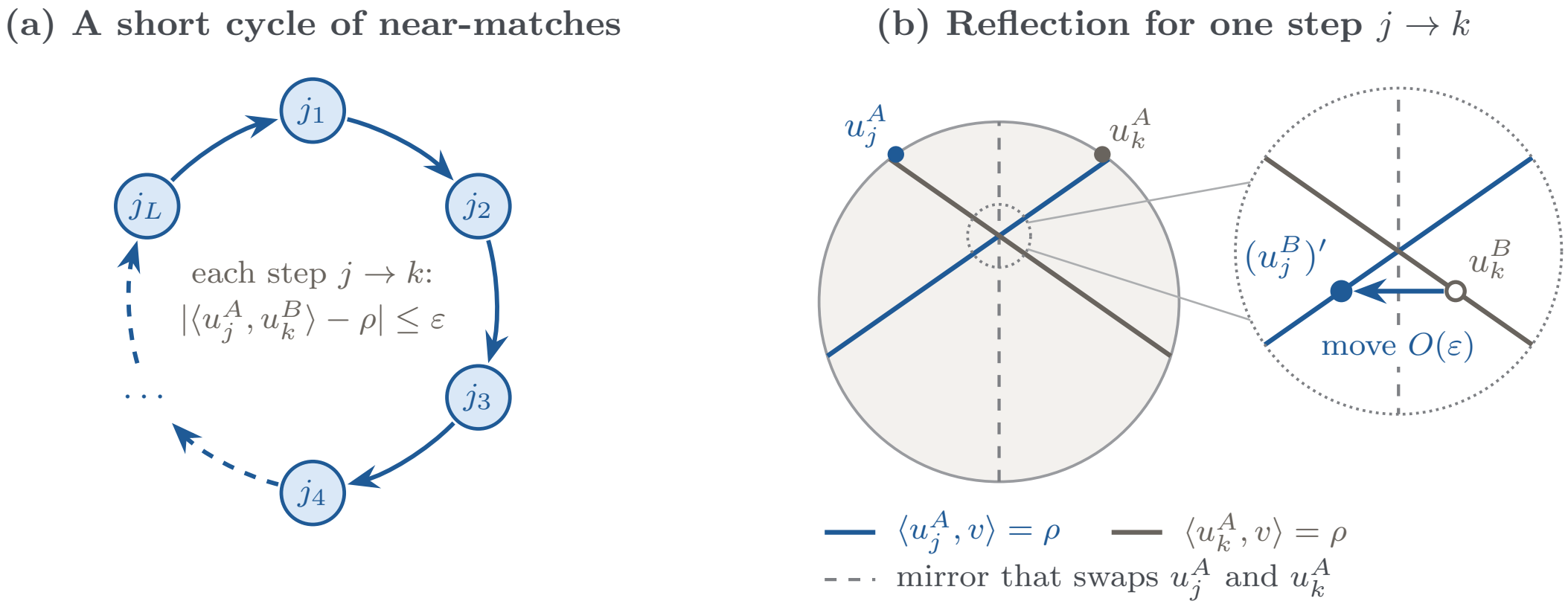
 
\paragraph{Lower bound by geometric obstruction.}
The main part of the proof of Theorem~\ref{thm:intro-fixed-angle-converse} is the regime where $\log d/d$ is the larger term (Section~\ref{subsec:geometric-converse}). Recall that both latent clouds in a common frame determine $\pi$. So we reveal only the source cloud $u^A$ and the target graph $B$ (Proposition~\ref{prop:geometric}). We then construct many other matchings with exactly the same conditional likelihood as $\id$ given $(u^A,B)$. Together, these matchings send each vertex $i$ to many different partners.

To build these matchings, we look for short cycles $j_1\to j_2\to\cdots\to j_L\to j_1$ through $i$. Along such a cycle, shifting each label by one step nearly keeps the angle $\rho$. That is, every step $j\to k$ satisfies
\[
    |\langle u_j^A,u_k^B\rangle-\rho|\le\varepsilon, \quad \varepsilon=\frac{d^{-1/3}}{n}.
\]
See Figure~\ref{fig:cycle-reflection}(a). By~\eqref{eq:counting-intuition}, each step holds with probability about $n^{-1}d^{1/6}e^{-d\rho^2/2}$. 
A $2$-cycle through $i$ has only $n$ choices of partner but needs two such steps. So the expected number of such $2$-cycles is $n^{-1}d^{1/3}e^{-d\rho^2}\ll 1$. A cycle of length $L$ has about $n^{L-1}$ choices and $L$ steps. It also loses one factor of $n$, but it gains the factor $(d^{1/6}e^{-d\rho^2/2})^L$. With $L\asymp\log n/\log d$, the expected number of such cycles through $i$ is about $n^{L-1}(n^{-1}d^{1/6}e^{-d\rho^2/2})^L=n^{-1}(d^{1/6}e^{-d\rho^2/2})^L$. This number tends to infinity when $d\rho^2\le c\log d$.

Next, we must fix the $O(\varepsilon)$ angle errors along the cycle without changing the target graph $B$. For each step $j\to k$, let $(u_j^B)'$ be the reflection of $u_k^B$ across the hyperplane that bisects $u_j^A$ and $u_k^A$. This is the orthogonal reflection that swaps $u_j^A$ and $u_k^A$. See Figure~\ref{fig:cycle-reflection}(b). The reflection has three properties.
\begin{enumerate}[label=(\arabic*), leftmargin=2em, itemsep=1pt, topsep=3pt]
    \item The reflection swaps $u_j^A$ and $u_k^A$ and preserves inner products. So $\langle u_j^A,(u_j^B)'\rangle=\langle u_k^A,u_k^B\rangle=\rho$ holds exactly.
    \item An orthogonal reflection preserves the uniform measure on the sphere. So the new cloud $(u^B)'$ has the same conditional law given $u^A$ as $u^B$.
    \item We have $\langle u_k^A,u_k^B\rangle=\rho$ and $|\langle u_j^A,u_k^B\rangle-\rho|\le\varepsilon$. So $u_k^B$ is within $O(\varepsilon)$ of the mirror $\{v:\langle u_j^A,v\rangle=\langle u_k^A,v\rangle\}$. The reflection therefore moves it by only $O(\varepsilon)=O(d^{-1/3}/n)\ll 1/n$.
\end{enumerate}
Over the $L$ vertices of the cycle, the expected number of edges of $B$ that flip is $O(nL\varepsilon+L^2\varepsilon\sqrt d)=O(Ld^{-1/3})$. This tends to zero when $d\ge C(\log n)^3$. This is where the dimension condition in Theorem~\ref{thm:intro-fixed-angle-converse} comes from. Thus, with high probability, the reflected cloud generates exactly the same graph $B$. Given $(u^A,B)$, the matching shifted along the cycle then has the same likelihood as $\id$. Finally, a truncated second moment bound (Lemma~\ref{lem:geo-bad-cycle-moments}) shows that every vertex lies on many such cycles. It also shows that these cycles send the vertex to many different targets. This rules out partial recovery.

\paragraph{Lower bound by the Gram likelihoods.}
When $\sqrt{\log n/n}$ is the larger term (Section~\ref{rotc-subsec-converse}), we reveal both Gram matrices $(A^{\mathsf{Gram}},B^{\mathsf{Gram}})$ (Proposition~\ref{prop:high-dimensional}). They hide only the relative rotation $R\in O(d)$. Following \cite{DD2023b}, we show that two independent samples from the posterior have vanishing overlap. This rules out partial recovery. Let $\mathbf P_\pi$ be the law of the two Gram matrices given $\pi$, and let $\mathbf Q$ be the law of two independent Gram matrices. Let $L_\pi=\mathrm d\mathbf P_\pi/\mathrm d\mathbf Q$. The overlap is controlled by the restricted second moment
\[
    S_\delta=\frac1{n!}\sum_{\ov(\sigma,\id)\ge\delta}\E_{\mathbf Q}[L_{\id}L_\sigma].
\]
After we integrate out the latent vectors, $\E_{\mathbf Q}[L_{\id}L_\sigma]$ becomes an average over a Haar rotation in $O(d)$. This average factors over the cycles of $\sigma$ (Lemma~\ref{lem:mixed-cycle-identity}). Let $f$ be the number of fixed points of $\sigma$. For $d\ge C\sqrt n$, moment bounds for Haar rotations show that the rotation and the cycles of length at least two contribute at most $e^{O(n)}$. The fixed points contribute at most $\exp(C_1 f^2\rho^4)$ (Lemmas~\ref{rotc-lem-likelihood} and~\ref{lem:restricted-replica}). The number of $\sigma$ with $f$ fixed points, divided by $n!$, is at most $1/f!$. Suppose that $n\rho^4\le c\log n$ and $f\ge\delta n$. Then $f^2\rho^4\le cf\log n$, while $\log(f!)\approx f\log n$. So the factor $1/f!$ wins, and $S_\delta$ and the posterior overlap tend to zero.

\subsection{Notation and organization}
\label{subsec:notation}

We write $\mathbb S^{d-1}$ for the unit sphere in $\R^d$, $r\mathbb S^{d-1}$ for the sphere of radius $r$, $O(d)$ for the orthogonal group, and $\mathfrak S_n$ for the set of permutations of $[n]$. We write $\langle u,v\rangle$ for the Euclidean inner product of two vectors, and $\langle M_1,M_2\rangle$ for the Frobenius inner product of two matrices of the same size. For a matrix $M$, $\|M\|_{\mathrm F}$ and $\|M\|_{\op}$ denote its Frobenius norm and operator norm. For $x\in\R$, let $x_+=\max\{x,0\}$. For probability measures $\mathbf P\ll\mathbf Q$, let $\chi^2(\mathbf P\Vert\mathbf Q)=\int(\mathrm d\mathbf P/\mathrm d\mathbf Q-1)^2\mathrm d\mathbf Q$. For positive sequences $a_n,b_n$, we write $a_n=O(b_n)$ or $a_n\lesssim b_n$ if $a_n/b_n$ is bounded, $a_n\asymp b_n$ if $a_n\lesssim b_n$ and $b_n\lesssim a_n$, and $a_n=o(b_n)$, $b_n=\omega(a_n)$ or $a_n\ll b_n$ if $a_n/b_n\to0$. Unless stated otherwise, constants may depend on fixed parameters, such as $p_0$ and a prescribed failure exponent, but not on $n,d,p,\rho$ within the stated ranges. All logarithms are natural. Throughout the paper, $C$ and $C'$ denote constants whose exact values may change from line to line.
 
The remainder of the paper is organized as follows. Section~\ref{sec:upper-bound} proves the information-theoretic upper bound (Theorem~\ref{thm:information-main}): Section~\ref{sec:upbd-high-dimensional} analyzes maximum edge overlap in high dimensions ($d\ge c_* n$), Section~\ref{sec:information-algorithm} develops reference-map Gram matching in moderate dimensions ($d\le c_0 n$), and Section~\ref{subsec:information-reconstruction} treats low dimensions via pointwise latent-vector reconstruction and joint alignment before assembling the three estimators. Section~\ref{sec:information-converses} proves the matching lower bound (Theorem~\ref{thm:intro-fixed-angle-converse}): Section~\ref{subsec:geometric-converse} establishes the geometric converse via short-cycle reflections (Proposition~\ref{prop:geometric}), and Section~\ref{rotc-subsec-converse} establishes the high-dimensional Gram-likelihood converse via posterior overlap (Proposition~\ref{prop:high-dimensional}). Technical proofs are deferred to the appendices: Appendices~\ref{app:adjacency-matching}, \ref{app:reference-matching}, and~\ref{app:reconstruction} prove the supporting estimates for the three upper-bound estimators, Appendix~\ref{app:lower-bounds} proves the technical lemmas for the lower bounds, and Appendix~\ref{app:technical} collects the concentration, spherical-harmonic, matrix, and Haar-moment tools used throughout.

\section{Information-theoretic upper bound}
\label{sec:upper-bound}\label{sec:information-upper}

 In this section we prove Theorem~\ref{thm:information-main} using three estimators. Section~\ref{sec:upbd-high-dimensional} handles high dimensions ($d\ge c_* n$) by maximizing the number of common edges; Section~\ref{sec:information-algorithm} handles moderate dimensions ($d\le c_0 n$) by matching Gram matrices estimated from centered common-neighbor counts; and Section~\ref{subsec:information-reconstruction} handles low dimensions ($n\ge Cd^7\log n$) by reconstructing and jointly aligning the latent vectors, before combining the three guarantees to conclude Theorem~\ref{thm:information-main}.

Throughout the proofs we use the centered edge kernel and the rescaled vectors
\begin{equation}\label{eq:centered-cap-kernel}
    h(u,v)=h_0(u,v)=\1_{ \{ \langle u,v\rangle\ge\tau_{p,d} \} }-p, \qquad x(u)=\sqrt d\,u.
\end{equation}
Thus $A_{ij}-p=h(u_i^A,u_j^A)$ for $i\ne j$. If $U$ is uniform on $\mathbb S^{d-1}$, then $\E[x(U)x(U)^\top]=I_d$. The degree-one multiplier of the kernel is
\begin{equation}\label{eq:degree-one-cap-multiplier}
    \lambda=\E[h(U,U')\langle U,U'\rangle]\asymp d^{-1/2},
\end{equation}
where $U,U'$ are independent and uniform on $\mathbb S^{d-1}$. The estimate for $\lambda$ is proved in Lemma~\ref{lem:cap-residual-bounds}.

\subsection{Recovery by maximum edge overlap in high dimensions}\label{sec:upbd-high-dimensional}

In this subsection we consider the regime $d\ge c_* n$ for a fixed constant $c_*>0$. Indeed, as in our companion paper \cite{HJLL2026}, the two graphs behave much like correlated Erd\H{o}s--R\'enyi graphs of the same edge density. For positively correlated Erd\H{o}s--R\'enyi graphs, the maximum likelihood estimator maximizes the number of common edges and attains the sharp exact-recovery threshold \cite[Theorem~4]{WXY2022}. We apply the same estimator here. For $\sigma\in\mathfrak S_n$, define the centered overlap score
\begin{equation}\label{eq:overlap-score}
    T(\sigma)=\sum_{i<j}(A_{ij}-p)(B_{\sigma(i),\sigma(j)}-p),
\end{equation}
and let
\begin{equation}\label{eq:overlap-estimator}
    \widehat\pi_{\mathrm{ov}}\in\argmax_{\sigma\in\mathfrak S_n}T(\sigma).
\end{equation}
We call $\widehat\pi_{\mathrm{ov}}$ the maximum overlap estimator. Since $\sum_{i<j}B_{\sigma(i),\sigma(j)}$ does not depend on $\sigma$, maximizing $T(\sigma)$ is the same as maximizing the number $\sum_{i<j}A_{ij}B_{\sigma(i),\sigma(j)}$ of common edges.

\begin{proposition}\label{prop:upbd-high-dimensional}
    Fix $p_0\in(0,1/2]$ and $c_*>0$. There are constants $\rho_0\in(0,1/2]$, depending only on $p_0$, and $C>0$, depending only on $p_0$ and $c_*$, such that the following holds. Suppose that $p\in[p_0,1-p_0]$ and
    \begin{equation}\label{eq:upbd-high-dimensional-condition}
        d\ge c_*n,\quad n\rho^4\ge C\log n.
    \end{equation}
    Let $\widehat\pi_{\mathrm{hd}}=\widehat\pi_{\mathrm{ov}}$ if $\rho\le\rho_0$, and let $\widehat\pi_{\mathrm{hd}}$ be the polynomial time estimator of \cite[Theorem~1.2]{HJLL2026} if $\rho>\rho_0$. Then $\widehat\pi_{\mathrm{hd}}=\pi$ with probability $1-o(1)$. If $\rho\le\rho_0$, then, with probability $1-o(1)$, $\pi$ is the unique maximizer in \eqref{eq:overlap-estimator}. \chg{The convergence is uniform over $p\in[p_0,1-p_0]$ and $\pi$.}
\end{proposition}

If $d\ge c_*n$, then $\log d/d\le\sqrt{\log n/n}$ for all large $n$, so the condition \eqref{eq:main-information-condition} of Theorem~\ref{thm:information-main} reduces to $n\rho^4\ge C^2\log n$, and Proposition~\ref{prop:upbd-high-dimensional} yields Theorem~\ref{thm:information-main} in this regime. The condition $n\rho^4\gtrsim\log n$ follows from a simple signal-to-noise calculation. For a permutation $\sigma$ moving $m$ vertices, the score gap $T(\pi)-T(\sigma)$ involves roughly $mn$ mismatched pairs and has mean of order $\rho^2 mn$. If those $mn$ edges were independent, the standard deviation would be of order $\sqrt{mn}$ and the gap would be negative with probability roughly $\exp(-cmn\rho^4)$; beating the at most $n^m$ permutations moving $m$ vertices in a union bound then requires $n\rho^4\gtrsim\log n$. In our setting, however, the edges are not jointly independent: beyond the cross-graph correlation present in correlated Erd\H{o}s--R\'enyi graphs, shared latent vectors couple edges within each graph. The main task of the proof is to control this geometric dependence and recover the tail bound $\exp(-cmn\rho^4)$ suggested by the independent-edge heuristic.

We now outline the proof of Proposition~\ref{prop:upbd-high-dimensional} for $\rho\le\rho_0$. The case $\rho>\rho_0$ follows from \cite[Theorem~1.2]{HJLL2026}. Let $B'=(B_{\pi(i),\pi(j)})_{i,j}$. For every $\sigma$, the score of $\sigma$ computed from $B'$ equals the score $T(\pi\circ\sigma)$ computed from $B$, and by \eqref{eq:observed-graphs} the matrix $B'$ has entries $\1_{\{\langle u_i^B,u_j^B\rangle\ge\tau_{p,d}\}}$ for $i\ne j$. Since the event that the true matching is the unique maximizer is invariant under this relabeling, we may assume $\pi=\id$. Then $A_{ij}-p=h(u_i^A,u_j^A)$ and $B_{ij}-p=h(u_i^B,u_j^B)$ for $i\ne j$, with $h$ from \eqref{eq:centered-cap-kernel}. For $\sigma\in\mathfrak S_n$, define the score gap and the number of moved vertices by
\begin{equation}\label{eq:overlap-score-gap}
    \Delta_\sigma=T(\id)-T(\sigma)=\sum_{i<j}\big(A_{ij}-A_{\sigma^{-1}(i),\sigma^{-1}(j)}\big)(B_{ij}-p),\quad m_\sigma=|\{i:\sigma(i)\ne i\}|,
\end{equation}
where the second expression for $\Delta_\sigma$ follows by reindexing the sum in $T(\sigma)$ over the pairs $\{\sigma(i),\sigma(j)\}$. If $\Delta_\sigma>0$ for every $\sigma\ne\id$, then $\pi=\id$ is the unique maximizer in \eqref{eq:overlap-estimator}. Every $\sigma\ne\id$ moves $m_\sigma\ge2$ vertices, and at most $n^m$ permutations move exactly $m$ vertices. Then our goal is to show that there is a constant $c>0$ such that
\[
    \P[\Delta_\sigma\le 0]\le \exp(-cm_\sigma n\rho^4).
\]

However, rare events can produce much larger fluctuations. For instance, if $u_1^B=\cdots=u_k^B$ (or if these $k$ vectors lie very close together), then $B_{i1}=\cdots=B_{ik}$ for $i>k$, raising the conditional variance of $\sum_{j=1}^k B_{ij}$ from $kp(1-p)$ to $k^2p(1-p)$. To exclude events, we introduce the high-probability spectral event
\begin{equation}\label{eq:overlap-event}
\mathcal E=
\Big\{
\Big\|\sum_{i=1}^n u_i^B(u_i^B)^\top\Big\|_{\mathrm{op}}
\le C_0(1+n/d)
\Big\}.
\end{equation}
Since $u_1^B,\ldots,u_n^B$ are independent and uniform on $\mathbb S^{d-1}$, Lemma~\ref{lem:overlap-event} in Appendix~\ref{app:adjacency-matching} gives $\P[\mathcal E^c]\le 2e^{-d}$ for a suitable absolute constant $C_0$. By the union bound
\begin{equation}\label{eq:overlap-union-bound}
    \P[\exists\sigma\ne\id:\Delta_\sigma\le0]\le\P[\mathcal E^c]+\sum_{m=2}^nn^m\max_{\sigma:m_\sigma=m}\P[\mathcal E\cap\{\Delta_\sigma\le0\}],
\end{equation}
it suffices to bound $\P[\mathcal E\cap\{\Delta_\sigma\le0\}]$ for each fixed $\sigma\ne\id$.

To bound $\P[\mathcal E\cap\{\Delta_\sigma\le0\}]$, we condition on the source cloud $u^A=(u_1^A,\ldots,u_n^A)$. By Definition~\ref{def:correlated-RGG}, $u_i^B=\rho u_i^A+\sqrt{1-\rho^2}w_i$. Conditional on $u^A$, the vectors $w_1,\ldots,w_n$ are independent, and $w_i$ is uniform on the unit sphere of $(u_i^A)^\perp$. We split $\Delta_\sigma$ into its conditional mean $\E[\Delta_\sigma\mid u^A]$ and the centered score gap $\Delta_\sigma-\E[\Delta_\sigma\mid u^A]$. The next lemma bounds the two parts. It also uses the analogous bound $\|\sum_iu_i^A(u_i^A)^\top\|_{\op}\le C_0(1+n/d)$ for the source cloud. Since this bound depends only on $u^A$, it is part of the event of probability $1-o(1)$ in part~(a) and a hypothesis in part~(b).

\begin{lemma}\label{lem:overlap-score-gap}
    Fix $p_0\in(0,1/2]$, and let $C_0$ be the absolute constant of Lemma~\ref{lem:overlap-event}. There are constants $\rho_0\in(0,1/2]$ and $c_1,C_1>0$, depending only on $p_0$, such that the following holds. Let $\pi=\id$ and $p\in[p_0,1-p_0]$.
    \begin{enumerate}[label=(\alph*)]
        \item Suppose that $d\ge C_1\log n$, $n\rho^4\ge C_1\log n$, $d\rho^2\ge2$ and $\rho\le\rho_0$. Then, with probability $1-o(1)$, $\|\sum_iu_i^A(u_i^A)^\top\|_{\op}\le C_0(1+n/d)$ and every $\sigma\ne\id$ satisfies
        \begin{equation}\label{eq:overlap-conditional-mean}
            \E[\Delta_\sigma\mid u^A]\ge c_1\rho^2m_\sigma n.
        \end{equation}
        \item Let $0\le\rho\le1$ and $d\ge3$, and suppose that $\|\sum_iu_i^A(u_i^A)^\top\|_{\op}\le C_0(1+n/d)$. Then every $\sigma\ne\id$ and $t>0$ satisfy
        \[
            \P\big[\mathcal E\cap\{\Delta_\sigma-\E[\Delta_\sigma\mid u^A]\le-t\}\mid u^A\big]\le\exp\Big(-\frac{t^2}{16C_0(1+n/d)m_\sigma n}\Big).
        \]
    \end{enumerate}
    \chg{The $o(1)$ term depends only on $p_0$.}
\end{lemma}

We prove Lemma~\ref{lem:overlap-event} and Lemma~\ref{lem:overlap-score-gap} in Appendix~\ref{app:adjacency-matching}. The two parts of Lemma~\ref{lem:overlap-score-gap} are established by different arguments, which we briefly summarize.

\begin{itemize}
\item \emph{Part (a).} By rotation invariance, $\E[B_{ij}-p\mid u^A]
=g_\rho(\langle u_i^A,u_j^A\rangle)$ for some function
$g_\rho$ on $[-1,1]$. Hence
\[
\E[\Delta_\sigma\mid u^A]
=\sum_{i<j}
\big(A_{ij}-A_{\sigma^{-1}(i),\sigma^{-1}(j)}\big)
g_\rho(\langle u_i^A,u_j^A\rangle).
\]
The degree-one term in the spherical harmonic expansion of
$g_\rho(s)$ is $\lambda d\rho^2s$, where
$\lambda\asymp d^{-1/2}$ is given by
\eqref{eq:degree-one-cap-multiplier}.
Since $\sum_{i<j}(A_{ij}-A_{\sigma^{-1}(i),\sigma^{-1}(j)})=0$,
\begin{align}
\sum_{i<j}
\big(A_{ij}-A_{\sigma^{-1}(i),\sigma^{-1}(j)}\big)
\langle u_i^A,u_j^A\rangle &=
\sum_{i<j}
\big(A_{ij}-A_{\sigma^{-1}(i),\sigma^{-1}(j)}\big)
\big(\langle u_i^A,u_j^A\rangle-\tau_{p,d}\big) \nonumber\\
&=
\sum_{\substack{i<j:\\
A_{ij}\ne A_{\sigma^{-1}(i),\sigma^{-1}(j)}}}
\big|\langle u_i^A,u_j^A\rangle-\tau_{p,d}\big|.
\label{eq:sec21-1}
\end{align}
The last equality follows from
$A_{ij}=\1_{\{\langle u_i^A,u_j^A\rangle\ge\tau_{p,d}\}}$.
Each summand in \eqref{eq:sec21-1} has typical size
$d^{-1/2}$: the inner product of two independent uniform
points on $\mathbb S^{d-1}$ fluctuates on this scale, and
$\tau_{p,d}=O(d^{-1/2})$.
For a permutation moving $m$ vertices, we expect order $mn$
mismatched pairs, suggesting that \eqref{eq:sec21-1} is of
order $mn/\sqrt d$. Multiplying by
$\lambda d\rho^2\asymp\rho^2\sqrt d$ gives a degree-one
contribution of order $\rho^2mn$.
The parts of $g_\rho$ of degree at least two have $L^2$ norm
at most of order $\rho^4$ when $d\rho^2\ge2$
(Lemma~\ref{itu-lem-exact-edge-margin} in
Appendix~\ref{app:adjacency-matching}).
So, for $\rho\le\rho_0$ and $n\rho^4\ge C\log n$, a concentration bound shows that they change the conditional mean by at
most a small multiple of $\rho^2m_\sigma n$.
This is why part (a) needs $\rho\le\rho_0$.

\item \emph{Part (b).}
Suppose that $\|\sum_iu_i^A(u_i^A)^\top\|_{\op}\le C_0(1+n/d)$.
We establish the conditional MGF bound
\[
\E\big[\1_{\mathcal E}
e^{\theta(\Delta_\sigma-\E[\Delta_\sigma\mid u^A])}
\mid u^A\big]
\le \exp\big(C\theta^2m_\sigma n(1+n/d)\big),
\quad \theta\in\R.
\]
Optimizing the bound over $\theta$ yields part (b).
To prove the MGF bound, we cut the vertex set at random: each
vertex lies in a set $I$ independently with probability $1/2$.
Let $D_I$ be the part of the centered score gap from the pairs
across the cut, that is, the pairs with exactly one vertex in $I$.
Since $\E_I[D_I]$ is half of the centered score gap, Jensen's
inequality bounds the MGF of the centered score gap at $\theta$
by the average over $I$ of the MGF of $D_I$ at $2\theta$.
This is the decoupling step of the standard proof of the
Hanson--Wright inequality (see, e.g.,
\cite[Section~6.1]{Vershynin2018}).
Conditional on the target vectors outside $I$, the pairs across
the cut split into independent groups, one for each target
vector in $I$.
On $\mathcal E$, the spherical product inequality of
Lemma~\ref{lem:spherical-product} bounds the MGF of each group
as if its terms were independent, up to the factor $C_0(1+n/d)$
in the variance proxy.
Integrating out the target vectors in $I$ leaves functions of
the projections of the target vectors outside $I$ onto the
source vectors in $I$.
The bound on the source cloud controls them in the same way.
See Appendix~\ref{app:adjacency-matching} for details.
\end{itemize}

If $d\ge c_*n$, then $1+n/d$ is bounded. Comparing the mean $\rho^2m_\sigma n$ with the variance proxy $(1+n/d)m_\sigma n$ gives the tail bound $\exp(-cm_\sigma n\rho^4)$. This bound beats the $n^{m_\sigma}$ permutations in \eqref{eq:overlap-union-bound} once $n\rho^4\ge C\log n$.

\begin{proof}[Proof of Proposition~\ref{prop:upbd-high-dimensional}]
    Let $\rho_0$, $c_1$ and $C_1$ be the constants of Lemma~\ref{lem:overlap-score-gap}. Let $S_*=(1+c_*)/c_*$. We prove the proposition with this $\rho_0$ and $C=\max\{C_1,48C_0S_*/c_1^2\}$, which depends only on $p_0$ and $c_*$. Assume \eqref{eq:upbd-high-dimensional-condition}.

    \emph{Case $\rho>\rho_0$.} Let $L$ be the constant of \cite[Theorem~1.2]{HJLL2026} for these $p_0$ and $\rho$. Since $d\ge c_*n\ge(\log n)^L$ for large $n$, \cite[Theorem~1.2]{HJLL2026} applies. It gives $\widehat\pi_{\mathrm{hd}}=\pi$ with probability $1-o(1)$, uniformly over $p\in[p_0,1-p_0]$ and $\pi$.

    \emph{Case $\rho\le\rho_0$.} Then $\widehat\pi_{\mathrm{hd}}=\widehat\pi_{\mathrm{ov}}$. As explained before \eqref{eq:overlap-score-gap}, we may assume $\pi=\id$. Then $1+n/d\le S_*$. Since $\rho\le1$, we have $d\rho^2\ge c_*n\rho^4\ge c_*C\log n$. So, for large $n$, we have $d\ge c_*n\ge\max\{C_1\log n,3\}$ and $d\rho^2\ge2$. Since also $n\rho^4\ge C_1\log n$ and $\rho\le\rho_0$, part~(a) of Lemma~\ref{lem:overlap-score-gap} applies. Let $\mathcal E_1$ be its event, on which $\|\sum_iu_i^A(u_i^A)^\top\|_{\op}\le C_0(1+n/d)$ and \eqref{eq:overlap-conditional-mean} holds for every $\sigma\ne\id$. It depends only on $u^A$, and $\P[\mathcal E_1^c]=o(1)$.

    The bound \eqref{eq:overlap-union-bound} holds with $\mathcal E$ replaced by any event. We use it with $\mathcal E\cap\mathcal E_1$. Lemma~\ref{lem:overlap-event} and part~(a) give $\P[(\mathcal E\cap\mathcal E_1)^c]\le2e^{-d}+\P[\mathcal E_1^c]=o(1)$. Fix $\sigma\ne\id$. Then
    \begin{align*}
        \P[\mathcal E\cap\mathcal E_1\cap\{\Delta_\sigma\le0\}]
        &\overset{\mathrm{(a)}}{=}\E\big[\1_{\mathcal E_1}\P[\mathcal E\cap\{\Delta_\sigma\le0\}\mid u^A]\big]\\
        &\overset{\mathrm{(b)}}{\le}\E\Big[\1_{\mathcal E_1}\P\big[\mathcal E\cap\{\Delta_\sigma-\E[\Delta_\sigma\mid u^A]\le-c_1\rho^2m_\sigma n\}\mid u^A\big]\Big]\\
        &\overset{\mathrm{(c)}}{\le}\exp\Big(-\frac{c_1^2m_\sigma n\rho^4}{16C_0S_*}\Big)\overset{\mathrm{(d)}}{\le}n^{-3m_\sigma},
    \end{align*}
    where $\mathrm{(a)}$ holds since $\mathcal E_1$ depends only on $u^A$; $\mathrm{(b)}$ holds since, on $\mathcal E_1$, \eqref{eq:overlap-conditional-mean} shows that $\Delta_\sigma\le0$ forces the centered score gap to be at most $-c_1\rho^2m_\sigma n$; $\mathrm{(c)}$ follows from part~(b) of Lemma~\ref{lem:overlap-score-gap} with $t=c_1\rho^2m_\sigma n$, which applies on $\mathcal E_1$, and from $1+n/d\le S_*$; and $\mathrm{(d)}$ follows from $n\rho^4\ge C\log n$ and $C\ge48C_0S_*/c_1^2$. Substituting this bound into \eqref{eq:overlap-union-bound} and using $\sum_{m\ge2}n^{-2m}\le2n^{-4}$ give
    \[
        \P[\exists\sigma\ne\id:\Delta_\sigma\le0]\le\P[(\mathcal E\cap\mathcal E_1)^c]+2n^{-4}=o(1).
    \]
    So $\pi=\id$ is the unique maximizer in \eqref{eq:overlap-estimator} with probability $1-o(1)$, and then $\widehat\pi_{\mathrm{hd}}=\pi$. The constants and the $o(1)$ terms depend only on $p_0$ and $c_*$. This gives the uniformity over $p\in[p_0,1-p_0]$ and $\pi$.
\end{proof}

\subsection{Recovery via reference maps}
\label{sec:information-algorithm}\label{itu-sec-upper}

In this subsection we consider the regime $d\le c_0 n$, where $c_0>0$ depends only on $p_0$. Here the maximum overlap estimator \eqref{eq:overlap-estimator} fails to achieve the optimal rate: when $d\ll n$, the variance  $(1+n/d)m_\sigma n$ in Lemma~\ref{lem:overlap-score-gap}(b) grows to order $m_\sigma n^2/d$, which together with the mean $\rho^2 m_\sigma n$ yields only the weaker tail bound $\exp(-cm_\sigma d\rho^4)$. The union bound over $n^{m_\sigma}$ permutations would then require $d\rho^4\gtrsim\log n$, far above $d\rho^2\gtrsim\log d$. This extra factor of $n/d$ comes directly from the strong coupling among edges that share a latent vector.

To deal with this challenge, we follow the Gram-estimation perspective of the intermediate regime in \cite{HJLL2026}: we first estimate each graph's latent Gram matrix using centered common-neighbor counts over reference sets of size $\Theta(d)$, and then maximize the Frobenius overlap between the two estimated Gram matrices.

\begin{rggalgorithm}{Matching centered common neighbor counts}
\label{alg:unrestricted-matching}
\noindent\textbf{Input:} $A,B,n,d,p$ and a constant $K_0>0$.\par
\noindent\textbf{Output:} a permutation $\widehat\pi$ of $[n]$, from source labels to target labels.
\begin{enumerate}
\item Let $r=\lceil K_0d\rceil$. If $3r>n$, return $\id$. Otherwise, let $T_a=\{(a-1)r+1,\ldots,ar\}$ for $a\in\{1,2,3\}$.
\item For $G\in\{A,B\}$, let $\widehat H^G_{ii}=0$ for $i\in[n]$. For $i\ne j$, let $\mathcal I_{ij}=\{a\in\{1,2,3\}:i,j\notin T_a\}$ and
\begin{equation}\label{eq:common-neighbor-gram}
 \widehat H^G_{ij}=\frac{1}{r|\mathcal I_{ij}|}\sum_{a\in\mathcal I_{ij}}\sum_{k\in T_a}(G_{ik}-p)(G_{jk}-p).
\end{equation}
\item Return a permutation $\widehat\pi$ that maximizes the score $\widehat T(\sigma)=\sum_{i\ne j}\widehat H^A_{ij}\widehat H^B_{\sigma(i),\sigma(j)}$ over $\sigma\in\mathfrak S_n$.
\end{enumerate}
\end{rggalgorithm}
For a matrix $M$ and $\sigma\in\mathfrak S_n$, let $M_\sigma=(M_{\sigma(i),\sigma(j)})_{i,j}$. Since both estimates have zero diagonal, $\widehat T(\sigma)=\langle\widehat H^A,\widehat H^B_\sigma\rangle$, the analogue of \eqref{eq:overlap-score}. Let $X$ be the $n\times d$ matrix with rows $x(u_i^A)^\top$ with $x$ from \eqref{eq:centered-cap-kernel}, and let 
\begin{equation}
    H:=XX^\top-\operatorname{diag}(XX^\top),
\end{equation}
where $\operatorname{diag}$ keeps only diagonal entries.
Thus $H_{ij}=d\langle u_i^A,u_j^A\rangle$ for $i\ne j$ and $H_{ii}=0$. We explain the algorithm for $\pi=\id$. The outline after Proposition~\ref{itu-prop-complete-low-dimensional-recovery} reduces the general case to this one. Fix $G\in\{A,B\}$, a reference set $T$ of size $r$ in $G$, and distinct vertices $i,j\notin T$.

\begin{itemize}
    \item \emph{The linear part of the kernel.}
    Recall that $G_{ik}-p=h(u_i^G,u_k^G)$ for $i\ne k$.
    By \eqref{eq:degree-one-cap-multiplier} and rotation invariance, the orthogonal projection of $h(u,\cdot)$ onto linear functions is $\lambda\langle x(u),x(\cdot)\rangle$.
    Lemma~\ref{lem:cap-residual-bounds} gives the details.
    Keeping this part in both factors of the centered common neighbor count gives
    \begin{equation}\label{eq:reference-linear-part}
        \frac{1}{r}\sum_{k\in T}
        \lambda\langle x(u_i^G),x(u_k^G)\rangle
        \lambda\langle x(u_j^G),x(u_k^G)\rangle
        =
        \lambda^2x(u_i^G)^\top
        \Big(\frac{1}{r}\sum_{k\in T}x(u_k^G)x(u_k^G)^\top\Big)x(u_j^G).
    \end{equation}

    \item \emph{Averaging over the reference vertices.}
    Since $\E[x(U)x(U)^\top]=I_d$, conditional on $u_i^G$ and $u_j^G$ the expression \eqref{eq:reference-linear-part} has mean $\lambda^2 d\langle u_i^G,u_j^G\rangle$ (which equals $\lambda^2 H_{ij}$ when $G=A$). Because all pairs $(i,j)$ share the same reference set $T$, expectation alone is not enough; taking $r=\lceil K_0 d\rceil$ with $K_0$ large ensures that the sample covariance $\frac1r\sum_{k\in T}x(u_k^G)x(u_k^G)^\top$ is close to $I_d$ in operator norm, so $\lambda^{-2}\widehat H^A$ approximates $H$ accurately in Frobenius norm across the entries incident to any vertex subset $S$. The higher-degree spherical harmonic components of $h$ are controlled in Appendix~\ref{app:raw-map}.

    \item \emph{Correlation across the two graphs.}
    By Definition~\ref{def:correlated-RGG}, the target vectors are conditionally independent given $u^A$ with $\E[u_i^B\mid u^A]=\rho u_i^A$, so $\E[d\langle u_i^B,u_j^B\rangle\mid u^A]=\rho^2 H_{ij}$ for all $i\ne j$. Since $\widehat H^B_{ij}$ estimates $\lambda^2 d\langle u_i^B,u_j^B\rangle$, its conditional expectation given $u^A$ is approximately $\rho^2$ times the source estimate $\widehat H^A_{ij}$.

    \item \emph{The identity maximizes the idealized score.}
    Replacing $\widehat H^A$ by $\lambda^2 H$ and $\widehat H^B$ by $\lambda^2\rho^2 H$ turns $\widehat T(\sigma)$ into $\lambda^4\rho^2\langle H,H_\sigma\rangle$. Because $\|H_\sigma\|_{\mathrm F}=\|H\|_{\mathrm F}$, the score gap between $\id$ and $\sigma$ simplifies to
    \[
        \lambda^4\rho^2
        \big(\langle H,H\rangle-\langle H,H_\sigma\rangle\big)
        =\frac{\lambda^4\rho^2}{2}\|H-H_\sigma\|_{\mathrm F}^2\ge 0.
    \]
\end{itemize}

The algorithm uses neither $\rho$ nor $\lambda$. The next proposition gives its recovery guarantee.

\begin{proposition}
\label{itu-prop-complete-low-dimensional-recovery}
Fix $p_0\in(0,1/2]$. There are constants $K_0,c_0,C>0$, depending only on $p_0$, such that the following holds. With this $K_0$, Algorithm~\ref{alg:unrestricted-matching} returns $\pi$ with probability $1-o(1)$ whenever $p\in[p_0,1-p_0]$ and
\begin{equation}\label{eq:reference-condition}
 d\le c_0n,\quad d\rho^2\ge C\log n,\quad n\rho^4\ge C\log n,\quad 0<\rho\le1.
\end{equation}
\chg{The convergence is uniform over $p\in[p_0,1-p_0]$ and $\pi$.}
\end{proposition}

We now outline the proof of Proposition~\ref{itu-prop-complete-low-dimensional-recovery}. By relabeling the vertices of $B$ according to $\pi$, we may assume without loss of generality that $\pi=\id$, while replacing the fixed sets $T_a$ in $B$ by arbitrary disjoint target reference sets $T_a^B=\pi^{-1}(T_a)$ of size $r$ (for $a\in\{1,2,3\}$).
For $\sigma\in\mathfrak S_n$, let $D=\lambda^{-2}(\widehat H^A_\sigma-\widehat H^A)$, and define the score gap as in \eqref{eq:overlap-score-gap}:
\begin{equation}\label{eq:reference-score-square}
 \Delta_\sigma=\lambda^{-4}\big(\widehat T(\id)-\widehat T(\sigma^{-1})\big)
 =-\langle D,\lambda^{-2}\widehat H^B\rangle=\frac{\rho^2}{2}\|D\|_{\mathrm F}^2-\langle D,\lambda^{-2}\widehat H^B-\rho^2\lambda^{-2}\widehat H^A\rangle.
\end{equation}
 Here the last equality follows from the fact that $\|\widehat H^A_\sigma\|_{\mathrm F}=\|\widehat H^A\|_{\mathrm F}$ implies $-\langle D,\lambda^{-2}\widehat H^A\rangle=\|D\|_{\mathrm F}^2/2$. It suffices to show that $\Delta_\sigma>0$ for every $\sigma\ne\id$. 

We split the last inner product in \eqref{eq:reference-score-square}
according to the three sets $T_a^B$.
For each $a$, conditional on $u^A$ and $(u_k^B)_{k\in T_a^B}$,
the vectors $(B_{ik})_{k\in T_a^B}$ are independent over
$i\notin T_a^B$. For $a\in\{1,2,3\}$, let $Y_a$ be the matrix with entries
\[
 (Y_a)_{ik}=\frac{B_{ik}-p}{\lambda\sqrt r},\quad i\notin T_a^B,\quad k\in T_a^B.
\]
By \eqref{eq:common-neighbor-gram}, $\lambda^{-2}\widehat H^B_{ij}$ is the average of $(Y_aY_a^\top)_{ij}$ over the sets $T_a^B$ that avoid $i$ and $j$. 

For each $a$, let $D_a$ have rows and columns indexed by
$[n]\setminus T_a^B$, with entries
\[
 (D_a)_{ij}
 =\frac{D_{ij}}
 {|\{b\in\{1,2,3\}:i,j\notin T_b^B\}|}.
\]
In inner products with $D_a$, we restrict the other matrix
to the same indices.
Thus each off-diagonal entry of $D$ is shared equally among
the reference sets that avoid its endpoints.
These weights agree with the averaging in
\eqref{eq:common-neighbor-gram}.
Splitting the first term of \eqref{eq:reference-score-square}
equally among the three sets therefore gives
\begin{equation}\label{eq:reference-gap-split}
 \Delta_\sigma=\sum_{a=1}^3\Delta_{\sigma,a},\quad
 \Delta_{\sigma,a}
 =\frac{\rho^2}{6}\|D\|_{\mathrm F}^2
 -\langle D_a,
 Y_aY_a^\top-\rho^2\lambda^{-2}\widehat H^A\rangle.
\end{equation}

As in \S\ref{sec:upbd-high-dimensional}, we condition on $u^A$
to analyze the score gap.
Here we also fix $(u_k^B)_{k\in T_a^B}$, which are shared by
the rows of $Y_a$.
Let $\mathcal F_a$ be the sigma field generated by these vectors
and $u^A$.
Given $\mathcal F_a$, the rows of $Y_a$ are independent.
Let $\mu_a=\E[Y_a\mid\mathcal F_a]$.
Expanding \eqref{eq:reference-gap-split} gives
\begin{align}
 \Delta_{\sigma,a}
 &=\frac{\rho^2}{6}\|D\|_{\mathrm F}^2
   +\rho^2\langle D_a,\lambda^{-2}\widehat H^A-H\rangle
   -\langle D_a,\mu_a\mu_a^\top-\rho^2H\rangle \notag\\
 &\quad-2\langle D_a\mu_a,Y_a-\mu_a\rangle
   -\langle D_a,(Y_a-\mu_a)(Y_a-\mu_a)^\top\rangle.
 \label{eq:reference-term-split}
\end{align}
The first line equals $\E[\Delta_{\sigma,a}\mid\mathcal F_a]$.
It consists of the signal and the two estimation errors,
from the source estimate and the target conditional means.
Conditional on $\mathcal F_a$, the remaining terms form a
quadratic polynomial in the independent centered rows of
$Y_a-\mu_a$.
A conditional sub-Gaussian bound for these rows allows us
to control this fluctuation by the Hanson--Wright inequality
in Lemma~\ref{itu-lem-block-hw}.

To bound $\E[\Delta_{\sigma,a}\mid\mathcal F_a]$, we control
the errors $\lambda^{-2}\widehat H^A-H$ and
$\mu_a\mu_a^\top-\rho^2H$ in \eqref{eq:reference-term-split}.
Since $D$ and $D_a$ vanish whenever both endpoints are fixed
by $\sigma$, only entries incident to moved vertices contribute.
Let $\|M\|_{\mathrm F,S}$ denote the Frobenius norm over entries
with at least one index in $S$.
Let $Q_a=[n]\setminus T_a^B$, and let $M_Q$ denote the
restriction of $M$ to $Q\times Q$.
Fix $\eta\in(0,1)$ and take $K_0$ sufficiently large in terms
of $p_0,\eta$.
For suitable constants $c,C>0$, the next two lemmas hold
whenever Algorithm~\ref{alg:unrestricted-matching} uses $K_0$,
$p\in[p_0,1-p_0]$ and $C\log n\le d\le cn$.

\begin{lemma}\label{lem:reference-source-gram}
With probability $1-o(1)$, simultaneously for every
$S\subseteq[n]$,
\[
 \|\lambda^{-2}\widehat H^A-H\|_{\mathrm F,S}
 \le\eta\sqrt{|S|nd},\quad
 \|\lambda^{-2}\widehat H^A\|_{\op}\le Cn.
\]
\end{lemma}

\begin{lemma}\label{lem:reference-target-mean}
Assume also that $\pi=\id$, $0<\rho\le1$ and $d\rho^2\ge C$.
Fix disjoint target reference sets of size $r$
and $a\in\{1,2,3\}$.
On an $\mathcal F_a$-measurable event of probability $1-o(1)$,
simultaneously for every $S\subseteq Q_a$,
\[
 \|\mu_a\mu_a^\top - \operatorname{diag}(\mu_a\mu_a^\top)-\rho^2H_{Q_a}\|_{\mathrm F,S}
 \le\eta\rho^2\sqrt{|S|nd},\quad
 \|\mu_a\|_{\op}\le C\rho\sqrt n.
\]
\end{lemma}

The constants $c,C$ and the $o(1)$ terms depend only on
$p_0,\eta,K_0$.
The proofs of Lemmas~\ref{lem:reference-source-gram} and~\ref{lem:reference-target-mean} are deferred to Appendices~\ref{app:raw-map}
and~\ref{app:local-gram}, respectively.
\begin{lemma}\label{lem:reference-score-gap}
There are constants $K_0,c_0,c_1,C_1>0$, depending only on
$p_0$, such that the following holds.
Assume Algorithm~\ref{alg:unrestricted-matching} uses $K_0$, $p\in[p_0,1-p_0]$, and
\[
 0<\rho\le1,\quad
 d\le c_0n,\quad d\rho^2\ge C_1\log n.
\]
Fix disjoint target reference sets of size $r$ and
$a\in\{1,2,3\}$.
On an $\mathcal F_a$-measurable event of probability $1-o(1)$,
every $\sigma\ne\id$ satisfies
\begin{enumerate}[label=(\alph*)]
\item
$\E[\Delta_{\sigma,a}\mid\mathcal F_a]
\ge\rho^2\|D\|_{\mathrm F}^2/8
\ge c_1\rho^2m_\sigma nd$;
\item
$\P\big[\Delta_{\sigma,a}
-\E[\Delta_{\sigma,a}\mid\mathcal F_a]
\le-\rho^2\|D\|_{\mathrm F}^2/8
\mid\mathcal F_a\big]
\le2\exp\big(-c_1m_\sigma\min\{n\rho^4,d\rho^2\}\big)$.
\end{enumerate}
\chg{The $o(1)$ term depends only on $p_0$, and not on the target reference sets.}
\end{lemma}
\chg{\emph{Proof sketch of Lemma~\ref{lem:reference-score-gap}.}} Choose $\eta$ sufficiently small and $K_0$
sufficiently large in
Lemmas~\ref{lem:reference-source-gram}
and~\ref{lem:reference-target-mean}.
The estimates below hold on a common $\mathcal F_a$-measurable
event of probability $1-o(1)$.

For part~(a), fix $\sigma\ne\id$, and let $S$ be the set of
vertices moved by $\sigma$.
Lemma~\ref{itu-lem-robust-asymmetry} and Cauchy--Schwarz give
$\|H_\sigma-H\|_{\mathrm F}\gtrsim\sqrt{m_\sigma nd}$.
Lemma~\ref{lem:reference-source-gram} controls the error in
estimating this difference,
\[
 \|D-(H_\sigma-H)\|_{\mathrm F}
 \le 2\eta\sqrt{m_\sigma nd}.
\]
Thus $\|D\|_{\mathrm F}\gtrsim\sqrt{m_\sigma nd}$ for small $\eta$.
The first line of \eqref{eq:reference-term-split} is the
conditional mean. Since $D_a$ has zero diagonal, is supported
on entries incident to $S$, and satisfies
$\|D_a\|_{\mathrm F}\le\|D\|_{\mathrm F}$, the two Gram
approximation lemmas bound each error term in that line by
$\eta\rho^2\sqrt{m_\sigma nd}\|D\|_{\mathrm F}$ in absolute value.
Consequently,
\begin{align*}
 \E[\Delta_{\sigma,a}\mid\mathcal F_a]
 &\ge \frac{\rho^2}{6}\|D\|_{\mathrm F}^2
      -2\eta\rho^2\sqrt{m_\sigma nd}\|D\|_{\mathrm F}\ge \frac{\rho^2}{8}\|D\|_{\mathrm F}^2
 \gtrsim \rho^2m_\sigma nd.
\end{align*}

For part~(b), the last two terms of
\eqref{eq:reference-term-split} form a centered quadratic
polynomial in the conditionally independent rows of $Y_a-\mu_a$.
On the event
$\|\sum_{k\in T_a^B}u_k^B(u_k^B)^\top\|_{\op}\le Cr/d$,
Lemma~\ref{itu-lem-bounded-projection} gives these rows a
conditional sub-Gaussian parameter bounded by a constant.
The Hanson--Wright inequality in Lemma~\ref{itu-lem-block-hw}
therefore gives, for $t>0$,
\[
 \P\big[
 \Delta_{\sigma,a}-\E[\Delta_{\sigma,a}\mid\mathcal F_a]
 \le -t \mid\mathcal F_a
 \big]
 \le 2\exp\Bigg(
 -c\min\Bigg\{
 \frac{t^2}{
 r\|D_a\|_{\mathrm F}^2+\|D_a\mu_a\|_{\mathrm F}^2},
 \frac{t}{\|D_a\|_{\op}}
 \Bigg\}\Bigg).
\]
Here the case $D_a=0$ is immediate.
Since $r\asymp d$, the two Gram approximation lemmas and
Lemma~\ref{lem:reference-weights} give
\[
 r\|D_a\|_{\mathrm F}^2\le Cd\|D\|_{\mathrm F}^2,\quad
 \|D_a\mu_a\|_{\mathrm F}^2\le C\rho^2n\|D\|_{\mathrm F}^2,\quad
 \|D_a\|_{\op}\le Cn.
\]
Taking $t=\rho^2\|D\|_{\mathrm F}^2/8$ and using part~(a),
the exponent is bounded below, up to a constant, by
\[
 \min\Bigg\{
 \frac{\rho^4\|D\|_{\mathrm F}^2}{d+n\rho^2},
 \frac{\rho^2\|D\|_{\mathrm F}^2}{n}
 \Bigg\}
 \gtrsim
 m_\sigma\min\{n\rho^4,d\rho^2\}.
\]
This proves part~(b).
See Appendix~\ref{app:reference-proof} for the detailed proof.

\begin{proof}[Proof of Proposition~\ref{itu-prop-complete-low-dimensional-recovery}]
Let $K_0$, $c_0$, $c_1$ and $C_1$ be the constants of Lemma~\ref{lem:reference-score-gap}, where we decrease $c_0$ if needed so that $c_0\le1/(8K_0)$. We prove the proposition with these $K_0$ and $c_0$ and with $C=\max\{C_1,3/c_1\}$. Assume \eqref{eq:reference-condition}. Since the claim is asymptotic, we may assume $n\ge5$. Then $r\le K_0d+1\le n/8+1$, so $3r\le n$ and the algorithm reaches its last step. By the reduction before \eqref{eq:reference-score-square}, we may assume $\pi=\id$, with arbitrary disjoint target reference sets.

Fix $a\in\{1,2,3\}$. Since $C\ge C_1$, Lemma~\ref{lem:reference-score-gap} applies. Let $\mathcal G_a$ be its event. Fix $\sigma\ne\id$, and let $m=m_\sigma$. On $\mathcal G_a$, Lemma~\ref{lem:reference-score-gap}(a) shows that $\Delta_{\sigma,a}\le0$ implies $\Delta_{\sigma,a}-\E[\Delta_{\sigma,a}\mid\mathcal F_a]\le-\rho^2\|D\|_{\mathrm F}^2/8$. Hence
\begin{align*}
 \P[\mathcal G_a\cap\{\Delta_{\sigma,a}\le0\}]
 &\overset{\mathrm{(a)}}{\le}2\exp\big(-c_1m\min\{n\rho^4,d\rho^2\}\big)\overset{\mathrm{(b)}}{\le}2n^{-3m},\\
 \P[\exists\sigma\ne\id:\Delta_{\sigma,a}\le0]
 &\overset{\mathrm{(c)}}{\le}\P[\mathcal G_a^c]+\sum_{m=2}^nn^m\cdot2n^{-3m}=o(1),
\end{align*}
where $\mathrm{(a)}$ follows from Lemma~\ref{lem:reference-score-gap}(b), since $\mathcal G_a$ is $\mathcal F_a$-measurable; $\mathrm{(b)}$ uses $\min\{n\rho^4,d\rho^2\}\ge C\log n$ and $C\ge3/c_1$; and $\mathrm{(c)}$ is a union bound over the at most $n^m$ permutations that move $m$ vertices, as in \eqref{eq:overlap-union-bound}. By \eqref{eq:reference-gap-split} and a union bound over $a$, with probability $1-o(1)$, $\Delta_\sigma>0$ for every $\sigma\ne\id$. Then $\id$ is the unique maximizer of $\widehat T$, and the algorithm returns $\pi$. \chg{Since the $o(1)$ terms depend only on $p_0$, and not on the target reference sets, the convergence is uniform over $p\in[p_0,1-p_0]$ and $\pi$.}
\end{proof}
\subsection{Recovery by reconstructing and aligning latent features}
\label{subsec:information-reconstruction}\label{sec:information-joint-alignment}

The estimator of \S\ref{sec:information-algorithm} requires $d\rho^2\ge C\log n$. When $\log d=o(\log n)$, the threshold \eqref{eq:information-threshold} needs only $d\rho^2\gtrsim\log d$. In low dimension, even unrelated vertices can have a large inner product by chance. A wrong permutation can then score well when we compare the two estimated Gram matrices. We therefore use a different method to estimate the individual latent vectors more accurately.
Consider either graph and let $X_1,\ldots,X_n$ denote its latent vectors. Since a common orthogonal transformation preserves all edges, we measure the reconstruction error up to such a transformation.

\begin{proposition}\label{loo-full}\label{prop:graph-pointwise-reconstruction}
Fix $p_0\in(0,1/2]$ and let $C=C(p_0)$ be sufficiently large. Suppose $p\in[p_0,1-p_0]$, $d\ge C\log n$, and $n\ge Cd^5(\log n)^2$. There is an estimator based on $A,p,d$ that returns unit vectors $\widehat u_1^A,\ldots,\widehat u_n^A$ satisfying
\begin{equation}\label{loo-max-bound}
 \P\Big[\inf_{O\in O(d)}\max_{i\le n}\|\widehat u_i^A-Ou_i^A\|
 \le C\frac{d^4(\log n)^2}{n}\Big] \ge 1-n^{-2}.
\end{equation}
\end{proposition}

The proof is given in Appendices~\ref{app:coarse-reconstruction}--\ref{app:pointwise-reconstruction}. Applying the same estimator to $B$ in its observed vertex order yields unit vectors $\widehat u_1^B,\ldots,\widehat u_n^B$ such that, by \eqref{eq:observed-graphs}, $\widehat u_{\pi(i)}^B$ approximates $u_i^B$ uniformly up to a common orthogonal transformation. We then align the two reconstructed clouds by minimizing the worst-case angle discrepancy over permutations and contractions:
\begin{equation}\label{ial-eq-joint-estimator}
 \widehat\pi\in\argmin_{\sigma\in\mathfrak S_n}
 \min_{\|M\|_{\op}\le1}\max_{i\le n}
 |\langle\widehat u_i^A,M\widehat u_{\sigma(i)}^B\rangle-\rho|.
\end{equation}
For the true permutation $\pi$, choosing $M$ to be the true relative rotation bounds the objective in \eqref{ial-eq-joint-estimator} by twice the reconstruction error in \eqref{loo-max-bound}; any competing permutation must fit all $n$ pairs to this precision with a single contraction $M$. This leads to the following recovery guarantee.

\begin{proposition}\label{ial-prop-small-dimension-alignment}
Fix $p_0\in(0,1/2]$ and let $C=C(p_0)$ be sufficiently large. Suppose $p\in[p_0,1-p_0]$, $0<\rho\le1/2$, and
\[
 d\ge C\log n,\quad n\ge Cd^7\log n,\quad d\rho^2\ge C\log d.
\]
Then, uniformly over $\pi\in\mathfrak S_n$ and the stated parameter range, the estimator~\eqref{ial-eq-joint-estimator} satisfies
\[
 \P[\widehat\pi=\pi]=1-o(1).
\]
\end{proposition}

The proof of Proposition~\ref{ial-prop-small-dimension-alignment} is given in Appendix~\ref{app:joint-alignment}. Proposition~\ref{ial-prop-small-dimension-alignment} closes the gap left by
Propositions~\ref{prop:upbd-high-dimensional}
and~\ref{itu-prop-complete-low-dimensional-recovery} in the regime
$d=n^{o(1)}$, where the information-theoretic threshold is
$\rho^2\asymp\log d/d$.
We are now ready to prove Theorem~\ref{thm:information-main}.

\begin{proof}[Proof of Theorem~\ref{thm:information-main}]
By \eqref{eq:main-information-condition}, the hypotheses give $d\ge C\log n$,
$d\rho^2\ge C\log d$, and $n\rho^4\ge C^2\log n$.
Let $C_J$ be the constant in Proposition~\ref{ial-prop-small-dimension-alignment}.
If $\rho\le 1/2$ and $n\ge C_Jd^7\log n$,
Proposition~\ref{ial-prop-small-dimension-alignment} gives exact recovery.

In the remaining regime, $d\rho^2\ge (C/8)\log n$ for all large $n$.
Indeed, if $\rho>1/2$, then $d\rho^2>d/4\ge (C/4)\log n$.
If $n<C_Jd^7\log n$, then $\log d\ge (\log n)/8$,
so the bound follows from $d\rho^2\ge C\log d$.

Let $c_0$ be the constant in Proposition~\ref{itu-prop-complete-low-dimensional-recovery}.
Taking $C=C(p_0)$ sufficiently large, we apply
Proposition~\ref{itu-prop-complete-low-dimensional-recovery} when $d\le c_0n$
and Proposition~\ref{prop:upbd-high-dimensional} with $c_*=c_0$ when $d>c_0n$.
In all three cases, $\P[\widehat\pi=\pi]=1-o(1)$ uniformly over
$p\in[p_0,1-p_0]$ and $\pi$.
\end{proof}

\needspace{8\baselineskip}
\section{Information-theoretic lower bound}\label{sec:information-converses}

\subsection{Overview of the proof}

The two terms $(\log d)/d$ and $\sqrt{(\log n)/n}$ in
\eqref{eq:information-threshold} arise from different obstructions.
We prove the lower bound by treating the following regimes separately.
\begin{itemize}
    \item[(I)] Below a sufficiently small constant multiple of $(\log d)/d$,
    partial recovery is impossible even when the source latent vectors
    $\{u_i^A:i\in[n]\}$ are revealed in addition to the target graph $B$.
    \item[(II)] Below a sufficiently small constant multiple of
    $\sqrt{(\log n)/n}$, partial recovery is impossible even when both Gram
    matrices are observed in their respective vertex labels, in the
    dimensional range specified in Proposition~\ref{prop:high-dimensional}.
\end{itemize}
We first state the geometric converse corresponding to Part~(I).
\begin{proposition}\label{prop:geometric}
    There is an absolute constant $C>0$ with the following property. Let the hidden permutation $\pi$ be uniform on $\mathfrak S_n$, independently of the latent pairs. Suppose that
    \begin{equation}\label{eq:geo-regime}
        C (\log n)^3\le d\le n^2, \qquad \rho^2\le \frac{\log d}{C d}.
    \end{equation}
    Let $\mathcal P_{\mathsf{geo}}$ be the class of (randomized) estimators $\widehat\pi\in\mathfrak S_n$ that are measurable with respect to $\{ u_i^A:1 \le i \le n \}$ and $B$. Then 
    \begin{equation}\label{eq:geo-fraction-converse}
        \sup_{ \widehat\pi \in \mathcal P_{\mathsf{geo}} } \Big\{ \E\big[ \ov(\widehat\pi,\pi) \big] \Big\} \to 0.
    \end{equation}
\end{proposition}
For Part~(II), we prove the following converse for observations of the Gram matrices. 
\begin{proposition}\label{prop:high-dimensional}
    \chg{Let the hidden permutation $\pi$ be uniform on $\mathfrak S_n$, independently of the latent pairs.} Define the observed Gram matrices by
    \[
        A^{\mathsf{Gram}}_{i,j}=\langle u_i^A,u_j^A\rangle,
        \qquad
        B^{\mathsf{Gram}}_{\pi(i),\pi(j)}=\langle u_i^B,u_j^B\rangle.
    \]
    Let $\mathcal P_{\mathsf{gram}}$ denote the class of (randomized)
    estimators $\widehat\pi\in\mathfrak S_n$ based on
    $(A^{\mathsf{Gram}},B^{\mathsf{Gram}})$.
    There is an absolute constant $C>0$ such that if
    \begin{equation}\label{eq:high-d-regime}
         d\ge C \sqrt{n},\qquad \rho^4 \le \frac{\log n}{C n},
    \end{equation}
    then 
    \begin{equation}\label{eq:high-d-no-overlap}
        \sup_{ \widehat\pi \in \mathcal P_{\mathsf{gram}} } \Big\{ \E\big[ \ov(\widehat\pi,\pi) \big] \Big\} \to 0.
    \end{equation}
\end{proposition}

\begin{proof}[Proof of Theorem~\ref{thm:intro-fixed-angle-converse}]
Choose $C$ sufficiently large and $c>0$ sufficiently small relative to
the constants in Propositions~\ref{prop:geometric} and~\ref{prop:high-dimensional}.
If $(\log d)/d\ge\sqrt{(\log n)/n}$, then $d\le n^2$ for all sufficiently
large $n$. The assumptions of the theorem therefore imply
\eqref{eq:geo-regime}, and Proposition~\ref{prop:geometric} applies.
Otherwise, $\sqrt{(\log n)/n}>(\log d)/d$ and $d\ge C(\log n)^3$ imply
$d\ge C\sqrt n$ for all sufficiently large
$n$. Indeed, on the interval $C(\log n)^3\le d\le
C\sqrt n$, the decreasing function
$(\log d)/d$ is larger than $\sqrt{(\log n)/n}$ for all large $n$.
In this second case, $\rho^4\le c^2(\log n)/n$, so
\eqref{eq:high-d-regime} holds and Proposition~\ref{prop:high-dimensional}
applies. In either case, the optimal expected recovered fraction tends
to zero, even with the additional observations in the corresponding
proposition. Hence partial recovery from $(A,B)$ is impossible.
\end{proof}

\subsection{Lower bound by geometric obstruction}\label{subsec:geometric-converse}

In this subsection we prove Proposition~\ref{prop:geometric}. Our strategy is to construct permutations $\tau$ supported on short cycles together with perturbed target vectors $\{(u_i^B(\tau))':1\le i\le n\}$ that preserve the joint conditional law given $(u^A,B)$:
\[
    \Big\{ \pi, \{ u_i^B:1 \le i \le n \} \Big\} \overset{d}{=} \Big\{ \tau \circ \pi, \{ (u_i^B(\tau))':1 \le i \le n \} \Big\} \mbox{ given } ((u_i^A)_{1 \le i \le n},B).
\]
Intuitively, any estimator $\widehat{\pi}$ then has the same statistical accuracy as $\tau\circ\widehat{\pi}$. Producing many such cycles $\tau$ that map each vertex $i$ to many distinct images implies
\begin{equation}{\label{eq:coordinate-wise-err-bound}}
    \forall i \in [n], \quad \sup_{\widehat{\pi} \in \mathcal P_{\mathsf{geo}}} \Big\{ \chg{\P\big[ \widehat{\pi}(i)=\pi(i) \big]} \Big\} = o(1),
\end{equation}
and averaging \eqref{eq:coordinate-wise-err-bound} over $i\in[n]$ immediately yields Proposition~\ref{prop:geometric}.

We now carry out this argument formally. First, we reduce to the case $\pi=\id$ by symmetrization. For $\sigma\in\mathfrak S_n$, write $B^{[\sigma]}_{jk}=B_{\sigma(j),\sigma(k)}$. Given any estimator $\widehat{\pi} \in \mathcal P_{\mathsf{geo}}$, choose an independent uniform $\sigma\in\mathfrak S_n$ and set $\widehat{\pi}^{\star} := \sigma \circ \widehat{\pi}(u^A,B^{[\sigma]})$.
Symmetrization preserves the success probability at every source vertex, $\P[\widehat\pi(i)=\pi(i)] =\P[\widehat\pi^\star(i)=\pi(i)]$, and produces an equivariant estimator in the class $\mathcal P_{\mathsf{geo}}^\star$ of estimators $\widehat\pi\in\mathcal P_{\mathsf{geo}}$ satisfying $\widehat\pi(u^A,B^{[\sigma]})\overset{d}{=} \sigma^{-1}\circ\widehat\pi(u^A,B)$ for every $\sigma\in\mathfrak S_n$. Thus we may assume without loss of generality that $\pi=\id$.

 We now define the cycle reflections. For distinct source vertices $j,k$, let
\[
    H_{jk} = I_d - \frac{2}{\|u_j^A-u_k^A\|^2} (u_j^A-u_k^A)(u_j^A-u_k^A)^{\top}
\]
be the orthogonal reflection exchanging $u_j^A$ and $u_k^A$, and put $H_{jj}=I_d$. For a permutation $\tau$ consisting of one cycle of length $L$ and fixing every other vertex, define the transformed target vectors by $(u_j^B)'=H_{j,\tau(j)}u_{\tau(j)}^B$.
Let $B'(\tau)$ be the target graph generated by this transformed state: it has zero diagonal, and
\begin{equation}\label{eq:geo-transformed-graph}
    B'(\tau)_{\tau(j),\tau(k)} =\1 \big\{ \langle (u_j^B)',(u_k^B)' \rangle \ge \tau_{p,d} \big\}, \qquad j\ne k.
\end{equation}
The new pair at source vertex $j$ satisfies $\langle u_j^A,(u_j^B)'\rangle =\langle u_{\tau(j)}^A,u_{\tau(j)}^B\rangle=\rho$ exactly. Fix a root $i$ and let $\mathcal C_i$ be the collection of these $L$-cycles containing $i$. For a target approximation error $\varepsilon_n$ to be chosen later, define the event
\[
    F_\tau = \left\{ |\langle u_j^A,u_{\tau(j)}^B\rangle-\rho| \le \varepsilon_n\text{ for every } j \text{ on } \tau \right\}.
\]
We say $\tau \in \mathcal C_i$ is a \emph{bad cycle} if $F_{\tau}$ holds and $B'(\tau)=B$\chg{, and let $\mathcal B_i$ be the set of bad cycles:}
\[
    \mathcal B_i=\Big\{ \tau\in\mathcal C_i: F_\tau\text{ holds and } B'(\tau)=B \Big\}.
\]

We then show that $|\mathcal B_i|$ diverges with high probability. For a fixed false pair $j\ne k$, $\langle u_j^A,u_k^B\rangle$ is a \chg{sub-Gaussian} variable with variance $O(1/d)$. \chg{Combined with $\rho^2 \ll \log d/d$, this gives}
\[
    \chg{\P\Big[ \big| \langle u_j^A,u_k^B\rangle-\rho \big| \le \varepsilon_n \Big]} \asymp \varepsilon_n\sqrt d\,e^{-d\rho^2/2}.
\]
Thus, we expect that 
\[
    \E\Big[ \#\big\{ \tau\in\mathcal C_i: F_\tau \mbox{ holds} \big\} \Big] \asymp n^{L-1} \cdot \Big( \varepsilon_n\sqrt d\,e^{-d\rho^2/2} \Big)^L = n^{-1} \cdot \Big( \varepsilon_n n\sqrt d\,e^{-d\rho^2/2} \Big)^L = \omega(1)
\]
for the choice of $\varepsilon_n$ and $L$ in Lemma~\ref{lem:geo-bad-cycle-moments}. Moreover, on $F_\tau$, whenever $\{ u_i^A: 1 \le i \le n \}$ are pairwise nearly orthogonal, we have
\[
    \big\| (u_j^B)'-u_{\tau(j)}^B \big\| =\frac{2|\langle u_j^A,u_{\tau(j)}^B\rangle-\rho|}{\|u_j^A-u_{\tau(j)}^A\|} \lesssim \varepsilon_n.
\]
Next we estimate the probability that any edge flips under this perturbation, i.e., that $B'(\tau)\ne B$ on $F_\tau$. Since $(u_j^B)'=u_j^B$ for every $j\notin\tau$, a discrepancy $B'(\tau)_{j,k}\ne B_{j,k}$ requires either (1) one endpoint $j\in\tau$ and one endpoint $k\notin\tau$, or (2) both endpoints $j,k\in\tau$. In case~(1), because $\|(u_j^B)'-u_{\tau(j)}^B\|=O(\varepsilon_n)$, averaging over the independent vector $u_k^B$ gives $\P[B'(\tau)_{j,k}\ne B_{j,k}]=O(\varepsilon_n)$. In case~(2), both endpoints move by $O(\varepsilon_n)$ and the conditional inner-product density is $O(\sqrt d)$, giving $\P[B'(\tau)_{j,k}\ne B_{j,k}]=O(\varepsilon_n\sqrt d)$. Summing over all $O(nL)$ pairs in case~(1) and $O(L^2)$ pairs in case~(2), Lemma~\ref{lem:geo-graph-stability} shows that, under the coherence condition on the cycle sources,
\[
     \chg{\P\big[B'(\tau)\ne B\mid (u_j^A)_{j\text{ on }\tau},F_\tau\big]} \le C\big(nL\varepsilon_n+L^2\varepsilon_n\sqrt d\big)=o(1).
\]
Consequently, we expect $|\mathcal B_i|\to\infty$ with high probability for every $i\in[n]$. To make this heuristic rigorous and verify that the images $\tau(i)$ are well spread out, we perform a truncated first- and second-moment calculation on the high-probability coherence event
\begin{equation}{\label{eq:def-event-Omega}}
    \Omega=\left\{ \max_{j\ne k} |\langle u_j^A,u_k^A\rangle| \le 4\sqrt{\frac{\log n}{d}} \right\}.
\end{equation}
The following lemma shows that $\Omega$ holds with probability $1-o(1)$.
\begin{lemma}{\label{lem:Omega-is-typical}}
    We have $\chg{\P[\Omega]}=1-o(1)$.
\end{lemma}
\begin{proof}
Condition on $u_j^A$ and apply Lemma~\ref{lem:spherical-concentration}
to $\langle u_j^A,u_k^A\rangle$, whose conditional mean is zero.
A union bound gives
\begin{equation*}
 \chg{\P[\Omega^c]}
 \le 2n^2\exp\left\{-\frac{8(d-1)}{d}\log n\right\}
 =2n^{-6+8/d}=o(1).  \qedhere
\end{equation*}
\end{proof}
The following lemma bounds the number of bad cycles from below and controls
how many of them send the root to the same vertex. Its proof is given in
\chg{Appendix~\ref{sec:cycle-proof}}.
\begin{lemma}\label{lem:geo-bad-cycle-moments}
    Set
    \[
        \varepsilon_n=\frac{d^{-1/3}}n, \qquad L=\left\lceil \frac{32\log n}{\log d} \right\rceil.
    \]
    Under the assumptions of Proposition~\ref{prop:geometric}, there is a deterministic sequence $v_n\to\infty$ such that, uniformly in $i\in[n]$,
    \begin{equation}\label{eq:geo-bad-cycle-moments}
        \chg{\P\Big[ |\mathcal B_i|<v_n;\Omega \Big]}=o(1), \qquad \sum_{j=1}^n \E\Big[ |\{ \tau\in\mathcal B_i:\tau(i)=j \}|^2 \1_\Omega \Big]=o(v_n^2).
    \end{equation}
\end{lemma}
Now we can finish the proof of Proposition~\ref{prop:geometric}.
\begin{proof}[Proof of Proposition~\ref{prop:geometric}]
    Write
    \[
        D_i=\1_\Omega|\mathcal B_i|,\qquad N_{ij}=\1_\Omega|\{\tau\in\mathcal B_i:\tau(i)=j\}|.
    \]
    Fix a symmetrized estimator $\widehat{\pi} \in \mathcal P_{\mathsf{geo}}^\star$ and $i \in [n]$. Let $a_{ij}(u^A,B)=\chg{\P[\widehat{\pi}(i)=j \mid u^A,B]}$. Since $\widehat{\pi} \in \mathcal P_{\mathsf{geo}}^\star$,
    \[
        a_{ij}(u^A,B^{[\sigma]})=a_{i,\sigma(j)}(u^A,B),\quad \sum_{j=1}^n a_{ij}(u^A,B)=1.
    \]
Let $T_\tau$ be the map that replaces each $u_j^B$ by $(u_j^B)'$ and
keeps $u^A$. Let $E_\tau=\Omega\cap\{\tau\in\mathcal B_i\}$.
Each reflection maps its uniform latitude onto the required latitude.
The target vectors remain conditionally independent, so $T_\tau$
preserves their law given $u^A$.
Moreover, $T_\tau^{-1}=T_{\tau^{-1}}$ and
$T_\tau(E_\tau)=E_{\tau^{-1}}$.
The inverse transformation reverses the strip constraints and the graph
equality, while fixing $\Omega$.
On $E_\tau$, \eqref{eq:geo-transformed-graph} identifies the transformed
graph in its aligned labels as $B^{[\tau]}$.
Changing variables by $T_{\tau^{-1}}$ and using equivariance yields
\begin{align*}
 \E[D_i a_{ii}(u^A,B)]
 =\E\Big[\sum_{\tau\in\mathcal C_i}
       \1_{E_{\tau^{-1}}}a_{i,\tau^{-1}(i)}(u^A,B)\Big]
 =\E\Big[\sum_{j=1}^n N_{ij}a_{ij}(u^A,B)\Big]
 \le\E[\max_jN_{ij}].
\end{align*}
Note that $\P[\widehat\pi(i)=i]=\E[a_{ii}(u^A,B)]$.
Since $0\le a_{ii}\le1$, we have
$a_{ii}\le\1\{D_i<v_n\}+D_ia_{ii}/v_n$.
Taking expectations gives
\begin{align*}
 \P[\widehat\pi(i)=i]
 \overset{\mathrm{(a)}}{\le}\P[D_i<v_n]+\frac{\E[\max_jN_{ij}]}{v_n}
 \overset{\mathrm{(b)}}{\le}\P[D_i<v_n]
     +\frac1{v_n}\Big(\sum_j\E[N_{ij}^2]\Big)^{1/2}
 \overset{\mathrm{(c)}}{=}o(1),
\end{align*}
where $\mathrm{(a)}$ uses the bound on $\E[D_ia_{ii}(u^A,B)]$;
$\mathrm{(b)}$ uses Cauchy--Schwarz and
$\max_jN_{ij}^2\le\sum_jN_{ij}^2$;
$\mathrm{(c)}$ follows from Lemmas~\ref{lem:Omega-is-typical}
and~\ref{lem:geo-bad-cycle-moments}.
The bounds are uniform in the root and the estimator.
Symmetrization preserves each root's success probability under the
uniform prior. Hence $\max_{i\in[n]}\sup_{\widehat\pi\in\mathcal P_{\mathsf{geo}}^\star} \P[\widehat\pi(i)=\pi(i)]=o(1)$.
Averaging over $i$ proves \eqref{eq:geo-fraction-converse}.
\end{proof}

\subsection{Lower bound by the Gram likelihoods}\label{rotc-subsec-converse}

We prove Proposition~\ref{prop:high-dimensional} by bounding the overlap of two independent posterior samples of the hidden permutation, following the replica framework of \cite{DD2023b}. Throughout this subsection, assume \eqref{eq:high-d-regime}, with
$C$ sufficiently large.
Let $\nu_{n,d}$ be the law of the Gram matrix of $n$ independent uniform
points on $\mathbb S^{d-1}$, and put
$\mathbf Q=\nu_{n,d}\otimes\nu_{n,d}$.
Let $\mathbf P_\pi$ be the conditional law of
$(A^{\mathsf{Gram}},B^{\mathsf{Gram}})$ given $\pi$, and write
$\mathbf P_\rho=\mathbf P_{\id}$. For a different sample size $m$,
the corresponding aligned and product laws are denoted by
$\mathbf P_{\rho,m}$ and $\mathbf Q_m$. The key step in the proof is to bound the chi-square divergence between $\mathbf P_\rho$ and $\mathbf Q$.
\begin{lemma}\label{rotc-lem-likelihood}
There are absolute constants $C_0,C_1>0$ such that, for
$n\ge2$, $d\ge C_0\sqrt n$, and $|\rho|\le1/4$,
$\mathbf P_\rho$ has a density in $L^2(\mathbf Q)$ and
\begin{equation}\label{rotc-eq-likelihood-bound}
 \log\bigl(1+\chi^2(\mathbf P_\rho\Vert\mathbf Q)\bigr)
 \le C_1(n+n^2\rho^4).
\end{equation}
\end{lemma}
The proof is given in \chg{Appendix~\ref{app:rotation-likelihood}}.
\chg{Since $\mathbf Q$ is invariant under relabeling the target vertices, Lemma~\ref{rotc-lem-likelihood} also shows that, for every $\pi\in\mathfrak S_n$, $\mathbf P_\pi$ has a density $L_\pi=\mathrm d\mathbf P_\pi/\mathrm d\mathbf Q\in L^2(\mathbf Q)$.}
Define the mixture likelihood and its restricted
second moment by
\begin{equation}\label{eq:restricted-relative-permutation}
\begin{aligned}
 \overline L&=\frac1{n!}\sum_{\pi\in\mathfrak S_n}L_\pi,\\
 S_\delta
 &=\frac1{(n!)^2}
   \sum_{\substack{\pi,\pi'\in\mathfrak S_n\\
                    \ov(\pi,\pi')\ge\delta}}
       \E_{\mathbf Q}[L_\pi L_{\pi'}]=\frac1{n!}
   \sum_{\substack{\sigma\in\mathfrak S_n\\
                    \ov(\sigma,\id)\ge\delta}}
       \E_{\mathbf Q}[L_{\id}L_\sigma],
       \qquad 0<\delta\le1.
\end{aligned}
\end{equation}
The last equality follows by relabeling the target vertices.
We now show that $S_\delta=o(1)$ for every fixed $\delta>0$.
\begin{lemma}\label{lem:restricted-replica}
There are absolute constants $c_0,C_0,C_1>0$ such that, if
$n\ge2$, $d\ge C_0\sqrt n$, $|\rho|\le1/4$, and
$n\rho^4\le c_0\log n$, then, for every $0<\delta\le1$,
\begin{equation}\label{eq:restricted-replica-bound}
 S_\delta\le e^{C_1n}
 \sum_{f=\lceil\delta n\rceil}^{n}
       \frac{\exp(C_1f^2\rho^4)}{f!}.
\end{equation}
\end{lemma}
The proof in \chg{Appendix~\ref{subsec:proof-restricted-replica}} bounds the contribution of
the fixed vertices by the aligned likelihood estimate \chg{of Lemma~\ref{rotc-lem-likelihood}} and
controls the other cycles separately. 

\begin{proof}[Proof of Proposition~\ref{prop:high-dimensional}]
Choose $C$ large enough that
Lemma~\ref{lem:restricted-replica} applies and
$C_1n\rho^4\le(\log n)/4$. The condition $|\rho|\le1/4$ holds for all
sufficiently large $n$ by \eqref{eq:high-d-regime}.
Fix $\delta\in(0,1]$. For $f\ge\delta n$,
\[
 C_1f^2\rho^4\le\frac14f\log n,\qquad
 \log(f!)\ge f\log f-f
       \ge f\log n+f\log\delta-f.
\]
Consequently, \eqref{eq:restricted-replica-bound} gives
\[
 S_\delta
 \le\exp\left\{-\frac34\delta n\log n+O_\delta(n)\right\}
 =o(1).
\]

Let $\Pi_1,\Pi_2$ be independent samples from the posterior given
$(A^{\mathsf{Gram}},B^{\mathsf{Gram}})$.
Under the planted mixture, whose density with respect to $\mathbf Q$
is $\overline L$, every $\varepsilon>0$ satisfies
\[
 \chg{\P[\overline L<\varepsilon]}
 =\E_{\mathbf Q}[\overline L\,\1\{\overline L<\varepsilon\}]
 \le\varepsilon.
\]
Bayes' formula divides the restricted two-replica numerator by
$\overline L^2$, while integration against the planted density cancels
one factor $\overline L$. On $\{\overline L\ge\varepsilon\}$, the
remaining inverse factor is at most $1/\varepsilon$. Therefore
\[
 \chg{\P[\ov(\Pi_1,\Pi_2)\ge\delta]}
 \le\varepsilon+\frac{S_\delta}{\varepsilon}.
\]
Taking $\varepsilon=\sqrt{S_\delta}$ proves convergence of the replica
overlap to zero in probability, and hence in expectation.

Finally, let
$M_{ij}=\chg{\P[\pi(i)=j\mid A^{\mathsf{Gram}},B^{\mathsf{Gram}}]}$.
The best conditional expected recovered fraction is at most
\[
 \frac1n\max_{\tau\in\mathfrak S_n}\sum_iM_{i,\tau(i)}
 \le\left(\frac1n\sum_{i,j}M_{ij}^2\right)^{1/2}.
\]
The quantity inside the square root is the conditional expected
overlap of $\Pi_1,\Pi_2$. Cauchy--Schwarz gives the displayed
inequality, and Jensen's inequality after averaging gives
\[
 \sup_{\widehat\pi\in\mathcal P_{\mathsf{gram}}}
 \E[\ov(\widehat\pi,\pi)]
 \le\bigl(\E[\ov(\Pi_1,\Pi_2)]\bigr)^{1/2}=o(1). \qedhere
\]
\end{proof}

\section*{Acknowledgments}

Part of this work was carried out while D.H. was visiting Yale University. We thank Yihong Wu for helpful discussions, Tselil Schramm for sharing an early version of \cite{NSX2026}, and Yizhe Zhu for sharing the spectral embedding results of \cite{FZ2026}.

\section*{Statement on AI use}

This paper grew out of our companion work~\cite{HJLL2026}, in which we established polynomial-time exact recovery for every fixed correlation. This led us to ask how small the correlation $\rho$ can be while still permitting exact recovery in the absence of computational constraints. The overall strategy and architecture of the proof was designed by the human
authors. 
\begin{itemize}
    \item We identified \eqref{eq:information-threshold} as the conjectured threshold for exact recovery and decided to treat the low- and high-dimensional regimes separately in the proofs of Theorems~\ref{thm:information-main} and~\ref{thm:intro-fixed-angle-converse}.
    \item We developed the proof strategy and the underlying heuristic picture described in \S\ref{subsec:overview}.
    \item For the upper bound in the high-dimensional regime $d\gtrsim n$, we proposed using the maximum overlap estimator \eqref{eq:overlap-estimator}, as formalized in Proposition~\ref{prop:upbd-high-dimensional}.
    \item For the upper bound in the low-dimensional regime $d\lesssim n$, we proposed aligning the reconstructed features \eqref{ial-eq-joint-estimator}, as formalized in Proposition~\ref{ial-prop-small-dimension-alignment}. A key ingredient of this strategy was to build on the approximate reconstruction of the latent geometry in our companion work~\cite{HJLL2026}.
    \item We proposed establishing the posterior-overlap bound for the lower bound, stated in Proposition~\ref{prop:high-dimensional}.
\end{itemize}

In developing the proofs, we interacted extensively with ChatGPT (primarily GPT-6 in Astra mode) to explore candidate constructions and to perform and check calculations. In particular, GPT-6 helped us identify the pairwise reflection used to rule out partial recovery in the regime $(\log n)^3 \lesssim d \lesssim \sqrt{n}$. It also helped us identify several technical obstacles to the analysis of \eqref{ial-eq-joint-estimator} in the regime $n^{\Omega(1)} \lesssim d \lesssim n$ and devise an alternative algorithm (Algorithm~\ref{alg:unrestricted-matching}) for this regime. We also used Claude (Opus 5.5) and Gemini (Neon) to assist with editing the manuscript and preparing the figures. The authors formulated the problem, directed the research, and independently verified all results and proofs. We take full responsibility for the content of this paper.

\begingroup
\small
\bibliographystyle{alpha}
\bibliography{IT}
\endgroup

\appendix

\section{Proofs for maximum edge overlap}
\label{app:adjacency-matching}

This appendix proves Lemmas~\ref{lem:overlap-event} and~\ref{lem:overlap-score-gap}. As in \S\ref{sec:upbd-high-dimensional}, we assume $\pi=\id$, so that $A_{ij}-p=h(u_i^A,u_j^A)$ and $B_{ij}-p=h(u_i^B,u_j^B)$ for $i\ne j$, where $h=h_0$ is the centered cap kernel in \eqref{eq:centered-cap-kernel}. Recall $\Delta_\sigma$ and $m_\sigma$ from \eqref{eq:overlap-score-gap} and the event $\mathcal E$ from \eqref{eq:overlap-event}, and set $S=1+n/d$ and $\bar\rho=\sqrt{1-\rho^2}$. Writing $u^A$ and $u^B$ also for the $n\times d$ matrices with rows $(u_i^A)^\top$ and $(u_i^B)^\top$, we have $\|\sum_iu_i^B(u_i^B)^\top\|_{\op}=\|u^B\|_{\op}^2$, so $\mathcal E=\{\|u^B\|_{\op}^2\le C_0S\}$; likewise, the source condition in Lemma~\ref{lem:overlap-score-gap} reads $\|u^A\|_{\op}^2\le C_0S$. Throughout this appendix, $d\ge3$, constants depend only on $p_0$ unless stated otherwise, and all bounds are uniform over $p\in[p_0,1-p_0]$.

\subsection{Preliminaries}
\label{app:overlap-preliminaries}

We first bound the operator norm of a matrix of independent uniform unit vectors.

\begin{lemma}\label{lem:overlap-event}
There is an absolute constant $C_0$ such that, if $v_1,\ldots,v_n$ are independent and uniform on $\mathbb S^{d-1}$, then
\[
 \P\Big[\Big\|\sum_{i=1}^nv_iv_i^\top\Big\|_{\op}>C_0(1+n/d)\Big]\le2e^{-d}.
\]
\end{lemma}

\begin{proof}
Let $V$ be the $n\times d$ matrix with rows $v_i^\top$, so $\|\sum_iv_iv_i^\top\|_{\op}=\|V\|_{\op}^2$. Since the rows of $\sqrt d\,V$ are independent and uniform on $\sqrt d\,\mathbb S^{d-1}$, they are centered, isotropic, and have uniformly bounded sub-Gaussian norms. Applying the two-sided singular value bound with $t=\sqrt d$ (see, e.g., \cite[Theorems~3.4.6 and~4.6.1]{Vershynin2018}) yields
\[
 \P[\|V\|_{\mathrm{op}}>\sqrt{n/d}+C]\le2\exp(-d)
\]
for an absolute constant $C$. Squaring proves the lemma with $C_0=2\max\{1,C^2\}$.
\end{proof}

By Definition~\ref{def:correlated-RGG}, the pairs $(u_i^A,u_i^B)$ are independent and rotationally invariant, so both $u_1^A,\ldots,u_n^A$ and $u_1^B,\ldots,u_n^B$ consist of independent uniform vectors on $\mathbb S^{d-1}$. Hence Lemma~\ref{lem:overlap-event} applies to both clouds, giving in particular $\P[\mathcal E^c]\le2e^{-d}$.

For $k\ge2$, a coordinate of a uniform point on $\mathbb S^{k-1}$ has density $f_k(t)=c_k(1-t^2)^{(k-3)/2}$ for $|t|<1$ and $f_k(t)=0$ otherwise, where $c_k=\Gamma(k/2)/(\sqrt\pi\,\Gamma((k-1)/2))$. By rotation invariance, the inner product of two independent uniform points on $\mathbb S^{k-1}$ has the same density. For $|t|\le k^{-1/2}$, we have $(1-t^2)^{(k-3)/2}\ge(1-1/k)^{k/2}\ge1/2$ since $(1-1/k)^k\ge1/4$ for $k\ge2$. Integrating $f_k$ over $[-k^{-1/2},k^{-1/2}]$ gives $c_k^{-1}\ge k^{-1/2}$, and therefore
\begin{equation}\label{eq:overlap-density-bounds}
 f_k(t)\le\sqrt k\qquad\text{for }k\ge3.
\end{equation}

Next, for an unordered pair $e=\{i,j\}$, write $s_e^A=\langle u_i^A,u_j^A\rangle$, $A_e=A_{ij}$, and $\sigma(e)=\{\sigma(i),\sigma(j)\}$. Fix $\sigma\ne\id$ with $m=m_\sigma\ge2$, let $E_\sigma$ be the set of unordered pairs $e$ such that $\sigma(e)\ne e$, and put $N_\sigma=|E_\sigma|$. Since $\sigma$ fixes all pairs outside $E_\sigma$, we have $\sigma(E_\sigma)=E_\sigma$. A pair is fixed by $\sigma$ precisely when $\sigma$ fixes both endpoints or swaps them, so $N_\sigma$ equals $\binom n2-\binom{n-m}2$ minus the number of swapped pairs. Because at most $m/2$ pairs are swapped, $\binom n2-\binom{n-m}2=m(2n-m-1)/2$, and $m\le n$, we obtain
\begin{equation}\label{eq:overlap-pair-count}
 \frac{mn}4\le N_\sigma\le mn\qquad\text{for }n\ge4.
\end{equation}
Every pair in $E_\sigma$ contains at least one moved vertex. Let $C_\sigma$ be the symmetric $n\times n$ matrix with zero diagonal and entries $(C_\sigma)_{ij}=A_{ij}-A_{\sigma^{-1}(i),\sigma^{-1}(j)}$ for $i\ne j$. By \eqref{eq:overlap-score-gap}, $\Delta_\sigma=\sum_{i<j}(C_\sigma)_{ij}h(u_i^B,u_j^B)$. For $e=\{i,j\}$, writing $(C_\sigma)_e=(C_\sigma)_{ij}=A_e-A_{\sigma^{-1}(e)}$, we see that $(C_\sigma)_e=0$ unless $e\in E_\sigma$, that $\sum_e(C_\sigma)_e=0$, and that $(C_\sigma)_e\in\{-1,0,1\}$. Since the upper bound $N_\sigma\le mn$ holds for all $n$, it follows that
\begin{equation}\label{eq:overlap-coefficient-norms}
 \|C_\sigma\|_{\mathrm{F}}^2\le2mn.
\end{equation}

We also record the conditional inner-product distribution of $u_i^B$. Let $x,w\in\mathbb S^{d-1}$ with $\langle x,w\rangle=t$, and let $y$ be uniform on $\{v\in\mathbb S^{d-1}:\langle x,v\rangle=\rho\}$. Writing $y=\rho x+\bar\rho z$ with $z$ uniform on the unit sphere of $x^\perp$ and using $\|P_{x^\perp}w\|=\sqrt{1-t^2}$, we see that
\begin{equation}\label{eq:overlap-latitude-law}
 \langle y,w\rangle\text{ has the law of }\rho t+\bar\rho\sqrt{1-t^2}\,\xi,
\end{equation}
where $\xi$ is a coordinate of a uniform point on $\mathbb S^{d-2}$. By Definition~\ref{def:correlated-RGG}, conditional on $u^A$, the vectors $u_1^B,\ldots,u_n^B$ are independent and each $u_i^B$ is uniform on $\{v\in\mathbb S^{d-1}:\langle u_i^A,v\rangle=\rho\}$. Consequently, for $i\ne j$, $\E[h(u_i^B,u_j^B)\mid u^A]=g_\rho(s_{ij})$ with $s_{ij}=\langle u_i^A,u_j^A\rangle$, where $g_\rho(s)=\P[\langle y_1,y_2\rangle\ge\tau_{p,d}]-p$ for independent $y_1,y_2$ uniform on $\{v\in\mathbb S^{d-1}:\langle x_1,v\rangle=\rho\}$ and $\{v\in\mathbb S^{d-1}:\langle x_2,v\rangle=\rho\}$, respectively, with $\langle x_1,x_2\rangle=s$.

\subsection{The conditional mean}
\label{app:overlap-mean}

We now bound $\E[\Delta_\sigma\mid u^A]=\sum_{i<j}(C_\sigma)_{ij}g_\rho(s_{ij})$ from below simultaneously for all $\sigma\ne\id$, starting with the spherical harmonic expansion of $g_\rho$. Recall $D_\ell$, $P_\ell^{(d)}$, $\lambda_\ell(\cdot)$, and $K_\rho$ from Appendix~\ref{app:spherical-harmonics}. Let $\beta_0(t)=\1_{\{t\ge\tau_{p,d}\}}-p$, so $h(u,v)=\beta_0(\langle u,v\rangle)$, and set $\lambda_\ell=\lambda_\ell(\beta_0)$ for $\ell\ge0$. Since $\langle U,U'\rangle$ has density $f_d$, we have $D_1=d$, $P_1^{(d)}(t)=t$, and $\lambda_1=\lambda$ in \eqref{eq:degree-one-cap-multiplier}. Define the remainder $R_\rho(s)=g_\rho(s)-\lambda d\rho^2s$ for $s\in[-1,1]$.

\begin{lemma}
\label{itu-lem-exact-edge-margin}
Let $d\ge3$, $p\in(0,1)$, and $0\le\rho\le1$. Then, in $L^2(f_d(t)\,dt)$,
\begin{equation}\label{itu-eq-conditional-edge-expansion}
 g_\rho(s)=\sum_{\ell\ge1}\lambda_\ell D_\ell P_\ell^{(d)}(\rho)^2P_\ell^{(d)}(s),\qquad
 R_\rho(s)=\sum_{\ell\ge2}\lambda_\ell D_\ell P_\ell^{(d)}(\rho)^2P_\ell^{(d)}(s).
\end{equation}
Moreover,
\begin{equation}\label{itu-eq-edge-remainder}
 \int_{-1}^1R_\rho(t)^2f_d(t)\,dt\le p(1-p)\Big(\rho^2+\frac1{d-1}\Big)^4.
\end{equation}
\end{lemma}

\begin{proof}
Approximating $\{v\in\mathbb S^{d-1}:\langle u,v\rangle=\rho\}$ by normalized bands in the Funk--Hecke formula \cite[Theorem~2.9]{DaiXu2013Chapter} shows that $K_\rho$ multiplies every degree-$\ell$ spherical harmonic by $P_\ell^{(d)}(\rho)$. Applying $K_\rho$ to both arguments of $h$ and using the addition formula \cite[Eq.~(2.8)]{DaiXu2013Chapter} give \eqref{itu-eq-conditional-edge-expansion}.

Let $\xi$ be a coordinate of a uniform point on $\mathbb S^{d-2}$. By the Laplace representation \eqref{eq:zonal-laplace-representation},
for every $\ell\ge2$,
\[
 |P_\ell^{(d)}(\rho)|
 \le \E\big|\rho+\mathrm i\sqrt{1-\rho^2}\,\xi\big|^\ell
 \le \rho^2+\frac{1-\rho^2}{d-1},
\]
since $|\rho+\mathrm i\sqrt{1-\rho^2}\,\xi|\le1$ and $\E[\xi^2]=1/(d-1)$. By Parseval's identity, $\sum_{\ell\ge1}D_\ell\lambda_\ell^2=p(1-p)$, and hence
\[
 \int_{-1}^1R_\rho(t)^2f_d(t)\,dt
 =\sum_{\ell\ge2}D_\ell\lambda_\ell^2P_\ell^{(d)}(\rho)^4
 \le p(1-p)\Big(\rho^2+\frac1{d-1}\Big)^4.
\]
\end{proof}

By \eqref{itu-eq-conditional-edge-expansion}, the degree-one part of $g_\rho(s)$ is $\lambda d\rho^2s$, which contributes $\lambda d\rho^2\sum_{i<j}(C_\sigma)_{ij}s_{ij}$ to $\E[\Delta_\sigma\mid u^A]$. To bound this sum from below via concentration, we introduce a Lipschitz minorant of the source cloud. Put $b=p_0/2$ and define
\[
 \phi_\pm(t)=\min\{1,\max\{0,\pm\sqrt d(t-\tau_{p,d})/b\}\},
 \qquad
 \Psi_\sigma=b\sum_{e\in E_\sigma}
 \phi_+(s_e^A)\phi_-(s_{\sigma(e)}^A).
\]
The summand for $e$ vanishes unless $A_e=1$ and $A_{\sigma(e)}=0$, in which case it is at most $\sqrt d\,|s_e^A-\tau_{p,d}|$. Since $\sum_e(A_e-A_{\sigma(e)})=0$, we have
\begin{equation}\label{eq:overlap-thresholded-sum}
 \sqrt d\sum_e(A_e-A_{\sigma(e)})s_e^A
 =\sqrt d\sum_{e:\,A_e\ne A_{\sigma(e)}}
 |s_e^A-\tau_{p,d}|
 \ge\Psi_\sigma,
\end{equation}
so $\Psi_\sigma$ bounds $\sqrt d$ times the sum in \eqref{eq:sec21-1} from below (with $\sigma^{-1}$ in place of $\sigma$).

\begin{lemma}
\label{itu-lem-robust-asymmetry}
There are constants $c,C>0$, depending only on $p_0$, such that if $p\in[p_0,1-p_0]$ and $d\ge C\log n$, then, with probability $1-o(1)$,
\begin{equation}\label{eq:overlap-psi-bound}
 \Psi_\sigma\ge cm_\sigma n\qquad\text{for every }\sigma\ne\id.
\end{equation}
\end{lemma}

\begin{proof}
Fix $\sigma\ne\id$ and set $m=m_\sigma$. By \eqref{eq:overlap-density-bounds}, $\E[\phi_+(s_e^A)]\ge p-b$ and $\E[\phi_-(s_e^A)]\ge1-p-b$. For every $e\in E_\sigma$, the inner products $s_e^A$ and $s_{\sigma(e)}^A$ are independent (when $e$ and $\sigma(e)$ share a vertex, this follows by conditioning on that vertex and using rotation invariance). By \eqref{eq:overlap-pair-count},
\[
 \E[\Psi_\sigma]
 \ge b(p-b)(1-p-b)N_\sigma
 \ge c_3mn,
 \qquad c_3=p_0^3/32.
\]

Let $\mathcal E_A=\{\|u^A\|_{\op}^2\le C_0S\}$, so $\P[\mathcal E_A^c]\le2\exp(-d)$ by Lemma~\ref{lem:overlap-event}. For any two configurations $u^A,\tilde u^A\in\mathcal E_A$,
\[
 |\Psi_\sigma(u^A)-\Psi_\sigma(\tilde u^A)|
 \overset{\mathrm{(a)}}{\le}
 2\sqrt{dN_\sigma}\,\|u^A(u^A)^\top-\tilde u^A(\tilde u^A)^\top\|_{\mathrm F}
 \overset{\mathrm{(b)}}{\le}
 C'\sqrt{mn(n+d)}\,\|u^A-\tilde u^A\|_{\mathrm F},
\]
where $\mathrm{(a)}$ uses the $(\sqrt d/b)$-Lipschitz property of $\phi_\pm$, Cauchy--Schwarz, and $\sigma(E_\sigma)=E_\sigma$, and $\mathrm{(b)}$ uses $N_\sigma\le mn$ together with $\|u^A(u^A)^\top-\tilde u^A(\tilde u^A)^\top\|_{\mathrm F}\le(\|u^A\|_{\op}+\|\tilde u^A\|_{\op})\|u^A-\tilde u^A\|_{\mathrm F}$, with $C'=4\sqrt{C_0}$.

Let $\widetilde\Psi_\sigma$ be a McShane extension \cite{McShane1934} of $\Psi_\sigma|_{\mathcal E_A}$ with the same Lipschitz constant, clipped to $[0,bN_\sigma]$. Since $0\le\Psi_\sigma\le bN_\sigma$, we have
\[
 \E[\widetilde\Psi_\sigma]
 \ge\E[\Psi_\sigma]-bN_\sigma\P[\mathcal E_A^c]
 \ge c_3mn/2
\]
for all sufficiently large $n$. Applying Lemma~\ref{lem:spherical-concentration} to $\widetilde\Psi_\sigma$ yields
\[
 \P[\mathcal E_A\cap\{\Psi_\sigma\le c_3mn/4\}]
 \le2\exp\Big(-c_4\frac{mnd}{n+d}\Big)
\]
for a constant $c_4>0$ depending only on $p_0$. Since at most $n^m$ permutations move $m$ vertices, a union bound over $\sigma\ne\id$ together with $\P[\mathcal E_A^c]$ bounds the total failure probability by
\[
 2\exp(-d)+2\sum_{m=2}^n
 n^m\exp\Big(-c_4\frac{mnd}{n+d}\Big)=o(1),
\]
provided $d\ge C\log n$ with $C$ large enough, since $nd/(n+d)\ge\min\{n,d\}/2$. This gives \eqref{eq:overlap-psi-bound} with $c=c_3/4$.
\end{proof}

We now combine Lemmas~\ref{itu-lem-exact-edge-margin} and~\ref{itu-lem-robust-asymmetry} to lower-bound $\E[\Delta_\sigma\mid u^A]$, controlling the contribution of $R_\rho$ by concentration.

\begin{lemma}
\label{itu-lem-conditional-signal}
There are constants $\rho_0\in(0,1/2]$ and $c,C>0$, depending only on $p_0$, such that if $p\in[p_0,1-p_0]$, $d\ge C\log n$, $n\rho^4\ge C\log n$, $d\rho^2\ge2$, and $\rho\le\rho_0$, then, with probability $1-o(1)$, every $\sigma\ne\id$ satisfies $\E[\Delta_\sigma\mid u^A]\ge c\rho^2m_\sigma n$.
\end{lemma}

\begin{proof}
Let $c_\Psi$ and $C_\Psi$ be the constants $c$ and $C$ of Lemma~\ref{itu-lem-robust-asymmetry}. By Lemma~\ref{lem:cap-residual-bounds}, there is a constant $c_\lambda>0$ with $\lambda\sqrt d\ge c_\lambda$. Set $\rho_0=\min\{1/2,(c_\lambda c_\Psi/8)^{1/2}\}$, and note that $d\rho^2\ge2$ and $\rho\le1/2$ imply $d\ge8$. For any $\sigma\ne\id$ with $m=m_\sigma$, the definition $R_\rho(s)=g_\rho(s)-\lambda d\rho^2s$ gives
\begin{equation}\label{itu-eq-conditional-mean-split}
 \E[\Delta_\sigma\mid u^A]
 =\lambda d\rho^2\sum_{i<j}(C_\sigma)_{ij}s_{ij}
 +\sum_{i<j}(C_\sigma)_{ij}R_\rho(s_{ij}).
\end{equation}

Since $(C_\sigma)_e=A_e-A_{\sigma^{-1}(e)}$, applying \eqref{eq:overlap-thresholded-sum} to $\sigma^{-1}$ gives $\sqrt d\sum_{i<j}(C_\sigma)_{ij}s_{ij}\ge\Psi_{\sigma^{-1}}$. Whenever \eqref{eq:overlap-psi-bound} holds, noting that $\sigma^{-1}\ne\id$ also moves $m$ vertices, we obtain $\Psi_{\sigma^{-1}}\ge c_\Psi mn$, so the first term in \eqref{itu-eq-conditional-mean-split} is at least $\lambda\sqrt d\,\rho^2c_\Psi mn\ge c_\lambda c_\Psi\rho^2mn$.

To bound the remainder term, fix $i\in[n]$ and condition on $u_i^A$. The inner products $s_{ij}$ ($j\ne i$) are then independent with density $f_d$. Because $d\rho^2\ge2$ gives $1/(d-1)\le2/d\le\rho^2$, Cauchy--Schwarz and \eqref{itu-eq-edge-remainder} yield
\[
 \E[|R_\rho(s_{ij})|\mid u_i^A]\le\sqrt{p(1-p)}\Big(\rho^2+\frac1{d-1}\Big)^2\le2\rho^4.
\]
Moreover, $|g_\rho|\le1$ (as $g_\rho\in[-p,1-p]$) and $\lambda\le(p(1-p)/d)^{1/2}\le d^{-1/2}$ by Cauchy--Schwarz in \eqref{eq:degree-one-cap-multiplier}, so $|R_\rho(s_{ij})|\le1+\rho^2\sqrt d\,|s_{ij}|$. Conditional on $u_i^A$, $\sqrt d\,s_{ij}$ is the projection of $\sqrt d\,u_j^A\sim\operatorname{Unif}(\sqrt d\,\mathbb S^{d-1})$ onto $u_i^A$, so the variables $|R_\rho(s_{ij})|$ have sub-Gaussian norms bounded by an absolute constant (see, e.g., \cite[Theorem~3.4.6]{Vershynin2018}). Centering and applying Hoeffding's inequality for sub-Gaussian variables (see, e.g., \cite[Lemma~2.6.8 and Theorem~2.6.3]{Vershynin2018}) give an absolute constant $C_R$ such that
\[
 \P\Big[\sum_{j\ne i}|R_\rho(s_{ij})|>2n\rho^4+C_R\sqrt{n\log n}\Bigm| u_i^A\Big]\le2n^{-4}.
\]
By a union bound over $i$, every $i\in[n]$ satisfies $\sum_{j\ne i}|R_\rho(s_{ij})|\le2n\rho^4+C_R\sqrt{n\log n}$ with probability at least $1-2n^{-3}$. Since every pair with $(C_\sigma)_{ij}\ne0$ belongs to $E_\sigma$ (hence contains a moved vertex) and $|(C_\sigma)_{ij}|\le1$, every $\sigma\ne\id$ satisfies on this event
\[
 \Big|\sum_{i<j}(C_\sigma)_{ij}R_\rho(s_{ij})\Big|
 \le\sum_{i:\,\sigma(i)\ne i}\sum_{j\ne i}|R_\rho(s_{ij})|
 \le m_\sigma n\Big(2\rho^4+C_R\sqrt{\frac{\log n}n}\Big).
\]

Now set $C=\max\{C_\Psi,(4C_R/(c_\lambda c_\Psi))^2\}$. From $\rho\le\rho_0$ and $n\rho^4\ge C\log n$, we have $2\rho^4\le c_\lambda c_\Psi\rho^2/4$ and $C_R\sqrt{(\log n)/n}\le C_R\rho^2/\sqrt C\le c_\lambda c_\Psi\rho^2/4$. Since $d\ge C_\Psi\log n$, \eqref{eq:overlap-psi-bound} holds with probability $1-o(1)$ by Lemma~\ref{itu-lem-robust-asymmetry}; intersecting with the union-bound event above, \eqref{itu-eq-conditional-mean-split} gives $\E[\Delta_\sigma\mid u^A]\ge c_\lambda c_\Psi\rho^2m_\sigma n/2$ for all $\sigma\ne\id$, proving the lemma with $c=c_\lambda c_\Psi/2$.
\end{proof}

\subsection{The centered score gap}
\label{app:overlap-fluctuations}

We now condition on $u^A$ and bound the fluctuations of $\Delta_\sigma$. Fix $j\in[n]$ and a unit vector $v$ determined by $u^A$. By \eqref{eq:overlap-latitude-law} with $x=u_j^A$ and $w=v$, there exists a function $k_\rho$ on $[-1,1]$ (depending only on $p$, $d$, and $\rho$, with values in $[-p,1-p]$) such that $\E[h(v,u_j^B)\mid u^A]=k_\rho(\langle v,u_j^A\rangle)$. For $i\ne j$, since $u_i^B$ and $u_j^B$ are conditionally independent given $u^A$, we have $\E[h(u_i^B,u_j^B)\mid u^A,u_i^B]=k_\rho(\langle u_i^B,u_j^A\rangle)$ and $\E[k_\rho(\langle u_i^B,u_j^A\rangle)\mid u^A]=g_\rho(s_{ij})$. Because $C_\sigma$ is determined by $u^A$,
\begin{equation}\label{itu-eq-centered-score}
 \Delta_\sigma-\E[\Delta_\sigma\mid u^A]=\sum_{i<j}(C_\sigma)_{ij}\big(h(u_i^B,u_j^B)-g_\rho(s_{ij})\big).
\end{equation}

In \eqref{itu-eq-centered-score}, after conditioning on a subset of target vectors, each remaining target vector enters through bounded functions of its inner products with fixed directions. The next lemma controls the exponential moment of such sums using Lemma~\ref{lem:spherical-product}, without requiring any smoothness of the functions.

\begin{lemma}
\label{itu-lem-bounded-projection}
Let $d\ge3$ and $u\in\mathbb S^{d-1}$, and put $X=\rho u+\bar\rho U$, where $U$ is uniform on the unit sphere of $u^\perp$. Let $v_1,\ldots,v_k\in\mathbb S^{d-1}$, and let $V$ be the $k\times d$ matrix with rows $v_j^\top$. For each $j\in[k]$, let $\gamma_j\in\R$ and let $\phi_j$ be a measurable function on $[-1,1]$ taking values in an interval of length at most one such that $\E[\phi_j(\langle X,v_j\rangle)]=0$. Then, for every $\theta\in\R$,
\begin{equation}\label{itu-eq-bounded-projection-mgf}
 \E\Big[\exp\Big(\theta\sum_{j=1}^k\gamma_j\phi_j(\langle X,v_j\rangle)\Big)\Big]\le\exp\Big(\frac{\theta^2}2\|V\|_{\op}^2\sum_{j=1}^k\gamma_j^2\Big).
\end{equation}
\end{lemma}

\begin{proof}
Let $P=I-uu^\top$, $J=\{j:Pv_j\ne0\}$, and $a_j=Pv_j/\|Pv_j\|$ for $j\in J$. Terms with $j\notin J$ are centered constants and therefore vanish, so the claim is immediate if $J=\emptyset$. For $j\in J$, we have $a_ja_j^\top\preceq Pv_jv_j^\top P+\langle u,v_j\rangle^2P$; summing over $j\in J$ yields $K_V:=\|\sum_{j\in J}a_ja_j^\top\|_{\op}\le\|PV^\top VP\|_{\op}+\|Vu\|^2\le2\|V\|_{\op}^2$.

Since each $\phi_j(\langle X,v_j\rangle)$ depends only on $\langle U,a_j\rangle$, we apply Lemma~\ref{lem:spherical-product} on the unit sphere of $u^\perp$ with the vectors $(a_j)_{j\in J}$ and $K_V$ in place of $S$, followed by Hoeffding's lemma (Lemma~\ref{lem:bounded-mgf}). Because each summand is centered and has range of length at most one, this gives
\[
 \log\E\Big[\exp\Big(
 \theta\sum_{j=1}^k\gamma_j\phi_j(\langle X,v_j\rangle)
 \Big)\Big]
 \le\frac{K_V\theta^2}{4}\sum_{j\in J}\gamma_j^2
 \le\frac{\theta^2}{2}\|V\|_{\op}^2
 \sum_{j=1}^k\gamma_j^2.
\]
\end{proof}

We now bound the exponential moment of \eqref{itu-eq-centered-score} by decoupling the pairs with a random vertex cut and integrating out the two sides in turn via Lemma~\ref{itu-lem-bounded-projection}. On the first side, we relax $\mathcal E$ to an operator norm bound on the target vectors outside the cut before using conditional independence; on the second side, we use $\|u^A\|_{\op}^2\le C_0S$.

\begin{lemma}
\label{itu-lem-centered-score}
Let $\sigma\ne\id$ and $\theta\in\R$. On the event $\{\|u^A\|_{\op}^2\le C_0S\}$,
\begin{equation}\label{itu-eq-centered-score-mgf}
 \E\big[\1_{\mathcal E}e^{\theta(\Delta_\sigma-\E[\Delta_\sigma\mid u^A])}\mid u^A\big]\le\exp(4C_0S\theta^2m_\sigma n).
\end{equation}
\end{lemma}

\begin{proof}
Fix a source configuration with $\|u^A\|_{\op}^2\le C_0S$, let $D$ be the left-hand side of \eqref{itu-eq-centered-score}, and recall $\mathcal E=\{\|u^B\|_{\op}^2\le C_0S\}$. Choose a random subset $I\subseteq[n]$ by independent fair coin flips and set
\[
 D_I=\sum_{i\in I}\sum_{j\notin I}(C_\sigma)_{ij}\big(h(u_i^B,u_j^B)-g_\rho(s_{ij})\big).
\]
Since $C_\sigma$, $h$, and $(g_\rho(s_{ij}))$ are symmetric and each unordered pair crosses $(I,I^c)$ with probability $1/2$, we have $\E_I[D_I]=D/2$ pointwise. By Jensen's inequality (the standard decoupling step for the Hanson--Wright inequality; see, e.g., \cite[Section~6.1]{Vershynin2018}),
\begin{equation}\label{itu-eq-cut-jensen}
 \1_{\mathcal E}e^{\theta D}\le\E_I\big[\1_{\mathcal E}e^{2\theta D_I}\big].
\end{equation}
Fix $I\subseteq[n]$ and $t\in\R$, and decompose $D_I=\sum_{i\in I}Z_i+\sum_{j\notin I}G_j$, where
\begin{align*}
 Z_i&=\sum_{j\notin I}(C_\sigma)_{ij}\big(h(u_i^B,u_j^B)-k_\rho(\langle u_j^B,u_i^A\rangle)\big),\qquad i\in I,\\
 G_j&=\sum_{i\in I}(C_\sigma)_{ij}\big(k_\rho(\langle u_j^B,u_i^A\rangle)-g_\rho(s_{ij})\big),\qquad j\notin I.
\end{align*}

Let $Y$ be the matrix with rows $(u_j^B)^\top$ for $j\notin I$, and set $\mathcal E_Y=\{\|Y\|_{\op}^2\le C_0S\}$, so $\mathcal E\subseteq\mathcal E_Y$. Conditional on $u^A$, the vectors $(u_i^B)_{i\in I}$ are mutually independent and independent of $Y$; hence conditioning also on $Y$ leaves their conditional laws unchanged while fixing $\mathcal E_Y$ and $(G_j)_{j\notin I}$. For each $i\in I$ and $j\notin I$, the function $x\mapsto\1_{\{x\ge\tau_{p,d}\}}-p-k_\rho(\langle u_j^B,u_i^A\rangle)$ takes values in an interval of length one, and its value at $\langle u_i^B,u_j^B\rangle$ is centered given $u^A$ and $Y$ since $\E[h(u_i^B,u_j^B)\mid u^A,u_j^B]=k_\rho(\langle u_j^B,u_i^A\rangle)$. Therefore,
\begin{align}
 \E[\1_{\mathcal E}e^{tD_I}\mid u^A,Y]
 &\overset{\mathrm{(a)}}{\le}\1_{\mathcal E_Y}e^{t\sum_{j\notin I}G_j}\prod_{i\in I}\E[e^{tZ_i}\mid u^A,Y]\notag\\
 &\overset{\mathrm{(b)}}{\le}e^{t\sum_{j\notin I}G_j}\exp\Big(\frac{C_0St^2}2\sum_{i\in I}\sum_{j\notin I}(C_\sigma)_{ij}^2\Big),
 \label{itu-eq-cut-inner}
\end{align}
where $\mathrm{(a)}$ uses $\mathcal E\subseteq\mathcal E_Y$ and the conditional independence of $(Z_i)_{i\in I}$ given $u^A,Y$, and $\mathrm{(b)}$ applies \eqref{itu-eq-bounded-projection-mgf} with $u=u_i^A$, $X=u_i^B$, and $v_j=u_j^B$ ($j\notin I$), using $\|Y\|_{\op}^2\le C_0S$ on $\mathcal E_Y$.

Next, conditional on $u^A$, the vectors $(u_j^B)_{j\notin I}$ are independent. For each $j\notin I$ and $i\in I$, the function $x\mapsto k_\rho(x)-g_\rho(s_{ij})$ takes values in an interval of length one and satisfies $\E[k_\rho(\langle u_j^B,u_i^A\rangle)\mid u^A]=g_\rho(s_{ij})$. Writing $\Sigma_I=\sum_{i\in I}\sum_{j\notin I}(C_\sigma)_{ij}^2$, we obtain
\[
 \E[\1_{\mathcal E}e^{tD_I}\mid u^A]
 \overset{\mathrm{(a)}}{\le}\exp\Big(\frac{C_0St^2\Sigma_I}2\Big)\prod_{j\notin I}\E[e^{tG_j}\mid u^A]
 \overset{\mathrm{(b)}}{\le}\exp(C_0St^2\Sigma_I)
 \overset{\mathrm{(c)}}{\le}\exp(C_0St^2m_\sigma n),
\]
where $\mathrm{(a)}$ follows from \eqref{itu-eq-cut-inner} and the conditional independence of $(G_j)_{j\notin I}$ given $u^A$; $\mathrm{(b)}$ applies \eqref{itu-eq-bounded-projection-mgf} with $u=u_j^A$, $X=u_j^B$, and $v_i=u_i^A$ ($i\in I$), since the submatrix of $u^A$ with rows in $I$ has operator norm at most $\|u^A\|_{\op}\le(C_0S)^{1/2}$; and $\mathrm{(c)}$ uses $\Sigma_I\le\|C_\sigma\|_{\mathrm F}^2/2\le m_\sigma n$ from \eqref{eq:overlap-coefficient-norms}, as $\Sigma_I$ counts each unordered pair at most once. Taking $t=2\theta$ and averaging \eqref{itu-eq-cut-jensen} over $I$ by Fubini's theorem yields \eqref{itu-eq-centered-score-mgf}.
\end{proof}

\begin{proof}[Proof of Lemma~\ref{lem:overlap-score-gap}]
Let $\rho_0$, $c$, and $C$ be the constants of Lemma~\ref{itu-lem-conditional-signal}, and set $c_1=c$ and $C_1=C$.

\emph{Part (a).} By Lemma~\ref{lem:overlap-event}, $\|u^A\|_{\op}^2\le C_0S$ fails with probability at most $2e^{-d}\le2n^{-C_1}$, and by Lemma~\ref{itu-lem-conditional-signal}, \eqref{eq:overlap-conditional-mean} holds simultaneously for all $\sigma\ne\id$ with probability $1-o(1)$. A union bound gives part~(a).

\emph{Part (b).} Fix $u^A$ with $\|u^A\|_{\op}^2\le C_0S$, together with $\sigma\ne\id$ and $t>0$. Setting $m=m_\sigma$ and $\theta=t/(8C_0Smn)$, the exponential Markov inequality and Lemma~\ref{itu-lem-centered-score} (with $-\theta$ in place of $\theta$) give
\[
 \P[\mathcal E\cap\{\Delta_\sigma-\E[\Delta_\sigma\mid u^A]\le-t\}\mid u^A]
 \le\exp(-\theta t+4C_0S\theta^2mn)
 =\exp\Big(-\frac{t^2}{16C_0Smn}\Big).
\]
\end{proof}

\section{Proofs for reference maps}
\label{app:reference-matching}

\subsection{Proof of Lemma~\ref{lem:reference-source-gram}}
\label{app:raw-map}

By \eqref{eq:common-neighbor-gram}, $\lambda^{-2}\widehat H^A$ is an entrywise weighted average of Gram matrices built from the three reference sets, and Lemma~\ref{lem:one-reference-set} shows that each of these matrices is close to $H$. To establish this comparison, Lemmas~\ref{lem:cap-residual-bounds}--\ref{lem:raw-projected} bound $h_{\ge2}$ in \eqref{eq:cap-residual} and the reference matrices, while Lemma~\ref{lem:reference-weights} controls the entrywise weights. Throughout this appendix, $c,C>0$ depend only on $p_0$ unless stated otherwise, and their values may change from line to line.

Recall $x(u)=\sqrt d\,u$, together with $X$, $H$, $H_Q$, and $\|\cdot\|_{\mathrm F,S}$ from \S\ref{sec:information-algorithm}; for $Q\subseteq[n]$, let $X_Q$ be the submatrix of $X$ with rows in $Q$. Fix $d\ge3$ and $p\in[p_0,1-p_0]$, let $U$ be uniform on $\mathbb S^{d-1}$ independently of the other random variables, and let $Z$ be a coordinate of $U$. By \eqref{eq:spherical-coordinate-moments},
\begin{equation}\label{eq:raw-coordinate-mgf}
 \E[\exp(\langle w,x(U)\rangle)]\le\exp(\|w\|^2/2),
 \qquad w\in\R^d.
\end{equation}

To isolate the part of $h$ omitted in \eqref{eq:reference-linear-part}, define
\begin{equation}\label{eq:cap-residual}
 h_{\ge2}(u,v)=h(u,v)-\lambda\langle x(u),x(v)\rangle,
 \qquad u,v\in\mathbb S^{d-1}.
\end{equation}
Recall the operator $K_\rho$, the space $L^2$, and $\mathcal H_\ell$, $D_\ell$, and $P_\ell^{(d)}$ from Appendix~\ref{app:spherical-harmonics}. For $0<\rho\le1$, define $\ell_\rho$ by
\[
 \ell_\rho(\langle u,v\rangle)=\rho^{-1}(K_\rho h_{\ge2}(\cdot,v))(u),
\]
which depends only on $\langle u,v\rangle$ by rotation invariance. This function enters the target conditional means $\mu_{a,i}$ via \eqref{eq:reference-row-mean} and \eqref{eq:raw-mean-residual}.

\begin{lemma}\label{lem:cap-residual-bounds}
Let $d\ge3$ and $p\in[p_0,1-p_0]$. Then $|\tau_{p,d}|\le(2p_0d)^{-1/2}$ and $\lambda\asymp d^{-1/2}$. For every $u\in\mathbb S^{d-1}$, the function $h_{\ge2}(u,\cdot)$ is orthogonal to constants and linear functions, and satisfies $\E[h_{\ge2}(u,U)^2]=p(1-p)-d\lambda^2\le1/4$. If in addition $d\ge4$, $0<\rho\le1$, and $d\rho^2\ge1$, then
\begin{equation}\label{eq:raw-latitude-pointwise}
 |\ell_\rho(s)|\le C(1+\sqrt d\,|s|),\qquad s\in[-1,1],
\end{equation}
and, for every $\theta\in\R$,
\begin{equation}\label{eq:raw-latitude-scalar}
 \E[\ell_\rho(Z)]=0,\qquad
 \E[\exp(\theta\ell_\rho(Z))]\le\exp(C\theta^2),\qquad
 \E[\exp(c\ell_\rho(Z)^2)]\le2.
\end{equation}
\end{lemma}

\begin{proof}
Write $\tau=\tau_{p,d}$. When $\tau\ne0$, symmetry and Chebyshev's inequality give $p_0\le\P[|Z|\ge|\tau|]/2\le1/(2d\tau^2)$, proving the bound on $|\tau|$. Integrating \eqref{eq:degree-one-cap-multiplier} yields
\[
 \lambda=\frac{f_d(0)}{d-1}(1-\tau^2)^{(d-1)/2}.
\]
We have $f_d(0)\le\sqrt d$ by \eqref{eq:overlap-density-bounds}. Conversely, integrating $(1-t^2)^{(d-3)/2}\le\exp(-(d-3)t^2/2)$ gives $f_d(0)\ge c\sqrt d$ for $d\ge4$, while $f_3(0)=1/2$ covers $d=3$. For $d\ge1/p_0$, the bound on $|\tau|$ and $\log(1-y)\ge-2y$ ($0\le y\le1/2$) give $(1-\tau^2)^{(d-1)/2}\ge\exp(-1/(2p_0))$; for the finitely many remaining dimensions, this factor has a positive minimum over $p\in[p_0,1-p_0]$ by continuity. Hence $\lambda\asymp d^{-1/2}$. By rotation invariance, $\E[h(u,U)U]=\lambda u$; together with $\E[h(u,U)]=0$ and $\E[UU^\top]=I_d/d$, this gives the orthogonality and second-moment identity.

Since $K_\rho$ preserves the uniform measure on $\mathbb S^{d-1}$, we have $\E[\ell_\rho(Z)]=0$. Set $\phi_\rho(s)=\rho\ell_\rho(s)+\lambda d\rho s$. By \eqref{eq:cap-residual} and Lemma~\ref{lem:spherical-harmonic-calculus}, $\phi_\rho(\langle u,v\rangle)=(K_\rho h(\cdot,v))(u)$, so $\phi_\rho(s)\in[-p,1-p]$. When $\rho\ge1/2$, this immediately gives $|\ell_\rho(s)|\le2+C\sqrt d\,|s|$. When $\rho<1/2$, \eqref{eq:overlap-latitude-law} gives
\[
 \phi_\rho(s)=\int_{z(s)}^\infty f_{d-1}(t)\,dt-p,\qquad
 z(s)=\frac{\tau-\rho s}{\sqrt{1-\rho^2}\sqrt{1-s^2}},\qquad |s|<1.
\]
For $|s|\le1/2$, we have $|z'(s)|\le C\rho$ since $|\tau|\le Cd^{-1/2}\le C\rho$, so $f_{d-1}\le\sqrt d$ implies $\rho^{-1}|\phi_\rho(s)-\phi_\rho(0)|\le C\sqrt d\,|s|$. For $|s|>1/2$, the same bound holds because $\rho^{-1}|\phi_\rho(s)-\phi_\rho(0)|\le\rho^{-1}\le\sqrt d$. Since $\lambda d\le C\sqrt d$, it follows that $|\ell_\rho(s)-\ell_\rho(0)|\le C\sqrt d\,|s|$ for all $s\in[-1,1]$. Using $\E[\ell_\rho(Z)]=0$, we get $|\ell_\rho(0)|\le C\sqrt d\,\E[|Z|]\le C$, proving \eqref{eq:raw-latitude-pointwise}. Combining \eqref{eq:raw-latitude-pointwise} with \eqref{eq:raw-coordinate-mgf} yields \eqref{eq:raw-latitude-scalar} (see, e.g., \cite[Proposition~2.5.2]{Vershynin2018}).
\end{proof}

We now set up notation for a single reference set. Let $K_0\ge1$, $r=\lceil K_0d\rceil$, and let $R=(R_1,\ldots,R_r)$ be independent uniform points on $\mathbb S^{d-1}$. Define
\begin{equation}\label{eq:raw-map}
 f_R(u)=\frac{(h(u,R_j))_{j\le r}}{\lambda\sqrt r},\qquad
 \Theta=\frac{(x(R_1),\ldots,x(R_r))}{\sqrt r},\qquad
 e_R(u)=f_R(u)-\Theta^\top x(u),
\end{equation}
so that $e_R(u)=(\lambda\sqrt r)^{-1}(h_{\ge2}(u,R_j))_{j\le r}$. For a source reference set $T$ and $i\notin T$, the row $(\lambda\sqrt r)^{-1}(A_{ik}-p)_{k\in T}$ is $f_R(u_i^A)$ with $R=(u_k^A)_{k\in T}$. For the target graph, take $R=(u_k^B)_{k\in T_a^B}$ and write $Y_{a,i}^\top$ and $\mu_{a,i}^\top$ for row $i$ of $Y_a$ and $\mu_a$. When $\pi=\id$, \eqref{eq:observed-graphs} gives $Y_{a,i}=f_R(u_i^B)$ for $i\notin T_a^B$, and \eqref{eq:reference-row-mean} in Appendix~\ref{app:local-gram} gives $\mu_{a,i}=(K_\rho f_R)(u_i^A)$.

Since $K_\rho|_{\mathcal H_1}=\rho I$ by Lemma~\ref{lem:spherical-harmonic-calculus}, the definition of $\ell_\rho$ yields
\begin{equation}\label{eq:raw-mean-residual}
 \rho^{-1}(K_\rho f_R)(u)
 =\Theta^\top x(u)+\rho^{-1}(K_\rho e_R)(u),\qquad
 \rho^{-1}(K_\rho e_R)(u)
 =\frac{(\ell_\rho(\langle u,R_j\rangle))_{j\le r}}{\lambda\sqrt r}.
\end{equation}

In Lemma~\ref{lem:one-reference-set}, we need $\Theta\Theta^\top$ close to $I_d$ and $\Cov(e_R(U)\mid R)$ small. The next lemma gives both with high probability.

\begin{lemma}\label{lem:raw-event}
There is a constant $K_1\ge1$, depending only on $p_0$, such that $K_1^2d\lambda^2\ge2$ and the following holds for all $K_0\ge K_1^2$. Put
\[
 \mathcal E_R=
 \{\|\Theta\Theta^\top-I_d\|_{\op}\le K_1K_0^{-1/2}\}
 \cap\{\Cov(e_R(U)\mid R)\preceq K_1^2K_0^{-1}I_r\}.
\]
Then $\P[\mathcal E_R^c]\le2e^{-d}+K_1K_0^4/d$, and on $\mathcal E_R$ we have $\|\Theta\|_{\op}\le\sqrt2$ and $\|\sum_jR_jR_j^\top\|_{\op}\le2r/d$. If in addition $d\ge4$, $0<\rho\le1$, and $d\rho^2\ge1$, then $\rho^{-1}(K_\rho e_R)(U)$ is centered given $R$, satisfies $\E[x(U)(\rho^{-1}(K_\rho e_R)(U))^\top\mid R]=0$, and on $\mathcal E_R$ obeys
\begin{align*}
 \Cov(\rho^{-1}(K_\rho e_R)(U)\mid R)
 &\preceq K_1^2K_0^{-1}I_r,\\
 \E[\exp(\langle b,\rho^{-1}(K_\rho e_R)(U)\rangle)\mid R]
 &\le\exp(C\|b\|^2),\qquad b\in\R^r.
\end{align*}
\end{lemma}

\begin{proof}
Since the vectors $x(R_j)$ are independent, isotropic, and sub-Gaussian by \eqref{eq:raw-coordinate-mgf}, applying \cite[Theorem~4.6.1]{Vershynin2018} with deviation parameter $\sqrt d$ gives $\|\Theta\Theta^\top-I_d\|_{\op}\le CK_0^{-1/2}$ except with probability $2e^{-d}$.

To bound $\Cov(e_R(U)\mid R)$, set $\beta=p(1-p)-d\lambda^2$. If $\beta=0$, then $e_R=0$; if $r>D_2$, then $2K_0d\ge r>D_2\ge d^2/2$, so $K_1K_0^4/d\ge1$ for $K_1\ge4$ and the probability bound is trivial. We may thus assume $\beta>0$ and $r\le D_2$. Let $\kappa_\ell$ be the multipliers of $h_{\ge2}$. By Lemmas~\ref{lem:spherical-harmonic-calculus} and~\ref{lem:cap-residual-bounds}, $\kappa_0=\kappa_1=0$ and $\sum_{\ell\ge2}D_\ell\kappa_\ell^2=\beta$. Let $v_j=\beta^{-1/2}h_{\ge2}(R_j,\cdot)$, and let $v_j\otimes v_j$ be the orthogonal projection onto $v_j$. Then the $v_j$ are independent unit vectors in $L^2$, and $\E[v_j\otimes v_j]$ acts on $\mathcal H_\ell$ ($\ell\ge2$) by $\kappa_\ell^2/\beta\le D_\ell^{-1}\le D_2^{-1}$. After projecting the $v_j$ onto finitely many harmonic degrees, the sum of the mean operators has trace at most $r$ and norm at most $r/D_2\le1$. Applying the matrix Chernoff bound with intrinsic dimension at threshold $3$ (see, e.g., \cite[Theorem~7.2.1]{Tropp2015}) and passing to the limit in the $r\times r$ Gram matrices give
\[
 \P\Big[\Big\|\sum_jv_j\otimes v_j\Big\|_{\op}>3\Big]
 \le\frac{2e^3}{27}\frac{r^3}{D_2^2}
 \le CK_0^4/d.
\]
Since $\Cov(e_R(U)\mid R)=\beta(\lambda^2r)^{-1}(\langle v_i,v_j\rangle_{L^2})_{i,j\le r}$ and $\lambda^2r\ge cK_0$, this proves the bound on $\Cov(e_R(U)\mid R)$. Choose $K_1\ge4$ large enough for both bounds and for $K_1^2d\lambda^2\ge2$. Since $K_0\ge K_1^2$, the remaining bounds on $\mathcal E_R$ follow from $\Theta\Theta^\top=(d/r)\sum_jR_jR_j^\top$.

By Lemma~\ref{lem:spherical-harmonic-calculus}, $K_\rho|_{\mathcal H_\ell}=P_\ell^{(d)}(\rho)I$, so $K_\rho$ preserves each $\mathcal H_\ell$ and $\rho^{-1}(K_\rho e_R)(U)$ remains orthogonal to constants and linear functions. For $\ell\ge2$, \eqref{eq:zonal-laplace-representation} gives
\[
 |P_\ell^{(d)}(\rho)|
 \le\rho^2+\frac{1-\rho^2}{d-1}\le\rho,
\]
where the second inequality uses $(d-2)\rho\ge1$ (from $d\ge4$ and $d\rho^2\ge1$). Thus $\rho^{-1}K_\rho$ is a contraction on every $\mathcal H_\ell$ with $\ell\ge2$, yielding $\Cov(\rho^{-1}(K_\rho e_R)(U)\mid R)\preceq\Cov(e_R(U)\mid R)$.

Finally, set $s_R=\|\sum_jR_jR_j^\top\|_{\op}$. On $\mathcal E_R$,
\begin{align*}
 \E[\exp(\langle b,\rho^{-1}(K_\rho e_R)(U)\rangle)\mid R]
 &\overset{\mathrm{(a)}}{\le}
 \prod_{j=1}^r
 \E[\exp(2s_Rb_j\ell_\rho(Z)/(\lambda\sqrt r))]^{1/(2s_R)}\\
 &\overset{\mathrm{(b)}}{\le}
 \exp(Cs_R\|b\|^2/(\lambda^2r))
 \overset{\mathrm{(c)}}{\le}\exp(C\|b\|^2),
\end{align*}
where $\mathrm{(a)}$ uses \eqref{eq:raw-mean-residual} and Lemma~\ref{lem:spherical-product} with $u_j=R_j$ and $S=s_R$, $\mathrm{(b)}$ uses \eqref{eq:raw-latitude-scalar}, and $\mathrm{(c)}$ uses $s_R\le2r/d$ and $d\lambda^2\ge c$.
\end{proof}

To bound each row of the Gram error, we next control $\rho^{-1}(K_\rho e_R)(u)$ and $\rho^{-1}\Theta(K_\rho e_R)(u)$ at a fixed $u\in\mathbb S^{d-1}$.

\begin{lemma}\label{lem:raw-projected}
Let $d\ge4$, $0<\rho\le1$, and $d\rho^2\ge1$. For every deterministic $u\in\mathbb S^{d-1}$ and every $t\ge0$,
\begin{align*}
 \P[\|\rho^{-1}(K_\rho e_R)(u)\|>C\sqrt d]&\le\exp(-cr),\\
 \P\Big[\|\rho^{-1}\Theta(K_\rho e_R)(u)\|>
 C\sqrt d\Big(\sqrt{\frac{d+t}{r}}+\frac{d+t}{r}\Big)\Big]&\le2\exp(-t).
\end{align*}
\end{lemma}

\begin{proof}
By independence and \eqref{eq:raw-latitude-scalar},
\[
 \P\Big[\sum_{j=1}^r\ell_\rho(\langle u,R_j\rangle)^2>Cr\Big]
 \le e^{-cCr}\prod_{j=1}^r
 \E[\exp(c\ell_\rho(\langle u,R_j\rangle)^2)]
 \le\exp(-(cC-\log2)r).
\]
By \eqref{eq:raw-mean-residual}, $\|\rho^{-1}(K_\rho e_R)(u)\|^2$ is this sum divided by $\lambda^2r$, so the first bound follows from $\lambda^{-2}\le Cd$ for $C$ large enough.

For the second bound, \eqref{eq:raw-coordinate-mgf}, \eqref{eq:raw-latitude-scalar}, and Cauchy--Schwarz show that the vectors $(x(R_j),\ell_\rho(\langle u,R_j\rangle))\in\R^{d+1}$ are independent, centered, and sub-Gaussian with a constant parameter. By Lemma~\ref{lem:cap-residual-bounds}, $\E[x(R_j)h_{\ge2}(v,R_j)]=0$ for every $v\in\mathbb S^{d-1}$; applying $K_\rho$ in $v$ at $u$ gives $\E[x(R_j)\ell_\rho(\langle u,R_j\rangle)]=0$, so the two blocks have zero covariance. Applying \cite[Remark~5.40(1), Eq.~(5.25)]{Vershynin2012} with deviation parameter $C'\sqrt t$ to this off-diagonal block yields
\[
 \Big\|\frac1r\sum_{j=1}^r
 x(R_j)\ell_\rho(\langle u,R_j\rangle)\Big\|
 \le C\Big(\sqrt{\frac{d+t}{r}}+\frac{d+t}{r}\Big)
\]
with probability at least $1-2e^{-t}$. Since the left-hand side equals $\lambda\|\rho^{-1}\Theta(K_\rho e_R)(u)\|$ and $\lambda^{-1}\le C\sqrt d$, this proves the second bound.
\end{proof}

We now compare the Gram matrix built from one reference set with $H_Q$. We denote $\mathcal O(X)$ as
the matrix $X X^\top$ with its diagonal set to zero.

\begin{lemma}\label{lem:one-reference-set}
There is a constant $C\ge1$ such that the following holds for every $K_0\ge C$. Suppose that $n\ge3$, $CK_0\log n\le d\le n/(CK_0^3)$, $0<\rho\le1$, and $d\rho^2\ge C$. Let $Q\subseteq[n]$ have size $N\ge n/2$, let $R$ be independent of $(u_i^A)_{i\in Q}$, and let $Y$ have rows $Y_i^\top=\rho^{-1}(K_\rho f_R)(u_i^A)^\top$ for $i\in Q$. With probability at least $1-CK_0^4/d-Cn^{-2}$, the event $\mathcal E_R$ holds, $\|Y\|_{\op}\le C\sqrt n$, $\|\mathcal O(Y)\|_{\op}\le Cn$, and
\[
 \|\mathcal O(Y)-H_Q\|_{\mathrm F,S}
 \le CK_0^{-1/2}\sqrt{|S|nd}
 \qquad\text{for every }S\subseteq Q.
\]
Moreover, this event is determined by $R$ and $(u_i^A)_{i\in Q}$.
\end{lemma}

\begin{proof}
Take $C\ge\max\{K_1^2,4\}$, so $K_0\ge K_1^2$ and $d\ge4$, and Lemmas~\ref{lem:raw-event} and~\ref{lem:raw-projected} apply. Set $E=Y-X_Q\Theta$ with rows $E_i^\top$, so $E_i=\rho^{-1}(K_\rho e_R)(u_i^A)$ by \eqref{eq:raw-mean-residual}. Since $d\ge CK_0\log n$ and $r\ge K_0d$, setting $t=4\log n$ gives $\exp(-cr)\le n^{-4}$, $t\le d$, and $(d+t)/r\le2/K_0$. Lemma~\ref{lem:raw-projected} and a union bound over $i\in Q$ therefore give
\[
 \max_{i\in Q}\|E_i\|\le C\sqrt d,\qquad
 \max_{i\in Q}\|\Theta E_i\|\le C\sqrt{d/K_0},
\]
except with probability at most $Cn^{-2}$.

Write $M=\mathcal O(Y)-H_Q$, and fix $R\in\mathcal E_R$ and $u_i^A$ such that $\|E_i\|\le C\sqrt d$ and $\|\Theta E_i\|\le C\sqrt{d/K_0}$. Expanding $Y=X_Q\Theta+E$ gives, for $j\ne i$,
\[
 M_{ij}
 =\big\langle(\Theta\Theta^\top-I_d)x(u_i^A)+\Theta E_i,x(u_j^A)\big\rangle+\langle Y_i,E_j\rangle.
\]
Given $R$ and $u_i^A$, these entries are independent over $j\ne i$. By Lemma~\ref{lem:raw-event}, $\E[x(u_j^A)E_j^\top\mid R]=0$, so the two terms in $M_{ij}$ are uncorrelated, while their coefficients have norms at most $C\sqrt{d/K_0}$ and $C\sqrt d$, respectively. By Lemma~\ref{lem:raw-event}, \eqref{eq:raw-coordinate-mgf}, and Cauchy--Schwarz, every $\theta\in\R$ satisfies
\[
 \E[M_{ij}^2\mid R,u_i^A]\le Cd/K_0,\qquad
 \E[\exp(\theta M_{ij})\mid R,u_i^A]\le\exp(Cd\theta^2).
\]
Thus $M_{ij}^2-\E[M_{ij}^2\mid R,u_i^A]$ has conditional sub-exponential norm at most $Cd$, and Bernstein's inequality (see, e.g., \cite[Proposition~5.16]{Vershynin2012}) gives
\[
 \P\Big[\sum_{j\in Q\setminus\{i\}}M_{ij}^2>CNd/K_0
       \Bigm| R,u_i^A\Big]
 \le2\exp(-cN/K_0^2).
\]
Integrating over such $R$ and $u_i^A$ and summing over $i\in Q$ give failure probability at most $Cn^{-2}$, since $N\ge n/2\ge CK_0^3d/2\ge CK_0^4\log n$. By symmetry and the zero diagonal of $M$,
\[
 \|M\|_{\mathrm F,S}^2
 \le2\sum_{i\in S}\sum_{j\ne i}M_{ij}^2
 \le CK_0^{-1}|S|Nd
 \qquad\text{for every }S\subseteq Q.
\]

It remains to bound $\|Y\|_{\op}$. Given $R\in\mathcal E_R$, Lemma~\ref{lem:raw-event}, \eqref{eq:raw-coordinate-mgf}, and $\|\Theta\|_{\op}\le\sqrt2$ imply that the rows of $Y$ are independent, centered, and sub-Gaussian with a constant parameter. Since $r+\log n\le CN$, applying \cite[Remark~5.40(1), Eq.~(5.25)]{Vershynin2012} yields $\|Y\|_{\op}^2\le CN$ with conditional failure probability at most $2n^{-2}$, and hence $\|\mathcal O(Y)\|_{\op}\le2\|Y\|_{\op}^2\le Cn$. All events above are determined by $R$ and $(u_i^A)_{i\in Q}$; adding their failure probabilities and the bound on $\P[\mathcal E_R^c]$ from Lemma~\ref{lem:raw-event} proves the lemma.
\end{proof}

We next combine the three reference sets. For distinct $i,j\in Q_a=[n]\setminus T_a^B$, let $w_a(i,j)$ be the reciprocal of the number of sets $T_b^B$ avoiding both $i$ and $j$, and put $w_a(i,j)=0$ otherwise. Define $w_a^A$ in the same way from $T_1,T_2,T_3$. With $\odot$ denoting entrywise multiplication, we have $D_a=w_a\odot D_{Q_a}$, which is used in Appendix~\ref{app:reference-proof}. For distinct $i,j$, these weights lie in $[0,1]$ and satisfy $\sum_{a=1}^3w_a(i,j)=\sum_{a=1}^3w_a^A(i,j)=1$.

\begin{lemma}\label{lem:reference-weights}
For $a\in\{1,2,3\}$, every matrix $M$ on $Q_a\times Q_a$ with zero diagonal satisfies
\begin{equation}\label{eq:reference-weight-bounds}
 \|w_a\odot M\|_{\mathrm F}\le\|M\|_{\mathrm F},\qquad
 \|w_a\odot M\|_{\op}\le9\|M\|_{\op}.
\end{equation}
The same bounds hold for $w_a^A$ on $[n]\setminus T_a$.
\end{lemma}

\begin{proof}
The first bound follows directly from $0\le w_a\le1$. For the second, partition $Q_a$ into the other two reference sets and their complement, and let $P_1,P_2,P_3$ be the corresponding coordinate projections. Since $w_a$ is constant off the diagonal on each of the nine blocks and $M$ has zero diagonal, we can write $w_a\odot M=\sum_{\alpha,\beta=1}^3\omega_{\alpha\beta}P_\alpha MP_\beta$ with $0\le\omega_{\alpha\beta}\le1$. The triangle inequality then gives the operator norm bound, and the proof for $w_a^A$ is identical.
\end{proof}

\begin{proof}[Proof of Lemma~\ref{lem:reference-source-gram}]
Let $C'\ge1$ be the constant in Lemma~\ref{lem:one-reference-set}, and set $K=(3C'/\eta)^2$, $K_0\ge K$, $c=1/(4C'K_0^3)$, and $C=27C'K_0$. Then $K_0\ge C'$, and for all sufficiently large $n$ the condition $C\log n\le d\le cn$ implies $3r\le n$ and $C'K_0\log n\le d\le n/(C'K_0^3)$.

For $a\in\{1,2,3\}$, let $Y_a^A$ have rows $(\lambda\sqrt r)^{-1}(A_{ik}-p)_{k\in T_a}$ for $i\notin T_a$. Since $R=(u_k^A)_{k\in T_a}$ is independent of $(u_i^A)_{i\in Q}$ for $Q=[n]\setminus T_a$, and $K_\rho f_R=f_R$ at $\rho=1$, Lemma~\ref{lem:one-reference-set} applies with $\rho=1$ and $Y=Y_a^A$. Using $C'K_0^{-1/2}\le\eta/3$, we obtain $\|\mathcal O(Y_a^A)\|_{\op}\le C'n$ and
\[
 \|\mathcal O(Y_a^A)-H_{[n]\setminus T_a}\|_{\mathrm F,S}
 \le\frac{\eta}{3}\sqrt{|S|nd}
 \qquad\text{for every }S\subseteq[n]\setminus T_a.
\]

Extending these matrices by zero to $[n]\times[n]$, \eqref{eq:common-neighbor-gram} gives $\lambda^{-2}\widehat H^A=\sum_{a=1}^3w_a^A\odot\mathcal O(Y_a^A)$. Because $\sum_{a=1}^3w_a^A(i,j)=1$ for $i\ne j$,
\[
 \lambda^{-2}\widehat H^A-H
 =\sum_{a=1}^3w_a^A\odot
 \big(\mathcal O(Y_a^A)-H_{[n]\setminus T_a}\big),
\]
where the $a$th term vanishes on rows and columns in $T_a$. The triangle inequality and $0\le w_a^A\le1$ give the first bound of Lemma~\ref{lem:reference-source-gram}, and Lemma~\ref{lem:reference-weights} gives $\|\lambda^{-2}\widehat H^A\|_{\op}\le27C'n\le Cn$. A union bound over $a\in\{1,2,3\}$ gives failure probability at most $3C'(K_0^4/d+n^{-2})\le3C'(K_0^4/(C\log n)+n^{-2})$, which is $o(1)$ and depends only on $p_0$, $K_0$, and $n$.
\end{proof}

\subsection{Proof of Lemma~\ref{lem:reference-target-mean}}\label{app:local-gram}

We first record the conditional law of the target rows given $\mathcal F_a$, which is also used in Appendix~\ref{app:reference-proof}. Let $0<\rho\le1$ and $\pi=\id$, let $T_1^B,T_2^B,T_3^B$ be disjoint subsets of $[n]$ of size $r$, fix $a\in\{1,2,3\}$, and put $R=(u_k^B)_{k\in T_a^B}$. By Appendix~\ref{app:raw-map}, $Y_{a,i}=f_R(u_i^B)$ for $i\in Q_a$.

Since the pairs $(u_k^A,u_k^B)$ are independent over $k$ and $T_a^B\cap Q_a=\emptyset$, $R$ consists of $r$ independent uniform points and is independent of $(u_i^A)_{i\in Q_a}$. By Definition~\ref{def:correlated-RGG}, conditional on $u^A$, the vectors $u_i^B$ are independent, with each $u_i^B$ uniform on $\{v\in\mathbb S^{d-1}:\langle u_i^A,v\rangle=\rho\}$. Since $\mathcal F_a$ is generated by $u^A$ and $R$, the vectors $(u_i^B)_{i\in Q_a}$ have the same conditional distribution given $\mathcal F_a$. Because $f_R$ is $\mathcal F_a$-measurable, it follows that
\begin{equation}\label{eq:reference-row-mean}
 \mu_{a,i}=\E[f_R(u_i^B)\mid\mathcal F_a]=(K_\rho f_R)(u_i^A),\qquad i\in Q_a.
\end{equation}

\begin{proof}[Proof of Lemma~\ref{lem:reference-target-mean}]
Let $C'$ be the constant $C$ of Lemma~\ref{lem:one-reference-set}; we verify that the choices $K=(3C'/\eta)^2$, $c=1/(4C'K_0^3)$, and $C=27C'K_0$ from the proof of Lemma~\ref{lem:reference-source-gram} work here as well. Under the assumptions of Lemma~\ref{lem:reference-target-mean}, the three disjoint target reference sets have size $r\ge1$, so $3r\le n$, $n\ge3$, and $N=|Q_a|=n-r\ge n/2$. As before, $K_0\ge C'$, $C'K_0\log n\le d\le n/(C'K_0^3)$, and $d\rho^2\ge C\ge C'$. Hence Lemma~\ref{lem:one-reference-set} applies with $Q=Q_a$, $R$, and $\rho$, and \eqref{eq:reference-row-mean} identifies $\mu_a=\rho Y$ for the matrix $Y$ in that lemma.

Take the event of Lemma~\ref{lem:reference-target-mean} to be that of Lemma~\ref{lem:one-reference-set}. Since it is determined by $R$ and $(u_i^A)_{i\in Q_a}$, it is $\mathcal F_a$-measurable, and its failure probability is at most $C'(K_0^4/d+n^{-2})\le C'(K_0^4/(C\log n)+n^{-2})$, whose $o(1)$ bound depends only on $p_0$, $\eta$, and $K_0$. On this event, $\|\mu_a\|_{\op}=\rho\|Y\|_{\op}\le C'\rho\sqrt n\le C\rho\sqrt n$, and since $\rho^{-2}\mathcal O(\mu_a)=\mathcal O(Y)$, we also have $\|\rho^{-2}\mathcal O(\mu_a)-H_{Q_a}\|_{\mathrm F,S}\le C'K_0^{-1/2}\sqrt{|S|nd}\le\eta\sqrt{|S|nd}$ for every $S\subseteq Q_a$.
\end{proof}

\subsection{Proof of Lemma~\ref{lem:reference-score-gap}}\label{app:reference-proof}

Recall from Appendix~\ref{app:overlap-preliminaries} that $s_e^A=\langle u_i^A,u_j^A\rangle$ for $e=\{i,j\}$, $E_\sigma$ is the set of unordered pairs $e$ with $\sigma(e)\ne e$, and $N_\sigma=|E_\sigma|$; recall also $\Psi_\sigma$ from Appendix~\ref{app:overlap-mean}. In \eqref{eq:reference-term-split}, the first term is bounded from below using Lemma~\ref{itu-lem-robust-asymmetry} and \eqref{eq:reference-D-size}, while Lemmas~\ref{lem:reference-source-gram} and~\ref{lem:reference-target-mean} control the second and third terms. For the last two terms, we first show \eqref{eq:reference-row-mgf} for the rows $Y_{a,i}-\mu_{a,i}$ given $\mathcal F_a$, and then apply Lemma~\ref{itu-lem-block-hw}.

\begin{proof}[Proof of Lemma~\ref{lem:reference-score-gap}]
We first fix the constants. Let $c_\Psi$ and $C_\Psi$ be the constants $c$ and $C$ of Lemma~\ref{itu-lem-robust-asymmetry}, reducing $c_\Psi$ if needed so that $c_\Psi\le1$, and put $\eta=c_\Psi/48$. Let $K$ be the constant of Lemmas~\ref{lem:reference-source-gram} and~\ref{lem:reference-target-mean} for this $\eta$, let $K_1$ be the constant of Lemma~\ref{lem:raw-event}, and set $K_0=\max\{K,K_1^2\}$. Let $c_G$ and $C_G$ be the constants $c$ and $C$ of Lemmas~\ref{lem:reference-source-gram} and~\ref{lem:reference-target-mean} for these $\eta$ and $K_0$. All of these constants depend only on $p_0$. We prove the lemma with this $K_0$, $c_0=c_G$, $C_1=\max\{C_G,C_\Psi,3\}$, and a constant $c_1$ chosen at the end.

Assume the hypotheses of the lemma. Since $T_1^B,T_2^B,T_3^B$ are disjoint sets of size $r$, we have $3r\le n$, so Algorithm~\ref{alg:unrestricted-matching} defines $T_1,T_2,T_3$ and $n\ge3$. Since $\rho\le1$, we have $d\ge d\rho^2\ge C_1\log n$, which (as $\log n\ge1$) gives $d\rho^2\ge C_G$ and $d\ge3$. Thus Lemmas~\ref{itu-lem-robust-asymmetry}, \ref{lem:reference-source-gram}, \ref{lem:reference-target-mean}, and~\ref{lem:raw-event} all apply.

Let $R=(u_k^B)_{k\in T_a^B}$, which consists of $r$ independent uniform points (Appendix~\ref{app:local-gram}), and let $\mathcal E_R$ be the event of Lemma~\ref{lem:raw-event}. Because $\mathcal E_R$ depends only on $R$, it is $\mathcal F_a$-measurable, and $d\ge3\log n$ gives $\P[\mathcal E_R^c]\le2e^{-d}+K_1K_0^4/d\le2n^{-3}+K_1K_0^4/(3\log n)$.

Fix $i\in Q_a$ and $b\in\R^r$, and set $\gamma=b/(\lambda\sqrt r)$. For $j\le r$, let $\phi_j(t)=\1_{\{t\ge\tau_{p,d}\}}-\P[\langle u_i^B,R_j\rangle\ge\tau_{p,d}\mid\mathcal F_a]$. Since $Y_{a,i}=f_R(u_i^B)$, \eqref{eq:reference-row-mean} gives
\[
 \langle b,Y_{a,i}-\mu_{a,i}\rangle=\sum_{j=1}^r\gamma_j\phi_j(\langle u_i^B,R_j\rangle).
\]
Given $\mathcal F_a$, each $\phi_j$ is deterministic with range contained in an interval of length one, and $\phi_j(\langle u_i^B,R_j\rangle)$ has mean zero. Moreover, as noted in Appendix~\ref{app:local-gram}, given $\mathcal F_a$, $u_i^B$ has the law of $\rho u_i^A+\bar\rho U'$, where $\bar\rho=\sqrt{1-\rho^2}$ and $U'$ is uniform on the unit sphere of $(u_i^A)^\perp$. Applying Lemma~\ref{itu-lem-bounded-projection} conditional on $\mathcal F_a$ (with $u=u_i^A$, $U'$ in place of $U$, $R_j$ in place of $v_j$, and $\theta=1$) and using $\|\sum_jR_jR_j^\top\|_{\op}\le2r/d$ on $\mathcal E_R$ from Lemma~\ref{lem:raw-event}, we obtain
\begin{equation}\label{eq:reference-row-mgf}
 \E[\exp(\langle b,Y_{a,i}-\mu_{a,i}\rangle)\mid\mathcal F_a]
 \le\exp\Big(\frac rd\|\gamma\|^2\Big)
 =\exp\Big(\frac{\|b\|^2}{d\lambda^2}\Big)
 \le\exp\Big(\frac{K_1^2\|b\|^2}2\Big)
\end{equation}
on $\mathcal E_R$ for all $i\in Q_a$ and $b\in\R^r$, where the last step uses $K_1^2d\lambda^2\ge2$ from Lemma~\ref{lem:raw-event}.

Let $\mathcal E_\Psi$ be the event that \eqref{eq:overlap-psi-bound} holds with $c=c_\Psi$, let $\mathcal E_H$ and $\mathcal E_\mu$ be the events of Lemmas~\ref{lem:reference-source-gram} and~\ref{lem:reference-target-mean}, and define
\[
 \mathcal G_a=\mathcal E_\Psi\cap\mathcal E_H\cap\mathcal E_\mu\cap\mathcal E_R.
\]
Since $\mathcal E_\Psi$ and $\mathcal E_H$ are determined by $u^A$ while $\mathcal E_\mu$ and $\mathcal E_R$ are $\mathcal F_a$-measurable, $\mathcal G_a$ is $\mathcal F_a$-measurable. By Lemmas~\ref{itu-lem-robust-asymmetry}, \ref{lem:reference-source-gram}, and~\ref{lem:reference-target-mean} and our bound on $\P[\mathcal E_R^c]$, we have $\P[\mathcal G_a^c]=o(1)$, where the $o(1)$ term depends only on $p_0$.

Fix a realization in $\mathcal G_a$ and a permutation $\sigma\ne\id$, and set $S=\{i:\sigma(i)\ne i\}$ and $m=m_\sigma=|S|$. For $e=\{i,j\}$ with $i\ne j$, we have $H_{ij}-(H_\sigma)_{ij}=d(s_e^A-s_{\sigma(e)}^A)$, which vanishes unless $e\in E_\sigma$; counting both entries for each unordered pair gives $\|H-H_\sigma\|_{\mathrm F}^2=2d^2\sum_{e\in E_\sigma}(s_e^A-s_{\sigma(e)}^A)^2$. In $\Psi_\sigma$, the summand of $e$ vanishes unless $s_{\sigma(e)}^A<\tau_{p,d}<s_e^A$, in which case it is at most $\sqrt d(s_e^A-\tau_{p,d})\le\sqrt d\,|s_e^A-s_{\sigma(e)}^A|$. Hence
\begin{align*}
 c_\Psi mn
 &\overset{\mathrm{(a)}}{\le}\Psi_\sigma
 \le\sqrt d\sum_{e\in E_\sigma}|s_e^A-s_{\sigma(e)}^A|\\
 &\overset{\mathrm{(b)}}{\le}\sqrt{dN_\sigma}\Big(\sum_{e\in E_\sigma}(s_e^A-s_{\sigma(e)}^A)^2\Big)^{1/2}
 \overset{\mathrm{(c)}}{\le}\sqrt{\frac{mn}{2d}}\|H-H_\sigma\|_{\mathrm F},
\end{align*}
where $\mathrm{(a)}$ uses \eqref{eq:overlap-psi-bound} on $\mathcal G_a$, $\mathrm{(b)}$ applies Cauchy--Schwarz over $E_\sigma$, and $\mathrm{(c)}$ uses $N_\sigma\le mn$ from \eqref{eq:overlap-pair-count} and the identity for $\|H-H_\sigma\|_{\mathrm F}^2$. Thus $\|H-H_\sigma\|_{\mathrm F}\ge\sqrt2\,c_\Psi\sqrt{mnd}$.

Set $M=\lambda^{-2}\widehat H^A-H$, so that $D=(H+M)_\sigma-(H+M)$ and $D-(H_\sigma-H)=M_\sigma-M$. Since $(M_\sigma-M)_{ij}=0$ whenever $\sigma$ fixes both $i$ and $j$, we have $\|M_\sigma-M\|_{\mathrm F}\le\|M_\sigma\|_{\mathrm F,S}+\|M\|_{\mathrm F,S}=2\|M\|_{\mathrm F,S}$, where the equality holds because $\sigma(S)=S$ implies that $(i,j)\mapsto(\sigma(i),\sigma(j))$ permutes the entries with an index in $S$. Lemma~\ref{lem:reference-source-gram} with this $S$ yields the first bound in
\begin{equation}\label{eq:reference-D-size}
 \|D-(H_\sigma-H)\|_{\mathrm F}\le2\eta\sqrt{mnd},\qquad
 \|D\|_{\mathrm F}\ge c_\Psi\sqrt{mnd},\qquad
 \|D\|_{\op}\le2C_Gn.
\end{equation}
The second bound follows from the first, the lower bound on $\|H-H_\sigma\|_{\mathrm F}$, and $\sqrt2\,c_\Psi-2\eta\ge c_\Psi$; the third follows from Lemma~\ref{lem:reference-source-gram} since $\lambda^{-2}\widehat H^A_\sigma$ is a permutation conjugate of $\lambda^{-2}\widehat H^A$. Since $D_a=w_a\odot D_{Q_a}$, Lemma~\ref{lem:reference-weights} and \eqref{eq:reference-D-size} give $\|D_a\|_{\mathrm F}\le\|D\|_{\mathrm F}$ and $\|D_a\|_{\op}\le9\|D_{Q_a}\|_{\op}\le18C_Gn$.

\emph{Part~(a).} Taking the conditional expectation of \eqref{eq:reference-term-split} given $\mathcal F_a$ leaves its first line, so
\begin{align*}
 \E[\Delta_{\sigma,a}\mid\mathcal F_a]
 &\overset{\mathrm{(a)}}{=}\frac{\rho^2}6\|D\|_{\mathrm F}^2+\rho^2\langle D_a,M\rangle-\langle D_a,\mathcal O(\mu_a)-\rho^2H\rangle\\
 &\overset{\mathrm{(b)}}{\ge}\frac{\rho^2}6\|D\|_{\mathrm F}^2
   -\|D_a\|_{\mathrm F}\big(\rho^2\|M\|_{\mathrm F,S}+\|\mathcal O(\mu_a)-\rho^2H_{Q_a}\|_{\mathrm F,S\cap Q_a}\big)\\
 &\overset{\mathrm{(c)}}{\ge}\frac{\rho^2}6\|D\|_{\mathrm F}^2-2\eta\rho^2\sqrt{mnd}\|D\|_{\mathrm F}
 \overset{\mathrm{(d)}}{\ge}\frac{\rho^2}8\|D\|_{\mathrm F}^2
 \overset{\mathrm{(e)}}{\ge}\frac{c_\Psi^2}8\rho^2mnd,
\end{align*}
where $\mathrm{(a)}$ replaces $\mu_a\mu_a^\top$ by $\mathcal O(\mu_a)$ since $D_a$ has zero diagonal; $\mathrm{(b)}$ applies Cauchy--Schwarz on the support of $D_a$, which lies in entries with an index in $S\cap Q_a$; $\mathrm{(c)}$ uses $\|D_a\|_{\mathrm F}\le\|D\|_{\mathrm F}$, Lemma~\ref{lem:reference-source-gram} on $S$, Lemma~\ref{lem:reference-target-mean} on $S\cap Q_a$, and $|S|=m$; $\mathrm{(d)}$ uses $\sqrt{mnd}\le\|D\|_{\mathrm F}/c_\Psi$ from \eqref{eq:reference-D-size} and $2\eta/c_\Psi=1/24=1/6-1/8$; and $\mathrm{(e)}$ uses \eqref{eq:reference-D-size} again.

\emph{Part~(b).} Set $W=\langle D_a,Y_aY_a^\top-\mu_a\mu_a^\top\rangle$ and $t=\rho^2\|D\|_{\mathrm F}^2/8$. Since $D_a$ is symmetric, \eqref{eq:reference-term-split} and part~(a) give $\Delta_{\sigma,a}-\E[\Delta_{\sigma,a}\mid\mathcal F_a]=-W$. Note that $t$ is $\mathcal F_a$-measurable and positive by \eqref{eq:reference-D-size}. If $D_a=0$, then $W=0<t$ and part~(b) holds directly, so assume $D_a\ne0$.

Given $\mathcal F_a$, the matrices $D_a$ and $\mu_a$ are fixed, and the rows $Y_{a,i}-\mu_{a,i}$ ($i\in Q_a$) are independent and centered; on $\mathcal G_a$, they also satisfy \eqref{eq:reference-row-mgf}. Since $D_a$ is symmetric with zero diagonal, $W$ has the form \eqref{appD-eq-quadratic-score}. Applying Lemma~\ref{itu-lem-block-hw} conditional on $\mathcal F_a$ in dimension $r$ (with $K_1$, $D_a$, $\mu_a$, and $Y_{a,i}-\mu_{a,i}$ in place of $K$, $C$, $\mu$, and $Z_i$, and letting $c_{\mathrm{HW}}$ be its absolute constant) gives
\begin{align}
 &~\P\big[\Delta_{\sigma,a}-\E[\Delta_{\sigma,a}\mid\mathcal F_a]\le-t\mid\mathcal F_a\big]\notag\\
 \overset{\mathrm{(a)}}{\le}&~2\exp\Big(-c_{\mathrm{HW}}\min\Big\{
   \frac{t^2}{K_1^4r\|D_a\|_{\mathrm F}^2+K_1^2\|D_a\mu_a\|_{\mathrm F}^2},
   \frac{t}{K_1^2\|D_a\|_{\op}}\Big\}\Big)\notag\\
 \overset{\mathrm{(b)}}{\le}&~2\exp\Big(-c\min\Big\{
   \frac{\rho^4\|D\|_{\mathrm F}^2}{d+\rho^2n},
   \frac{\rho^2\|D\|_{\mathrm F}^2}{n}\Big\}\Big)
 \overset{\mathrm{(c)}}{\le}2\exp\big(-c_2m\min\{n\rho^4,d\rho^2\}\big),
 \label{eq:reference-tail}
\end{align}
where $\mathrm{(a)}$ uses $\{\Delta_{\sigma,a}-\E[\Delta_{\sigma,a}\mid\mathcal F_a]\le-t\}=\{W\ge t\}$; $\mathrm{(b)}$ uses $r\le2K_0d$, $\|D_a\|_{\mathrm F}\le\|D\|_{\mathrm F}$, $\|D_a\|_{\op}\le18C_Gn$, and $\|D_a\mu_a\|_{\mathrm F}\le\|D_a\|_{\mathrm F}\|\mu_a\|_{\op}\le C_G\rho\sqrt n\|D\|_{\mathrm F}$ by Lemma~\ref{lem:reference-target-mean}; and $\mathrm{(c)}$ uses $\|D\|_{\mathrm F}^2\ge c_\Psi^2mnd$ and $nd\rho^4/(d+\rho^2n)\ge\min\{n\rho^4,d\rho^2\}/2$. Both $c$ and $c_2>0$ depend only on $p_0$, since $c_\Psi$, $K_0$, $K_1$, and $C_G$ do.

Taking $c_1=\min\{c_\Psi^2/8,c_2\}$, the bounds of part~(a) and \eqref{eq:reference-tail} hold simultaneously for all $\sigma\ne\id$ on $\mathcal G_a$, with constants and an $o(1)$ term independent of $p\in[p_0,1-p_0]$ and of $T_1^B,T_2^B,T_3^B$.
\end{proof}

\section{Proofs for reconstruction and joint alignment}\label{app:reconstruction}
\subsection{Reconstruction error}\label{app:coarse-reconstruction}\label{app:empirical-rigidity}\label{app:feasible-diameter}\label{app:rms-lemmas}

For $i\ne j$, let $s_{ij}=\langle u_i^A,u_j^A\rangle$, and define
\[
 \psi(\langle x,y\rangle)
 =\P_{U\sim\operatorname{Unif}(\mathbb S^{d-1})}
 [\langle x,U\rangle\ge\tau_{p,d},\ \langle y,U\rangle\ge\tau_{p,d}],
 \qquad x,y\in\mathbb S^{d-1}.
\]
Conditional on $u_i^A$ and $u_j^A$, the fraction of common neighbors of $i$ and $j$ satisfies
\[
 \E\Big[\frac{1}{n-2}\sum_{k\ne i,j} A_{ik}A_{jk}\Bigm|u_i^A,u_j^A\Big]=\psi(s_{ij}),
\]
so inverting $\psi$ gives an estimate of $s_{ij}$. Let $\Pi_I$ denote projection onto $I=[\psi(-1/4),\psi(1/4)]$, and take the inverse of $\psi$ on $[-1/4,1/4]$. We set $\widehat G_{ii}=1$ and define
\begin{align}
 \widehat G_{ij}
 &=\psi^{-1}\Big(\Pi_I\Big(\frac{1}{n-2}\sum_{k\ne i,j}A_{ik}A_{jk}\Big)\Big),
 \qquad i\ne j,\notag\\
 Y(\widehat G)
 &\in\argmin_{Y\text{ feasible}}\max_{i,j}|(YY^\top)_{ij}-\widehat G_{ij}|.
 \label{eq:gram-feasible-fit}
\end{align}
Here $Y$ is feasible if its rows $Y_i^\top$ have unit norm and satisfy $(2A_{ij}-1)(\langle Y_i,Y_j\rangle-\tau_{p,d})\ge0$ for every $i<j$. In this way, $Y(\widehat G)$ fits unit vectors to the estimated inner products under the observed edge and non-edge constraints, and estimates $u^A$ up to a common orthogonal transformation. For $B$, we apply the same construction in its observed vertex order. Throughout, constants may depend on $p_0$.

\begin{proposition}\label{dc-rms}
Suppose $p\in[p_0,1-p_0]$, $d\ge C\log n$, and $n\ge Cd^5\log n$ for a sufficiently large $C=C(p_0)$. With probability at least $1-n^{-2}$, there exists $O\in O(d)$ such that
\[
 \frac{\|Y(\widehat G)-u^AO^\top\|_{\mathrm F}}{\sqrt n}
 \le C\frac{d^{5/2}\log n}{n}.
\]
\end{proposition}

The common-neighbor counts give an initial bound on the error after alignment. To improve this bound, we use pairs whose true inner product lies close to the threshold $\tau_{p,d}$. If $s_{ij}=\tau_{p,d}+t$ with $t>0$, preserving the edge prevents the inner product from decreasing by more than $t$; if $s_{ij}=\tau_{p,d}-t$, preserving the non-edge prevents it from increasing by more than $t$. We use these constraints for $t\le\varepsilon/\sqrt d$.

After aligning $Y$ to $u^A$ in Frobenius norm, let $P_i=I_d-u_i^A(u_i^A)^\top$ and let $\Delta_i=P_iY_i$ be the tangent displacement at vertex $i$. When $\langle Y_i,u_i^A\rangle\ge0$, the unit-norm condition gives $\|\Delta_i\|^2\le\|Y_i-u_i^A\|^2\le2\|\Delta_i\|^2$, so it is enough to bound $\sum_i\|\Delta_i\|^2$. To first order, $s_{ij}$ changes by
\begin{equation}\label{dc-first-order}
 \Delta_{ij}=\langle\Delta_i,u_j^A\rangle+\langle u_i^A,\Delta_j\rangle.
\end{equation}
Each $\Delta_{ij}$ vanishes under a common infinitesimal rotation $\Delta_i=Ku_i^A$ with $K^\top=-K$. Up to these rotations, the pairs near the threshold already control the squared displacements.

\begin{lemma}\label{rig-main}
Let $p\in[p_0,1-p_0]$. Suppose $n\ge3$, $d\ge C$, $0<\varepsilon\le1$, and $n\varepsilon\ge Cd^2\log n$. With probability at least $1-n^{-3}$, every choice of $\Delta_i\perp u_i^A$, $1\le i\le n$, satisfies
\begin{equation}\label{rig-main-bound}
 \sum_{\substack{i<j\\ |s_{ij}-\tau_{p,d}|\le\varepsilon/\sqrt d}}\Delta_{ij}^2
 \ge c\frac{n\varepsilon}{d}\inf_{K^\top=-K}\sum_i\|\Delta_i-Ku_i^A\|^2.
\end{equation}
\end{lemma}

The bound \eqref{rig-main-bound} counts changes in both directions, whereas feasibility restricts only movement toward the threshold. To keep track of the direction, set $W_{ii}=0$ and
\[
 W_{ij}=(2A_{ij}-1)\1_{\{|s_{ij}-\tau_{p,d}|\le\varepsilon/\sqrt d\}}, \qquad i\ne j,
\]
so that $W_{ij}\Delta_{ij}<0$ means the inner product moves toward the threshold to first order. If the signed sum $\sum_{i<j}W_{ij}(\|\Delta_i\|+\|\Delta_j\|)\Delta_{ij}$ is small relative to \eqref{rig-main-bound}, then the changes toward the threshold must make up a fixed fraction of \eqref{rig-main-bound}. Substituting \eqref{dc-first-order} splits this signed sum into a term controlled by $\|W\|_{\op}$ and a sum of terms at each vertex.

\begin{lemma}\label{rig-small-spectrum}\label{osl-pop-sign}
Suppose $p\in[p_0,1-p_0]$, $n\ge3$, $C\le d\le n$, $0<\varepsilon\le1$, and $n\varepsilon\ge C\log n$. With probability at least $1-n^{-4}$,
\begin{equation}\label{osl-S}
 \|W\|_{\op}\le C\big(n\varepsilon^2+\sqrt{n\varepsilon\log n}\big).
\end{equation}
\end{lemma}

At vertex $i$, the tangent displacement $\Delta_i$ is paired with $P_i\sum_{j\ne i}W_{ij}u_j^A$, while the number of selected pairs incident to $i$ controls how often its quadratic remainder appears.

\begin{lemma}\label{rig-sampled-R}
Under the hypotheses of Lemma~\ref{rig-small-spectrum}, with probability at least $1-n^{-4}$,
\begin{align}
 \max_i\Big\|P_i\sum_{j\ne i}W_{ij}u_j^A\Big\|
 &\le C\sqrt{n\varepsilon\log n},\label{osl-b}\\
 \max_i\sum_{j\ne i}|W_{ij}|&\le Cn\varepsilon.\label{osl-degrees}
\end{align}
\end{lemma}

\begin{proof}[Proof of Proposition~\ref{dc-rms}]
We first bound $\psi'$ from below to control the error in $\widehat G$. Let $\theta=\arccos\langle x,y\rangle$. The projection of a uniform point on $\mathbb S^{d-1}$ onto the plane spanned by $x$ and $y$ has a uniform polar angle, independent of its squared length $V\sim\mathrm{Beta}(1,(d-2)/2)$. When $\tau_{p,d}\ge0$ and $V\ge\tau_{p,d}^2$, the angles belonging to both caps form an arc of length $(2\arccos(\tau_{p,d}/\sqrt V)-\theta)_+$, and for $V<\tau_{p,d}^2$ the arc is empty. Since this length is $1$-Lipschitz in $\theta$ and is positive precisely when $\cos(\theta/2)>\tau_{p,d}/\sqrt V$ (that is, $V>2\tau_{p,d}^2/(1+\cos\theta)$), differentiating its expectation $2\pi\psi(\cos\theta)$ and using the beta tail give
\begin{equation}\label{dc-derivative}
 \psi'(s)=\frac{\P[V>2\tau_{p,d}^2/(1+s)]}{2\pi\sqrt{1-s^2}}
 =\frac{(1-2\tau_{p,d}^2/(1+s))_+^{(d-2)/2}}{2\pi\sqrt{1-s^2}}, \qquad -1<s<1.
\end{equation}
When $\tau_{p,d}<0$, replacing both caps by their complements changes their overlap probability by a constant independent of $s$, so \eqref{dc-derivative} holds for either sign. Since $d\tau_{p,d}^2\le1/(2p_0)$ by Lemma~\ref{lem:cap-residual-bounds}, we have $\inf_{|s|\le1/4}\psi'(s)\ge c(p_0)>0$ for $d\ge4/p_0$.

Next, the rows of $\sqrt d\,u^A$ are independent and isotropic, and their one-dimensional projections are uniformly sub-Gaussian by \eqref{eq:spherical-concentration}. Hence, for $n\ge Cd$, standard covariance concentration (see, e.g., \cite[Theorem~4.6.1]{Vershynin2018}) gives
\begin{equation}\label{appA-eq-covariance}
 \frac{n}{2d}I_d\preceq (u^A)^\top u^A\preceq\frac{2n}{d}I_d
\end{equation}
with probability at least $1-2e^{-cn}$. For any symmetric matrix $G$, let $Y=Y(G)$ be a minimizer in \eqref{eq:gram-feasible-fit} with $G$ in place of $\widehat G$, and put $\gamma=\max_{i,j}|(G-u^A(u^A)^\top)_{ij}|$. Since $u^A$ is feasible, every entry of $E=YY^\top-u^A(u^A)^\top$ has absolute value at most $2\gamma$, so $\|E\|_{\op}\le\|E\|_{\mathrm F}\le 2n\gamma$ and $\max_i\|E_{\cdot,i}\|\le 2\sqrt n\gamma$. Let $Z=(u^A)^+Y$. On the event \eqref{appA-eq-covariance}, we have $\|(u^A)^+\|_{\op}\le\sqrt{2d/n}$, and hence
\begin{align*}
 \|ZZ^\top-I_d\|_{\op}
 &=\|(u^A)^+E((u^A)^+)^\top\|_{\op}\le4d\gamma,\\
 \max_i\|ZY_i-u_i^A\|
 &=\max_i\|(u^A)^+E_{\cdot,i}\|\le2\sqrt{2d}\gamma.
\end{align*}
Let $Q$ be an orthogonal polar factor of $Z$. Since $|t-1|\le|t^2-1|$ for $t\ge0$, we have $\|Z-Q\|_{\op}\le\|ZZ^\top-I_d\|_{\op}$. Using $\|Y_i-Q^\top u_i^A\|=\|QY_i-u_i^A\|\le\|Q-Z\|_{\op}+\|ZY_i-u_i^A\|$, we obtain
\begin{equation}\label{dc-factor}
 \inf_{O\in O(d)}\max_i\|Y_i(G)-Ou_i^A\|
 \le 8d\max_{i,j}|(G-u^A(u^A)^\top)_{ij}|.
\end{equation}

By \eqref{eq:spherical-concentration} and a union bound, $\P[\max_{i\ne j}|s_{ij}|>1/4]\le n^2e^{-(d-1)/32}\le n^{-3}$. Given $u_i^A$ and $u_j^A$, the common-neighbor count is binomial with mean $(n-2)\psi(s_{ij})$. Hoeffding's bound \eqref{eq:bounded-mgf}, a union bound over pairs, and \eqref{dc-derivative} then give $\max_{i,j}|\widehat G_{ij}-s_{ij}|\lesssim\sqrt{(\log n)/n}$ with further failure probability at most $n^{-3}$. Let $Y$ be a rotation of $Y(\widehat G)$ that minimizes $\|Y-u^A\|_{\mathrm F}$. By \eqref{dc-factor}, there is some $O\in O(d)$ with $\max_i\|Y_i-Ou_i^A\|\lesssim d\sqrt{(\log n)/n}$. On \eqref{appA-eq-covariance}, the minimizing property of $Y$ implies
\[
 \sqrt{\frac{n}{2d}}\|O-I_d\|_{\mathrm F}
 \le \|u^A(O-I_d)\|_{\mathrm F}
 \le \|(u^A-Y)O\|_{\mathrm F}+\|YO-u^A\|_{\mathrm F}
 \le 2\|YO-u^A\|_{\mathrm F}.
\]
Since $\|YO-u^A\|_{\mathrm F}\le\sqrt n\max_i\|Y_i-Ou_i^A\|$, this gives $\|O-I_d\|_{\op}\le\|O-I_d\|_{\mathrm F}\lesssim d^{3/2}\sqrt{(\log n)/n}$, and thus $\max_i\|Y_i-u_i^A\|\lesssim d^{3/2}\sqrt{(\log n)/n}\le c/d$. The last inequality holds for any given $c>0$ by taking $C$ large enough in $n\ge Cd^5\log n$.

Now set $\varepsilon=ad^2\log n/n$ with a sufficiently large constant $a$, and write $r_i=\|\Delta_i\|$ for $\Delta_i=P_iY_i$. Differentiating $\|Ye^{tK}-u^A\|_{\mathrm F}^2$ at its minimum $t=0$ gives $\sum_i\langle\Delta_i,Ku_i^A\rangle=0$ for every skew-symmetric $K$, so the infimum in \eqref{rig-main-bound} is achieved at $K=0$. Thus \eqref{rig-main-bound} gives
\[
 \sum_{i<j}|W_{ij}|\Delta_{ij}^2\gtrsim\frac{n\varepsilon}{d}\sum_i r_i^2.
\]
On the other hand, writing $Y_i=\sqrt{1-r_i^2}\,u_i^A+\Delta_i$ gives $|\langle Y_i,Y_j\rangle-s_{ij}-\Delta_{ij}|\le 3(r_i^2+r_j^2)$. By feasibility of $Y$, it follows that $(-W_{ij}\Delta_{ij})_+\le\varepsilon/\sqrt d+3(r_i^2+r_j^2)$ whenever $|W_{ij}|=1$.

Using the symmetry of $W$ and \eqref{dc-first-order}, we bound the signed sum as
\begin{align*}
 \sum_{i<j}W_{ij}(r_i+r_j)\Delta_{ij}
 &=\sum_i r_i\Big\langle\Delta_i,P_i\sum_{j\ne i}W_{ij}u_j^A\Big\rangle
  +\sum_i\Big\langle\Delta_i,\sum_{j\ne i}W_{ij}r_j u_j^A\Big\rangle\\
 &\overset{\mathrm{(a)}}{\le}\Big(\max_i\Big\|P_i\sum_{j\ne i}W_{ij}u_j^A\Big\|+\|W\|_{\op}\Big)\sum_i r_i^2\\
 &\overset{\mathrm{(b)}}{\le}C\big(n\varepsilon^2+\sqrt{n\varepsilon\log n}\big)\sum_i r_i^2.
\end{align*}
Here $\mathrm{(a)}$ uses Cauchy--Schwarz and $\|W\operatorname{diag}(r_i)u^A\|_{\mathrm F}\le\|W\|_{\op}(\sum_i r_i^2)^{1/2}$ (since the rows of $u^A$ have unit norm), and $\mathrm{(b)}$ uses \eqref{osl-S} and \eqref{osl-b}. Relative to $n\varepsilon/d$, the last coefficient is at most $C'(d\varepsilon+a^{-1/2})$. Since $d\varepsilon\le a/(Cd^2)$, taking $a$ large and then $C$ large makes the signed sum at most half the lower bound in \eqref{rig-main-bound}.

For $|W_{ij}|=1$, we have $|\Delta_{ij}|\le r_i+r_j$ and $|\Delta_{ij}|=W_{ij}\Delta_{ij}+2(-W_{ij}\Delta_{ij})_+$. Multiplying by $r_i+r_j$, summing over these pairs, and subtracting the signed sum give
\begin{equation}\label{osl-violation-bound}
 \frac{n\varepsilon}{d}\sum_i r_i^2
 \lesssim \sum_{i<j}|W_{ij}|(r_i+r_j)(-W_{ij}\Delta_{ij})_+.
\end{equation}
Substituting the feasibility bound for $(-W_{ij}\Delta_{ij})_+$ and applying \eqref{osl-degrees} yield
\[
 \sum_i r_i^2\le C\sqrt d\,\varepsilon\sum_i r_i
                +Cd\max_i r_i\sum_i r_i^2.
\]
By the initial row bound, increasing $C$ in $n\ge Cd^5\log n$ ensures that $Cd\max_i r_i\le 1/2$. Absorbing the last term into the left-hand side and applying Cauchy--Schwarz give $\sum_i r_i^2\lesssim nd\varepsilon^2$. Since $\|Y_i-u_i^A\|^2\le 2r_i^2$, we conclude that
\begin{equation}\label{osl-rms}
 \frac{\|Y-u^A\|_{\mathrm F}}{\sqrt n}
 \lesssim\sqrt d\,\varepsilon=a\frac{d^{5/2}\log n}{n}.
\end{equation}
The two initial concentration bounds, \eqref{appA-eq-covariance}, and Lemmas~\ref{rig-main}--\ref{rig-sampled-R} have total failure probability at most $5n^{-3}\le n^{-2}$.
\end{proof}

\begin{proof}[Proof of Lemmas~\ref{rig-main} and~\ref{rig-small-spectrum}]
Let $w(s)=\1_{\{|s-\tau_{p,d}|\le\varepsilon/\sqrt d\}}$, $w_{ij}=w(s_{ij})=|W_{ij}|$ for $i\ne j$, and $\beta=\E[w_{12}]$. Recall that a coordinate of a uniform point on $\mathbb S^{k-1}$ has density
\begin{equation}\label{eq:spherical-coordinate-density}
 f_k(t)=\frac{\Gamma(k/2)}{\sqrt\pi\,\Gamma((k-1)/2)}(1-t^2)^{(k-3)/2},
 \qquad -1<t<1.
\end{equation}
By Lemma~\ref{lem:cap-residual-bounds}, we have $\sqrt d\,|s|\le 1+(2p_0)^{-1/2}$ whenever $w(s)=1$, and there $f_d(s)\asymp\sqrt d$ for $d\ge C(p_0)$ by Stirling's formula. Integrating over the band and using \eqref{eq:overlap-density-bounds} give
\begin{equation}\label{rig-scale}
 c\varepsilon\le\beta\le2\varepsilon, \qquad 1-s^2\ge\tfrac12\quad\text{if }w(s)=1.
\end{equation}

The cross terms of $\sum_{i<j}w_{ij}\Delta_{ij}^2$ involve the projections $P_{u^\perp}=I_d-uu^\top$, with $P_{(u_i^A)^\perp}=P_i$. After subtracting the mean $\beta$ of $w$, they correspond to the kernel
\begin{equation}\label{rig-residual}
 R(u,v)=(w(\langle u,v\rangle)-\beta)(P_{u^\perp}v)(P_{v^\perp}u)^\top.
\end{equation}
For $W$, the corresponding kernel is $\bar w(s)=w(s)\operatorname{sign}(s-\tau_{p,d})$, evaluated at $s=\langle u,v\rangle$. Let $\mu$ be the uniform probability measure on $\mathbb S^{d-1}$. For either kernel $\Xi\in\{R,\bar w\}$, as in Appendix~\ref{app:spherical-harmonics}, write $(T_\Xi g)(u)=\int\Xi(u,v)g(v)\,\mu(dv)$, and let $\Xi_A$ be the block matrix with off-diagonal blocks $\Xi(u_i^A,u_j^A)$ and zero diagonal blocks; thus $\bar w_A=W$ almost surely. We first prove
\begin{equation}\label{eq:rms-kernel-norms}
 \|T_R\|_{\op}\lesssim\varepsilon d^{-3/2}, \qquad
 \|T_{\bar w}\|_{\op}\lesssim\varepsilon^2.
\end{equation}

In \eqref{eq:zonal-laplace-representation}, set $\zeta(s)=s+\mathrm i\sqrt{1-s^2}\,T$, where $T$ is a coordinate of a uniform point on $\mathbb S^{d-2}$, so that $P_\ell^{(d)}(s)=\E[\zeta(s)^\ell]$. On the band $\{w(s)=1\}$, we have $|\zeta(s)|\le 1$ and $\|\zeta(s)\|_{L^3}\lesssim d^{-1/2}$ by Lemma~\ref{lem:zonal-coordinate-identities}, which gives $|\lambda_\ell(w)|\lesssim\beta d^{-\min\{\ell,3\}/2}$ for all $\ell\ge 1$.

Since $R(u,v)=R(v,u)^\top=P_{u^\perp}R(u,v)P_{v^\perp}$, it suffices to bound the quadratic form $\langle F,T_RF\rangle$ for $F\in L^2(\mu;\R^d)$ satisfying $u^\top F(u)=0$ almost everywhere. Let $\Phi(u)=uF(u)^\top$, and let subscripts on $F$ and $\Phi$ denote the entrywise harmonic projections in \eqref{eq:spherical-harmonic-decomposition}, with all inner products and norms taken in $L^2(\mu)$ and summed over entries. By the multiplier formula in Lemma~\ref{lem:spherical-harmonic-calculus},
\[
 \langle F,T_RF\rangle=\sum_{\ell\ge1}\lambda_\ell(w)
   \langle\Phi_\ell,\Phi_\ell^\top\rangle,
 \qquad \sum_{\ell\ge0}\|\Phi_\ell\|^2=\|F\|^2.
\]
The degrees $\ell\ge 3$ contribute at most $C\beta d^{-3/2}\|F\|^2$. For the first two degrees, we need
\begin{equation}\label{rig-low-degrees}
 |\langle\Phi_1,\Phi_1^\top\rangle|\le\frac{2}{d}\|F\|^2,
 \qquad |\langle\Phi_2,\Phi_2^\top\rangle|\lesssim\frac{\|F\|^2}{\sqrt d}.
\end{equation}

For any homogeneous harmonic polynomial $g$ of degree $j\ge 1$, direct differentiation shows that $x_ag-\|x\|^2\partial_ag/(2j+d-2)$ is harmonic. Hence $u_ag$ has only degrees $j+1$ and $j-1$ on the sphere, and
\begin{equation}\label{rig-lowering}
 (u_ag)_{j-1}=\frac{\partial_ag}{2j+d-2},
 \qquad \sum_a\|(u_ag)_{j-1}\|^2=\frac{j}{2j+d-2}\|g\|^2.
\end{equation}
Indeed, integration by parts gives $\int_{\|x\|\le 1}\|\nabla g\|^2\,dx=j\int_{\mathbb S^{d-1}}g^2\,dS$, while radial integration on the left-hand side gives $\frac{1}{2j+d-2}\int_{\mathbb S^{d-1}}\|\nabla g\|^2\,dS$, so $\|\nabla g\|^2=j(2j+d-2)\|g\|^2$ in $L^2(\mu)$.

Extend each $F_j$ homogeneously and write $(\nabla F_j)_{ab}=\partial_a(F_j)_b$. By \eqref{rig-lowering}, $\Phi_1=uF_0^\top+\nabla F_2/(d+2)$. Taking the trace and using $u^\top F(u)=0$ give $\operatorname{div}F_2=-(d+2)u^\top F_0$. Since $\langle u_a,g\rangle=\partial_ag/d$ for linear $g$, the cross term is
\[
 \frac{\langle uF_0^\top,(\nabla F_2)^\top\rangle}{d+2}
 =\frac{F_0^\top\nabla\operatorname{div}F_2}{d(d+2)}
 =-\frac{\|F_0\|^2}{d}.
\]
Using $\|u^\top F_0\|^2=\|F_0\|^2/d$ in the expansion and applying \eqref{rig-lowering} to $F_2$ give
\[
 |\langle\Phi_1,\Phi_1^\top\rangle|
 \le\frac{\|F_0\|^2}{d}+\frac{\|\nabla F_2\|^2}{(d+2)^2}
 =\frac{\|F_0\|^2}{d}+\frac{2\|F_2\|^2}{d+2}\le\frac{2}{d}\|F\|^2.
\]
For degree two, write $F_1(u)=Lu$; tangency and orthogonality give $\Tr(L)=d\int u^\top F_1(u)\,\mu(du)=0$. Since the constant part of $uF_1^\top$ is $L^\top/d$, \eqref{rig-lowering} gives
\[
 \Phi_2-uF_1^\top=-\frac{L^\top}{d}+\frac{\nabla F_3}{d+4}, \qquad
 \|\Phi_2-uF_1^\top\|\le\frac{\|F_1\|}{\sqrt d}
 +\sqrt{\frac{3}{d+4}}\|F_3\|,
\]
where $\|L\|_{\mathrm F}^2=d\|F_1\|^2$. For uniform $U$, polarizing \eqref{eq:spherical-coordinate-moments} yields
\[
 \langle uF_1^\top,F_1u^\top\rangle
 =\E[(U^\top LU)^2]=\frac{\|L\|_{\mathrm F}^2+\Tr(L^2)}{d(d+2)}
 \le\frac{2\|F_1\|^2}{d+2}.
\]
Replacing $uF_1^\top$ by $\Phi_2$ changes this inner product by at most $2\|F\|\|\Phi_2-uF_1^\top\|$ by Cauchy--Schwarz. This proves \eqref{rig-low-degrees} and the bound for $T_R$.

For $T_{\bar w}$, pairing points on opposite sides of $\tau_{p,d}$ in the multiplier integral gives
\[
 |\lambda_\ell(\bar w)|\le\frac{\varepsilon^2}{d}
    \sup_{w(s)=1}|(f_dP_\ell^{(d)})'(s)|.
\]
On the band, we have $f_d\lesssim\sqrt d$ and $|f_d'|\lesssim d$ by \eqref{eq:spherical-coordinate-density}. Moreover, for $|s|\le 1/2$, we have $|\zeta'(s)|\le 2$ and $1-|\zeta(s)|\ge 3(1-T^2)/8$. Differentiating \eqref{eq:zonal-laplace-representation} and using $\ell r^{\ell-1}\le(1-r)^{-1}$ for $0\le r<1$ give, uniformly in $\ell\ge 1$ and $d\ge 5$,
\[
 |(P_\ell^{(d)})'(s)|\le\frac{16}{3}\E[(1-T^2)^{-1}]
 =\frac{16}{3}\frac{d-3}{d-4},
\]
where the expectation follows from \eqref{eq:spherical-coordinate-density}. Since $|P_\ell^{(d)}|\le 1$, we obtain $|\lambda_\ell(\bar w)|\lesssim\varepsilon^2$ for all $\ell\ge 0$, and Lemma~\ref{lem:spherical-harmonic-calculus} gives \eqref{eq:rms-kernel-norms}.

We next bound the sampled matrix $\Xi_A$ for each $\Xi\in\{R,\bar w\}$. Under $C\le d\le n$ and $n\varepsilon\ge C\log n$, we claim that
\begin{equation}\label{rig-R-sample-bound}
 \|\Xi_A\|_{\op}\le4(e-1)n\|T_\Xi\|_{\op}+C\sqrt{n\varepsilon\log n}
\end{equation}
with probability at least $1-n^{-4}$.

Fix disjoint nonempty subsets $I,J\subseteq[n]$ and put $Q(u)=[\Xi(u,u_j^A)]_{j\in J}$. Both kernels satisfy
\[
 \|\Xi(u,v)\|_{\op}\le 1,\qquad
 \|\Xi(u,v)\|_{\op}^2\le w(\langle u,v\rangle)+\beta^2,\qquad
 \int\|\Xi(u,v)\|_{\mathrm F}^2\,\mu(du)\le\beta,
\]
using $\|R(u,v)\|_{\mathrm F}\le|w(\langle u,v\rangle)-\beta|$ for $R$. Let $Q_i=Q(u_i^A)$ if $\sum_{j\in J}w_{ij}\le Cn\varepsilon$, and let $Q_i=0$ otherwise; then $\|Q_i\|_{\op}^2\lesssim n\varepsilon$. Given $u_i^A$, this sum is $\mathrm{Bin}(|J|,\beta)$, so since $\beta\le 2\varepsilon$ and $n\varepsilon\ge C\log n$, \eqref{rig-psd-finite} and a union bound give $Q_i=Q(u_i^A)$ for all $i\in I$ except with probability at most $n^{-6}$.

Set $\Sigma=\int Q(u)^\top Q(u)\,\mu(du)$ and define $(L_jx)(u)=\Xi(u,u_j^A)x$. The $(j,k)$ block of $\Sigma$ is $L_j^*L_k$, so $\|\Sigma\|_{\op}=\|\sum_{j\in J}L_jL_j^*\|_{\op}$. The operators $L_jL_j^*$ are independent and positive, each with trace at most $\beta$ and mean $T_\Xi^2$ by symmetry. Hence, except on two events of probability at most $n^{-6}$ each,
\begin{align*}
 \Big\|\sum_{i\in I}Q_i^\top Q_i\Big\|_{\op}
 &\overset{\mathrm{(a)}}{\le}(e-1)n\|\Sigma\|_{\op}+Cn\varepsilon\log n\\
 &\overset{\mathrm{(b)}}{\le}(e-1)^2n^2\|T_\Xi\|_{\op}^2+Cn\varepsilon\log n.
\end{align*}
Here $\mathrm{(a)}$ follows by applying \eqref{rig-psd-finite} conditionally on $(u_j^A)_{j\in J}$, since the matrices $Q_i^\top Q_i$ are independent, have dimension at most $d|J|\le n^2$, and have mean at most $\Sigma$; $\mathrm{(b)}$ follows by applying \eqref{rig-psd-bound} to $L_jL_j^*$ with summand bound $\beta$. Taking square roots gives
\[
 \P[\|(\Xi_A)_{I,J}\|_{\op}>L]\le 3n^{-6},
 \qquad L=(e-1)n\|T_\Xi\|_{\op}+C\sqrt{n\varepsilon\log n}.
\]
Now choose $I\subseteq[n]$ by independent fair coin flips and set $J=I^c$. The symmetric matrix keeping only the blocks across the cut has norm $\|(\Xi_A)_{I,J}\|_{\op}\le n$ (and vanishes if either side is empty), with conditional mean $\Xi_A/2$ given $u^A$. By convexity,
\[
 \big(\tfrac12\|\Xi_A\|_{\op}-L\big)_+
 \le\E\big[(\|(\Xi_A)_{I,J}\|_{\op}-L)_+\mid u^A\big].
\]
By the fixed-cut bound, the expectation of the right-hand side is at most $3n^{-5}$. Since $L\ge 1$, Markov's inequality gives $\P[\|\Xi_A\|_{\op}>4L]\le 3n^{-5}/L\le n^{-4}$, proving \eqref{rig-R-sample-bound}. Taking $\Xi=\bar w$ and using \eqref{eq:rms-kernel-norms} then prove \eqref{osl-S}.

To prove \eqref{rig-main-bound}, subtract from $(\Delta_i)_i$ its orthogonal projection onto $\{(Ku_i^A)_i:K^\top=-K\}$. This preserves tangency and leaves every $\Delta_{ij}$ unchanged. For the resulting matrix $V$ with rows $\Delta_i^\top$, the product $(u^A)^\top V$ is symmetric and the infimum in \eqref{rig-main-bound} equals $\|V\|_{\mathrm F}^2$.

Conditional on $u_i^A$, the matrices $w_{ij}(P_iu_j^A)(P_iu_j^A)^\top$, $j\ne i$, are independent and lie between $0$ and $P_i$. By rotation invariance on $(u_i^A)^\perp$ and \eqref{rig-scale}, their common conditional mean is $\E[w_{ij}(1-s_{ij}^2)]P_i/(d-1)\succeq\beta P_i/(2d)$. Applying matrix Chernoff on $(u_i^A)^\perp$ with $\delta=1/5$ (see, e.g., \cite[Theorem~1.1]{Tropp2012}) and taking a union bound over $i$ give
\begin{equation}\label{rig-diagonal}
 \sum_{j\ne i}w_{ij}(P_iu_j^A)(P_iu_j^A)^\top
 \succeq\frac{3n\beta}{8d}P_i \qquad\text{for every }i
\end{equation}
except with probability at most $nd\exp(-cn\beta/d)\le n^{-4}$, where we used $(4/5)(n-1)/2\ge 3n/8$ since our assumptions imply $n\ge 16$.

The cross terms in $\Delta_{ij}^2$ with constant weight $\beta$ sum to $\beta\Tr\big(((u^A)^\top V)^2\big)=\beta\|(u^A)^\top V\|_{\mathrm F}^2$. Using \eqref{rig-residual} for the remaining cross terms, and then applying \eqref{rig-diagonal} together with $\Delta_i=P_i\Delta_i$, we get
\begin{align}
 \sum_{i<j}w_{ij}\Delta_{ij}^2
 &=\sum_{i\ne j}w_{ij}\langle\Delta_i,u_j^A\rangle^2
   +\beta\|(u^A)^\top V\|_{\mathrm F}^2
   +\sum_{i,j}\Delta_i^\top R(u_i^A,u_j^A)\Delta_j\notag\\
 &\ge\Big(\frac{3n\beta}{8d}-\|R_A\|_{\op}\Big)\|V\|_{\mathrm F}^2.
 \label{rig-energy-constant-kernel}
\end{align}
By \eqref{eq:rms-kernel-norms}, \eqref{rig-R-sample-bound}, and $\beta\asymp\varepsilon$, with probability at least $1-n^{-4}$,
\[
 \frac{d\|R_A\|_{\op}}{n\beta}
 \le C_1\Big(\frac{1}{\sqrt d}+d\sqrt{\frac{\log n}{n\varepsilon}}\Big)\le\frac{1}{4},
\]
where the last inequality follows from $d\ge C$ and $n\varepsilon\ge Cd^2\log n$ for $C$ large enough. Thus \eqref{rig-energy-constant-kernel} yields \eqref{rig-main-bound} with coefficient $n\beta/(8d)\gtrsim n\varepsilon/d$ and failure probability at most $2n^{-4}\le n^{-3}$.
\end{proof}

\begin{proof}[Proof of Lemma~\ref{rig-sampled-R}]
Fix $i$ and condition on $u_i^A$. By rotation invariance on $(u_i^A)^\perp$, the vectors $W_{ij}P_iu_j^A$, $j\ne i$, are independent with mean zero, each having norm at most $1$ and mean squared norm at most $\E[|W_{ij}|\mid u_i^A]=\beta\le 2\varepsilon$ by \eqref{rig-scale}. Applying rectangular matrix Bernstein with tail parameter $8\log n$ (see, e.g., \cite[Theorem~1.6]{Tropp2012}) bounds $\|P_i\sum_{j\ne i}W_{ij}u_j^A\|$ by $C(\sqrt{n\varepsilon\log n}+\log n)$ except with probability $(d+1)n^{-8}$. Since $d\le n$ and $n\varepsilon\ge C\log n$, a union bound over $i$ gives \eqref{osl-b} except with probability at most $2n^{-6}$.

Under the same conditioning, $\sum_{j\ne i}|W_{ij}|$ is $\mathrm{Bin}(n-1,\beta)$. Setting $\eta=n^{-7}$ in the scalar bound \eqref{rig-psd-finite} gives $\sum_{j\ne i}|W_{ij}|\le (e-1)(n-1)\beta+7\log n\lesssim n\varepsilon$ with failure probability at most $n^{-7}$. Summing over $i$ proves \eqref{osl-degrees}, and the two bounds hold together except with probability at most $3n^{-6}\le n^{-4}$.
\end{proof}

\subsection{Proof of Proposition~\ref{prop:graph-pointwise-reconstruction}}\label{app:pointwise-reconstruction}

Proposition~\ref{dc-rms} bounds the root-mean-square error and therefore limits the fraction of rows with large error. To estimate a fixed vertex $i$, we add it to a block and randomly relabel the vertices before fitting, so that its row is accurate with high constant probability. Repeating this on disjoint blocks and combining the estimates through inner products—which do not depend on the coordinate choice on each block—gives a bound that holds simultaneously for all vertices.

Specifically, partition $[n]$ into $\lceil 96\log n\rceil$ blocks whose sizes differ by at most one, and fit $Y(\widehat G)$ on each block $S$ to obtain $Y^S$. For $i\notin S$, apply the same estimator to $S\cup\{i\}$ after an independent uniform relabeling, restore the original labels, and align the resulting fit to $Y^S$ by minimizing their Frobenius distance on $S$, using a fixed rule for ties. Write $v_i^S$ for the resulting vector at $i$. Using the lower median throughout, set $G_{ii}=1$ and define, for $i\ne j$,
\[
 \widetilde G_{ij}=\operatorname{med}_{S:\,i,j\notin S}\langle v_i^S,v_j^S\rangle,
 \qquad G_{ij}=\operatorname{med}_{\mathrm{relabelings}}\widetilde G_{ij}.
\]
Here the outer median is taken over the product of the uniform relabelings, so $G_{ij}$ depends only on the graph. Finally, set $\widehat u^A=Y(G)$ as in \eqref{eq:gram-feasible-fit}.

\begin{proof}
Fix a block $S$ of size $s\asymp n/\log n$ and a vertex $i\notin S$. Since $n\ge Cd^5(\log n)^2$, Proposition~\ref{dc-rms} applies to both fits with RMS error $\delta=Cd^{5/2}(\log n)^2/n$ and failure probability at most $s^{-2}$ each. On the RMS event for $S\cup\{i\}$, choose a minimizing rotation using only the relabeled sample. At most $(s+1)/64$ rows have error larger than $8\delta$, and by exchangeability the position of $i$ is uniform and independent of this sample. Hence, for the aligned fit $Y$ on $S\cup\{i\}$, there exists $Q\in O(d)$ such that
\[
 \|Y-(u^A)_{S\cup\{i\}}Q^\top\|_{\mathrm F}\le\sqrt{s+1}\,\delta,
 \qquad \|v_i^S-Qu_i^A\|\le 8\delta,
\]
except with probability at most $s^{-2}+1/64$. By rotation invariance, the same bound holds conditional on $u_i^A$.

Choose coordinates in which $\|Y^S-(u^A)_S\|_{\mathrm F}\le\sqrt s\,\delta$ on the RMS event for $S$. In these coordinates, the alignment minimizes $\|Y_S-Y^S\|_{\mathrm F}$. Comparing $Y_S$ with $Y_SQ$ and using the triangle inequality give
\begin{align*}
 \|Y_S-Y^S\|_{\mathrm F}
 &\le\|Y_SQ-Y^S\|_{\mathrm F}\le C\sqrt s\,\delta,\\
 \|(u^A)_S(Q^\top-I_d)\|_{\mathrm F}
 &\le\|(u^A)_SQ^\top-Y_S\|_{\mathrm F}
   +\|Y_S-Y^S\|_{\mathrm F}+\|Y^S-(u^A)_S\|_{\mathrm F}
  \le C\sqrt s\,\delta.
\end{align*}
By \eqref{appA-eq-covariance}, the smallest singular value of $(u^A)_S$ is at least $\sqrt{s/(2d)}$ except with probability at most $2e^{-cs}$. On this event, $\|Q-I_d\|_{\op}\le C\sqrt d\,\delta$ and hence $\|v_i^S-u_i^A\|\le C\sqrt d\,\delta$.

Now fix $i\ne j$ and condition on $u_i^A$ and $u_j^A$. For a block $S$ that omits both vertices, the fit on $S\cup\{i\}$ is independent of $u_j^A$ (and likewise with $i,j$ swapped), while both $Y^S$ and the covariance bound on $S$ are independent of $u_i^A$ and $u_j^A$. Thus the two row bounds hold in the same coordinates except with probability at most $3s^{-2}+1/32+2e^{-cs}\le 1/4$. Since the fitted vectors have unit norm, their inner product then differs from $s_{ij}$ by at most $C\sqrt d\,\delta$.

Given $u_i^A$ and $u_j^A$, disjoint blocks and independent relabelings produce independent estimates of $s_{ij}$ across at least $96\log n-2$ blocks. A median error requires at least half of these blocks to fail, so applying \eqref{eq:bounded-mgf} to the block failure indicators gives
\[
 \P\big[|\widetilde G_{ij}-s_{ij}|>C\sqrt d\,\delta\mid u_i^A,u_j^A\big]
 \le e^{-(96\log n-2)/8}=e^{1/4}n^{-12}.
\]
For fixed $u^A$, an error larger than $C\sqrt d\,\delta$ in $G_{ij}$ requires an error of this size for at least half of the relabelings. Averaging over $u^A$ and taking a union bound over all pairs give
\[
 \P\big[\max_{i,j}|G_{ij}-s_{ij}|>C\sqrt d\,\delta\big]
 \le 2\binom{n}{2}e^{1/4}n^{-12}.
\]
On the covariance event \eqref{appA-eq-covariance} for the full sample, \eqref{dc-factor} yields
\[
 \inf_{O\in O(d)}\max_i\|\widehat u_i^A-Ou_i^A\|
 \le Cd^{3/2}\delta\le C\frac{d^4(\log n)^2}{n},
\]
with total failure probability at most $2e^{-cn}+2\binom{n}{2}e^{1/4}n^{-12}\le n^{-2}$.
\end{proof}

\subsection{Proof of Proposition~\ref{ial-prop-small-dimension-alignment}}\label{app:joint-alignment}

We treat competing permutations $\sigma\ne\id$ in two cases according to the number of moved vertices $m_\sigma$: when $m_\sigma$ is small, the correctly matched pairs force $M$ close to the identity; when $m_\sigma$ is large, a single $M$ must fit many disjoint false pairs.

Ordering the target estimates as $(\widehat u^B_{\pi(i)})_{i\le n}$ replaces $\sigma$ by $\pi^{-1}\circ\sigma$, so we may take $\pi=\id$. Rotating the two estimates by $Q_A,Q_B\in O(d)$ does not change \eqref{ial-eq-joint-estimator}, since $Q_A^\top M Q_B$ ranges over the same set of contractions as $M$. Put $\eta=4Cd^4(\log n)^2/n$, with $C$ from \eqref{loo-max-bound}. By Proposition~\ref{prop:graph-pointwise-reconstruction}, after rotation all row errors are at most $\eta/4$ except with probability at most $2n^{-2}$. Since all fitted vectors have unit norm, every fitted inner product has error at most $\eta/2$. Because the true pairs have inner product $\rho$, it suffices to rule out
\[
 \max_i|\langle u_i^A,Mu_{\sigma(i)}^B\rangle-\rho|\le\eta
 \qquad\text{for any }\sigma\ne\id,\ \|M\|_{\op}\le 1.
\]

For a random variable $T$ with density $f_d$ or $f_{d-1}$, the bounds \eqref{eq:spherical-coordinate-density} and \eqref{eq:overlap-density-bounds} show that its density at $t$ is at most $\sqrt d\exp(-dt^2/4)$ for $d\ge 8$. When $|s|\le 1/4$, $0<b\le\rho/4$, and $0<\gamma\le 1$, the event $\{|\rho s+\gamma T-\rho|\le b\}$ restricts $T$ to an interval of length $2b/\gamma$ above $\rho/(2\gamma)$, and therefore
\begin{equation}\label{ial-eq-conditional-band}
 \P[|\rho s+\gamma T-\rho|\le b]
 \le \frac{2b\sqrt d}{\gamma}\exp\Big(-\frac{d\rho^2}{16\gamma^2}\Big)
 \le 2b\sqrt d\exp(-d\rho^2/16),
\end{equation}
where the second inequality uses $d\rho^2\ge 8$ (for $\gamma=0$, the event is empty). In both uses below, $b\le 4d\eta\le C/d\le\rho/4$; since $n\eta\lesssim d^6$ and $d\rho^2\ge C\log d$, the bound in \eqref{ial-eq-conditional-band} is at most $1/(nd^8)$.

Suppose first that $m_\sigma\le n/(8d^2)$. At each fixed vertex $i$, we have $|\langle M-I_d,Z_i\rangle|\le\eta$, where $Z_i=u_i^A(u_i^B)^\top$. By \eqref{eq:overlap-latitude-law}, the conditional second moment of $u_i^B$ given $u_i^A$ has eigenvalues $\rho^2$ and $(1-\rho^2)/(d-1)$, both at least $3/(4d)$ since $1/d\le\rho^2\le 1/4$. Thus every $N\in\R^{d\times d}$ satisfies
\[
 \E[\langle N,Z_i\rangle^2]\ge\frac{3}{4d}\E[\|N^\top u_i^A\|^2]
 =\frac{3}{4d^2}\|N\|_{\mathrm F}^2.
\]
The matrices $Z_i$ are independent with $\|Z_i\|_{\mathrm F}=1$. Applying matrix Chernoff to the projections onto $Z_i$ (see, e.g., \cite[Remark~5.3]{Tropp2012}) gives $\sum_i\langle N,Z_i\rangle^2\ge n\|N\|_{\mathrm F}^2/(4d^2)$ for all $N$, except with probability at most $d^2\exp(-n/(6d^2))$. Taking $N=M-I_d$ and dropping the moved vertices give
\[
 n\eta^2\ge\sum_{i:\,\sigma(i)=i}\langle N,Z_i\rangle^2
 \ge\Big(\frac{n}{4d^2}-m_\sigma\Big)\|N\|_{\mathrm F}^2,
\]
so $\|M-I_d\|_{\mathrm F}\le\sqrt 8\,d\eta$. Every false pair must then satisfy $|\langle u_i^A,u_{\sigma(i)}^B\rangle-\rho|\le\eta+\|M-I_d\|_{\op}\le 4d\eta$.

By \eqref{eq:spherical-concentration}, $\max_{i\ne j}|s_{ij}|\le 1/4$ holds except with probability at most $n^2\exp(-(d-1)/32)$. Condition on any such $u^A$. For $i\ne j$, \eqref{eq:overlap-latitude-law} shows that $\langle u_i^A,u_j^B\rangle$ has the conditional law of $\rho s_{ij}+\sqrt{(1-\rho^2)(1-s_{ij}^2)}\,T$, where $T$ has density $f_{d-1}$. Taking $b=4d\eta$ in \eqref{ial-eq-conditional-band} gives probability at most $1/(nd^8)$ for each false pair. Because the target vertices $\sigma(i)$ are distinct across moved vertices, these events are conditionally independent given $u^A$, and summing over permutations gives at most
\[
 \sum_{m=2}^n n^m(nd^8)^{-m}\le 2d^{-16}.
\]

Now suppose $m_\sigma>n/(8d^2)$. We can pick $k=\lfloor n/(24d^2)\rfloor+1$ disjoint false pairs $(i,\sigma(i))$, since each choice removes at most two other moved vertices. Take an operator-norm $\eta$-net of the contraction ball, of size at most $(1+2/\eta)^{d^2}\le n^{d^2}$; if some contraction fits all pairs within $\eta$, its closest net point fits the $k$ selected false pairs within $2\eta$. At a fixed net point $M$, each false inner product $\langle u_i^A,Mu_j^B\rangle$, conditional on $u_i^A$, has the same law as $\|M^\top u_i^A\|T$, where $T$ has density $f_d$. Applying \eqref{ial-eq-conditional-band} with $s=0$, $\gamma=\|M^\top u_i^A\|\le 1$, and $b=2\eta$ bounds the probability of this event by $1/(nd^8)$. By independence across the $k$ disjoint pairs, a union bound over the net and over the at most $n^{2k}/k!$ choices of $k$ disjoint pairs gives
\[
 n^{d^2}\frac{n^{2k}}{k!}(nd^8)^{-k}
 \le n^{d^2}(24ed^{-6})^k
 \le \exp\big(-n\log d/(8d^2)\big),
\]
where the last inequality uses $d^2\log n\le k\log d$ for large $n$, which follows from $n\ge Cd^7\log n$. The exceptional probabilities sum to $o(1)$ uniformly in the stated regime, so the true permutation is the unique minimizer with probability $1-o(1)$.\qed

\section{Proofs for the information-theoretic lower bound}
\label{app:lower-bounds}

This appendix proves Lemmas~\ref{lem:geo-bad-cycle-moments}, \ref{rotc-lem-likelihood}, and \ref{lem:restricted-replica}.

\subsection{Proof of Lemma~\ref{lem:geo-bad-cycle-moments}} \label{sec:cycle-proof}

We first specify the deterministic sequence in the lemma. Retain
$\varepsilon_n,L,F_\tau,\mathcal C_i$ and $\mathcal B_i$ from
\S\ref{subsec:geometric-converse}, and set
\[
 t=4\sqrt{\frac{\log n}{d}},\qquad
 c_m=\frac{\Gamma(m/2)}{\sqrt\pi\,\Gamma((m-1)/2)},\qquad
 q=\frac{2\varepsilon_n c_{d-1}}{\sqrt{1-\rho^2}}
       \left(\frac{1-2\rho^2}{1-\rho^2}\right)^{(d-4)/2}.
\]
For a sufficiently large absolute constant $C_1$, put
\begin{equation}\label{eq:geo-gamma}
 \gamma=C_1\left\{(1+d\rho^2)t+d\rho^4
             +d(\rho+\varepsilon_n)\varepsilon_n+d^{-1}\right\},
 \qquad q_-=qe^{-\gamma},\quad q_+=qe^\gamma.
\end{equation}
Our choice is
\begin{equation}\label{eq:geo-vn}
 v_n=\frac12(n-1)_{L-1}q_-^L,
 \qquad (x)_r=x(x-1)\cdots(x-r+1).
\end{equation}
All statements below hold uniformly in the regime
\eqref{eq:geo-regime}, with $C\ge24$, for
sufficiently large $n$. In particular,
$\rho\le1/4$, $t\le1/8$, and $\varepsilon_n\le1/64$.
The Gamma ratio and $\log(1-2\rho^2)-\log(1-\rho^2)
=-\rho^2+O(\rho^4)$ give
\begin{equation}\label{eq:geo-q-asymptotic}
 q=(1+o(1))\sqrt{\frac2\pi}\,
       \frac{d^{1/6}}n e^{-d\rho^2/2},
 \qquad \gamma=o(1),\quad L\gamma=O(1).
\end{equation}
For the error estimates, use
$L\le C\log n/\log d$ and
$L(1+d\rho^2)t\le C(\log n)^{3/2}/\sqrt d=O(1)$.
The remaining contributions to $L\gamma$ tend to zero: in particular,
$Ld\rho^4\le C\log n\log d/d=o(1)$,
$d\rho\varepsilon_n\le C\sqrt{\log n}\,n^{-2/3}$, and
$d\varepsilon_n^2\le n^{-4/3}$.
Consequently, with $\nu=nq_-$,
\begin{equation}\label{eq:geo-degree-lower}
 \nu\ge d^{1/8},\qquad \nu^L\ge n^4,
 \qquad v_n\ge\frac{\nu^L}{4n}\ge\frac{n^3}{4}.
\end{equation}
Here $1/6-1/48>1/8$ and
$(n-1)_{L-1}\ge n^{L-1}/2$, since $L^2/n=o(1)$.

We next estimate the strip events, conditional on the source vectors.
Write
\[
 X_{jk}=\1\{|\langle u_j^A,u_k^B\rangle-\rho|\le\varepsilon_n\},
 \qquad p_{jk}=\P(X_{jk}=1\mid u^A)\quad(j\ne k).
\]
Different target columns are conditionally independent.

\begin{lemma}
\label{lem:geo-strip-densities}
On $\Omega$, for distinct indices $j,k,\ell$,
\begin{align}
 q_-\le p_{jk}&\le q_+,\label{eq:geo-one-strip}\\
 \P(X_{jk}=X_{\ell k}=1\mid u^A)
   &\le e^\gamma p_{jk}p_{\ell k}.
 \label{eq:geo-two-strips}
\end{align}
\end{lemma}

\begin{proof}
Conditional on $u^A$, write
$u_k^B=\rho u_k^A+\sqrt{1-\rho^2}\,W_k$, where $W_k$ is uniform on
the unit sphere of $(u_k^A)^\perp$. For
$s=\langle u_j^A,u_k^A\rangle$, the density of
$\langle u_j^A,u_k^B\rangle$ is
\begin{equation}\label{eq:geo-single-density}
 f_s(x)=\frac{c_{d-1}}{\sqrt{(1-\rho^2)(1-s^2)}}
 \left[1-\frac{(x-\rho s)^2}{(1-\rho^2)(1-s^2)}
       \right]_+^{(d-4)/2}.
\end{equation}
The expression in brackets stays bounded away from zero when
$|s|\le t$ and $|x-\rho|\le\varepsilon_n$. Direct differentiation gives
\[
 |\partial_x\log f_s(x)|\le Cd(\rho+\varepsilon_n),\qquad
 |\partial_s\log f_s(\rho)|\le C(1+d\rho^2).
\]
Since $2\varepsilon_n f_0(\rho)=q$, integration proves
\eqref{eq:geo-one-strip}.

For the second bound, normalize the projections of
$u_j^A,u_\ell^A$ onto $(u_k^A)^\perp$ to unit vectors $e_1,e_2$.
Their inner product $r$ satisfies $|r|\le2t$ on $\Omega$.
Put $m=d-1$. The joint density of
$z_a=\langle e_a,W_k\rangle$, $a=1,2$, is
\[
 \frac{m-2}{2\pi\sqrt{1-r^2}}
 \left(1-\frac{z_1^2+z_2^2-2rz_1z_2}{1-r^2}
 \right)_+^{(m-4)/2},
\]
whereas each marginal density is
$c_m(1-z_a^2)_+^{(m-3)/2}$. On the two strips,
$|z_a|\le C(\rho+\varepsilon_n)$. Expanding the logarithm of the
ratio of the joint density to the product of its marginals bounds it by
\[
 C\left\{d^{-1}+t^2+(\rho+\varepsilon_n)^2
       +dt(\rho+\varepsilon_n)^2+d(\rho+\varepsilon_n)^4\right\}
 \le\gamma.
\]
The expansion is uniform because its logarithm arguments are bounded
away from zero. The last inequality follows from
$\rho^2\le t$, $t\le1$, and $\varepsilon_n\le1$ in the stated regime,
after increasing $C_1$. The separate affine changes from $z_1,z_2$
to the two inner products cancel in the density ratio. Integrating
proves \eqref{eq:geo-two-strips}.
\end{proof}

Fix a root $i$ and let $N=|\mathcal C_i|=(n-1)_{L-1}$. Define
\begin{equation}\label{eq:geo-raw-counts}
 D_i^F=\sum_{\tau\in\mathcal C_i}\1_{F_\tau},\qquad
 N_{ij}^F=\sum_{\substack{\tau\in\mathcal C_i\\\tau(i)=j}}\1_{F_\tau},
 \qquad \mu=\E[D_i^F\mid u^A].
\end{equation}
Each cycle uses every target column on it once, so on $\Omega$,
\begin{equation}\label{eq:geo-conditional-mean}
 2v_n=Nq_-^L\le\mu\le Nq_+^L
       =2e^{2L\gamma}v_n=O(v_n).
\end{equation}

\begin{lemma}\label{lem:geo-cycle-moments}
Uniformly on $\Omega$,
\begin{align}
 \frac{\Var(D_i^F\mid u^A)}{\mu^2}
 &\le e^\gamma-1+
 Ce^{5L\gamma}\left(\frac{L^2}{n}+\frac1\nu+\frac n{\nu^L}\right)
 =o(1),\label{eq:geo-cycle-variance}\\
 \frac{\sum_j\E[(N_{ij}^F)^2\mid u^A]}{\mu^2}
 &\le Ce^{5L\gamma}\left(\frac1\nu+\frac n{\nu^L}\right)
 =o(1).\label{eq:geo-cycle-images}
\end{align}
\end{lemma}

\begin{proof}
Condition on $u^A\in\Omega$. If two cycles $\tau,\sigma$ have $r$
common vertices and $e$ common directed edges, column independence and
Lemma~\ref{lem:geo-strip-densities} give
\begin{equation}\label{eq:geo-two-cycle-probability}
 \P(F_\tau\cap F_\sigma\mid u^A)
 \le e^{\gamma(r-e)}q_-^{-e}
       \P(F_\tau\mid u^A)\P(F_\sigma\mid u^A).
\end{equation}
In particular, the factor is at most $e^\gamma$ when the root is their
only common vertex.

Fix $\tau$ and choose $\sigma$ uniformly from $\mathcal C_i$.
For a nonempty proper subset $F$ of the edges of $\tau$, let $e=|F|$,
let $c$ be the number of its directed path components, and let $b=1$
if the root is incident to $F$, with $b=0$ otherwise.
Contracting these paths gives
\begin{equation}\label{eq:geo-path-contraction}
 \P_\sigma\{F\subseteq\operatorname{edges}(\sigma)\}
 =\frac{(L-e-1)_{c-b}}{(n-1)_{e+c-b}}
 \le\frac{2L^{c-b}}{n^{e+c-b}}.
\end{equation}
Indeed, there are $c$ prescribed blocks after contraction, together
with a prescribed singleton root if $b=0$. Choosing the remaining
vertices and arranging the $L-e$ blocks in a directed cycle gives
$\binom{n-e-c-1+b}{L-e-c-1+b}(L-e-1)!$ completions.
There are at most $L^c\binom{e-1}{c-1}$ choices of $F$ with given
$e,c$. By cyclic symmetry, the fraction incident to the root is
$(e+c)/L$, since each such edge set has $e+c$ incident vertices.

Let $E$ be the number of common directed edges of $\tau,\sigma$.
Expand
\[
 q_-^{-E}-1=
 \sum_{\varnothing\ne F\subseteq\operatorname{edges}(\tau)}
 (q_-^{-1}-1)^{|F|}
 \1\{F\subseteq\operatorname{edges}(\sigma)\}.
\]
For proper subsets, \eqref{eq:geo-path-contraction} and the preceding
count give an upper bound
\[
 C\sum_{e\ge1}\nu^{-e}
   \sum_{c=1}^e\binom{e-1}{c-1}
   \left\{(e+c)\left(\frac{L^2}{n}\right)^{c-1}
                  +\left(\frac{L^2}{n}\right)^c\right\}
 \le C\sum_{e\ge1}\frac{e}{\nu^e}
                   \left(1+\frac{L^2}{n}\right)^{e-1}
 \le\frac C\nu.
\]
Here $\nu\ge4$ and $L^2/n\le1/2$. The full edge set contributes
at most $q_-^{-L}/N\le2n/\nu^L$. Hence
\begin{equation}\label{eq:geo-shared-edge-sum}
 \E_\sigma[q_-^{-E}-1]
 \le C\left(\nu^{-1}+n\nu^{-L}\right).
\end{equation}
Also $q_-^{-E}\1\{E\ge1\}\le2(q_-^{-E}-1)$, since $q_-\le1/2$.

Two uniform rooted cycles share a vertex other than the root with
probability at most $(L-1)^2/(n-1)\le2L^2/n$.
Use the factor $e^\gamma$ in \eqref{eq:geo-two-cycle-probability}
when $r=1,e=0$, and the factor $e^{L\gamma}q_-^{-e}$ otherwise.
Replacing the two cycle probabilities by $q_+^L$ and using
$\mu\ge Nq_-^L$ costs at most $e^{4L\gamma}$ on these exceptional
pairs. Equation~\eqref{eq:geo-shared-edge-sum} now bounds their total
contribution and proves \eqref{eq:geo-cycle-variance} after subtracting
one from the normalized second moment.
Pairs with $\tau(i)=\sigma(i)$ share an edge and are covered entirely
by the $E\ge1$ contribution, proving \eqref{eq:geo-cycle-images}.
The stated limits follow from \eqref{eq:geo-q-asymptotic} and
\eqref{eq:geo-degree-lower}.
\end{proof}

It remains to show that most strip cycles preserve the target graph.
We use exactly the reflections and transformed graph defined in
\S\ref{subsec:geometric-converse}.

\begin{lemma}\label{lem:geo-graph-stability}
Fix the source vectors on a cycle $\tau$, with their adjacent inner
products of absolute value at most $1/4$. For $d\ge6$,
$0\le\rho\le1/4$, and $\varepsilon_n\le1/64$,
\begin{equation}\label{eq:geo-graph-stability}
 \P\{B'(\tau)\ne B\mid (u_j^A)_{j\text{ on }\tau},F_\tau\}
 \le C(nL\varepsilon_n+L^2\varepsilon_n\sqrt d).
\end{equation}
The bound holds for every deterministic edge threshold. Source vectors
outside the cycle are left unconditioned.
\end{lemma}

\begin{proof}
In observed label $j$, the reflection changes $u_j^B$ to
$H_{\tau^{-1}(j),j}u_j^B$. On $F_\tau$ its displacement is
\[
 \frac{2|\langle u_{\tau^{-1}(j)}^A,u_j^B\rangle-\rho|}
      {\|u_{\tau^{-1}(j)}^A-u_j^A\|}
 \le2\varepsilon_n.
\]
For two fixed unit vectors $v,v'$ at angle $\theta$ and an independent
uniform spherical point $W$, every cap threshold $b$ satisfies
\begin{equation}\label{eq:geo-cap-translation}
 \P\{\1\{\langle v,W\rangle\ge b\}
          \ne\1\{\langle v',W\rangle\ge b\}\}
 \le\theta/\pi\le\|v-v'\|/2.
\end{equation}
To see this, condition on the length of the projection onto the
two-dimensional plane of $v,v'$: the polar angle is uniform, and the
two cap arcs differ by a rotation of angle $\theta$, so their symmetric
difference has length at most $2\theta$.
Every target vector outside the cycle remains independent and uniform
under the conditioning in the lemma. Thus the at most $nL$ edges
leaving the cycle contribute at most $CnL\varepsilon_n$.

For internal edges, condition further on all the strip coordinates
$x_j=\langle u_{\tau^{-1}(j)}^A,u_j^B\rangle$.
The target vectors remain independent, and each has the form
\begin{equation}\label{eq:geo-affine-sphere}
\begin{gathered}
 u_j^B=m_j+r_jZ_j,\quad
 E_j=\operatorname{span}(u_j^A,u_{\tau^{-1}(j)}^A)^\perp,\\
 Z_j\sim\Unif(\mathbb S(E_j)),
 \quad m_j\perp E_j,\quad r_j^2=1-\|m_j\|^2.
\end{gathered}
\end{equation}
Inverting the two-by-two source Gram matrix, with
$s=\langle u_j^A,u_{\tau^{-1}(j)}^A\rangle$, gives
\[
 \|m_j\|^2=\frac{\rho^2+x_j^2-2s\rho x_j}{1-s^2}
 \le\frac{\rho^2+x_j^2}{1-|s|}
 \le\frac43\left\{\left(\frac14\right)^2+
                      \left(\frac{17}{64}\right)^2\right\}<\frac14.
\]
The conditional density of $\langle u_j^B,u_k^B\rangle$, given
$u_j^B$, is bounded by
$C\sqrt d/(r_k\|\operatorname{Proj}_{E_k}u_j^B\|)$.
Let $F=E_j\cap E_k$, whose dimension is at least $d-4$.
Then $\|\operatorname{Proj}_{E_k}u_j^B\|
\ge r_j\|\operatorname{Proj}_FZ_j\|$.
For a uniform point on a sphere in dimension $m=d-2\ge4$, the
squared projection onto a fixed $(m-2)$-dimensional subspace has law
$\operatorname{Beta}((m-2)/2,1)$; hence
\[
 \E\|\operatorname{Proj}_FZ_j\|^{-1}
 \le\frac{m-2}{m-3}\le2.
\]
Since $r_j,r_k\ge\sqrt3/2$, averaging proves a density bound
$C\sqrt d$, also after mixing over the strip coordinates.
An internal edge can change only if its original inner product lies
within $4\varepsilon_n$ of its threshold. A union bound over fewer
than $L^2/2$ internal edges proves the remaining term.
\end{proof}

\begin{proof}[Completion of the proof of Lemma~\ref{lem:geo-bad-cycle-moments}]
By \eqref{eq:geo-conditional-mean}, $2v_n\le\mu=O(v_n)$ on $\Omega$.
Chebyshev's inequality and Lemma~\ref{lem:geo-cycle-moments} give
\[
 \P\{D_i^F<3v_n/2;\Omega\}=o(1),\qquad
 \E\left[\1_\Omega\sum_j(N_{ij}^F)^2\right]=o(v_n^2).
\]
Let $R_i$ count those $\tau\in\mathcal C_i$ for which
$\Omega\cap F_\tau$ holds but $B'(\tau)\ne B$.
For each cycle, let $\Omega_\tau$ impose the coherence bound defining
$\Omega$ only on its source vertices. Since
$\Omega\subseteq\Omega_\tau$, Lemma~\ref{lem:geo-graph-stability}
and the one-strip bound imply
\[
 \E R_i\le
 C(nL\varepsilon_n+L^2\varepsilon_n\sqrt d)
   \sum_{\tau\in\mathcal C_i}\P(\Omega_\tau\cap F_\tau)
 \le C(nL\varepsilon_n+L^2\varepsilon_n\sqrt d)Nq_+^L=o(v_n).
\]
Here the graph-stability lemma is conditioned only on the cycle source
vectors. The one-strip bound uses only each relevant source inner
product, so it applies on $\Omega_\tau$ without restrictions on the
remaining source vectors. Finally,
$nL\varepsilon_n=Ld^{-1/3}=O(1/\log d)=o(1)$ and
$L^2\varepsilon_n\sqrt d=L^2d^{1/6}/n=o(1)$.

On $\Omega$, $|\mathcal B_i|=D_i^F-R_i$. Markov's inequality therefore
gives
\[
 \P\{|\mathcal B_i|<v_n;\Omega\}
 \le\P\{D_i^F<3v_n/2;\Omega\}+\P\{R_i>v_n/2\}=o(1).
\]
Since $|\{\tau\in\mathcal B_i:\tau(i)=j\}|\le N_{ij}^F$, the second
required moment bound follows as well. All estimates are uniform in $i$.
\end{proof}

\subsection{Proof of Lemma~\ref{rotc-lem-likelihood}}
\label{app:rotation-likelihood}

We retain the laws $\mathbf P_\pi,\mathbf P_\rho,\mathbf Q$ from
\S\ref{rotc-subsec-converse}. Averaging over rotations gives a useful
likelihood formula when $d\ge C_0\sqrt n$. For $d\le2n$, the Haar moment
bounds in \S\ref{app:haar-tools} then suffice. For $d\ge n+4$, a harmonic
expansion gives the stronger permutation-sensitive estimate also used in
\S\ref{subsec:proof-restricted-replica}.

\subsubsection{The Gram likelihood after averaging over rotations}

Let $\mu_d$ be uniform probability measure on $\mathbb S^{d-1}$ and
recall its coordinate density $f_d$ from
\eqref{eq:spherical-coordinate-density}. For two unit directions with
inner product $t\in(-1,1)$, the corresponding projections of a uniform
point have joint density
\begin{equation}
 F_t(a,b)=\frac{d-2}{2\pi\sqrt{1-t^2}}
 \left(1-\frac{a^2+b^2-2tab}{1-t^2}\right)_+^{(d-4)/2}.
 \label{rotc-eq-two-projection-density}
\end{equation}
Indeed, their projections are $(x,tx+\sqrt{1-t^2}y)$, where $(x,y)$
has density $(d-2)(1-x^2-y^2)_+^{(d-4)/2}/(2\pi)$.
The change of variables has Jacobian $\sqrt{1-t^2}$.

For $d\ge5$ and $|\rho|<1$, write
$h_\rho(t)=F_t(\rho,\rho)/f_d(\rho)^2$, the kernel of $K_\rho^2$, where
$K_\rho$ is the latitude operator from \S\ref{app:spherical-harmonics}.
For $R\in O(d)$, put
\begin{equation}
 \begin{aligned}
 s_R(u)&=u^\top Ru,\qquad
 H(R)=\bigl(\E_{u\sim\mu_d}(1-s_R(u)^2)^{-1}\bigr)^{1/2},\\
 H_1(R)&=\E_{u\sim\mu_d}(1-s_R(u)^2)^{-1/2}\le H(R).
 \end{aligned}
 \label{rotc-eq-envelopes}
\end{equation}
The one-pair overlap is
\begin{equation}
 \begin{aligned}
 g_\rho(R)&=\E_{u\sim\mu_d}[h_\rho(s_R(u))]\\
 &=\frac{d-2}{2\pi f_d(\rho)^2}
 \E_{u\sim\mu_d}\left[
 \frac{\bigl(1-2\rho^2/(1+s_R(u))\bigr)_+^{(d-4)/2}}
 {\sqrt{1-s_R(u)^2}}\right].
 \end{aligned}
 \label{rotc-eq-exact-overlap}
\end{equation}
For $R\ne\pm I_d$, the directions with $|s_R(u)|=1$ lie in proper
eigenspaces and have spherical measure zero. The integrals above may
initially be infinite; the moment bounds below give the required
integrability under Haar measure.

\begin{lemma}
\label{rotc-lem-overlap-identity}
Let $d\ge5$ and $|\rho|<1$. If $\E_R[H_1(R)^n]<\infty$ for Haar
distributed $R\in O(d)$, then $\mathbf P_\rho$ has a density in
$L^2(\mathbf Q)$ and
\begin{equation}
 1+\chi^2(\mathbf P_\rho\|\mathbf Q)=\E_R[g_\rho(R)^n].
 \label{rotc-eq-overlap-identity}
\end{equation}
\end{lemma}

\begin{proof}
For $0<\epsilon<(1-|\rho|)/2$, define
\[
 I_\epsilon=[\rho-\epsilon,\rho+\epsilon],\qquad
 p_\epsilon=\int_{I_\epsilon}f_d(a)\,da,\qquad
 K_\epsilon(u,v)=p_\epsilon^{-1}\1\{\langle u,v\rangle\in I_\epsilon\}.
\]
Replace each exact latitude transition by $K_\epsilon$. Write
$L_{\id,\epsilon}$ for the resulting Gram likelihood and
$\Phi(u^A,u^B)=(\gram(u^A),\gram(u^B))$. Under independent clouds,
the conditional law given each Gram matrix is uniform on its
orthogonal orbit: two clouds have the same Gram matrix precisely when
an orthogonal transformation relates them. Averaging the cloud density
$\prod_iK_\epsilon(u_i^A,u_i^B)$ over the two independent orbits, and
then retaining their relative rotation, gives
\begin{equation}
 (L_{\id,\epsilon}\circ\Phi)(u^A,u^B)
 =\int_{O(d)}\prod_{i=1}^n K_\epsilon(u_i^A,Ru_i^B)\,dR.
 \label{rotc-eq-band-likelihood}
\end{equation}
The integrand is bounded, and the displayed average depends only on the
two Gram matrices. Equivalently, the formula follows by integrating
against an arbitrary bounded function of $\Phi$ and using rotation
invariance.

For two widths, set
$g_{\epsilon,\eta}(R)=\E_{u,v\sim\mu_d}
[K_\epsilon(u,v)K_\eta(u,Rv)]$.
Expanding the two rotation averages in
\eqref{rotc-eq-band-likelihood}, replacing their rotations by the relative
rotation, and integrating the independent pairs gives
\begin{equation}
 \langle L_{\id,\epsilon},L_{\id,\eta}\rangle_{L^2(\mathbf Q)}
 =\E_R[g_{\epsilon,\eta}(R)^n].
 \label{rotc-eq-mixed-band-identity}
\end{equation}
By \eqref{rotc-eq-two-projection-density},
\[
 g_{\epsilon,\eta}(R)=\frac1{p_\epsilon p_\eta}
 \E_u\left[\int_{I_\epsilon}\int_{I_\eta}
 F_{s_R(u)}(a,b)\,db\,da\right].
\]
Here $d,\rho$ are fixed while the widths tend to zero. The density
$f_d$ is continuous and positive near $\rho$, and, since $d\ge5$,
$F_t$ is continuous in $(a,b)$ with
$F_t(a,b)\le(d-2)/(2\pi\sqrt{1-t^2})$. Consequently, for all sufficiently
small widths,
\begin{equation}
 0\le g_{\epsilon,\eta}(R)\le C_{d,\rho}H_1(R),\qquad
 g_{\epsilon,\eta}(R)\longrightarrow g_\rho(R)
 \quad\text{for Haar almost every }R.
 \label{rotc-eq-band-domination}
\end{equation}
The convergence follows first by dominated convergence over $u$.
The assumption on $H_1$ then gives
$\E_R[g_{\epsilon,\eta}^n]\to\E_R[g_\rho^n]$.
Applying \eqref{rotc-eq-mixed-band-identity} to the three inner products
in $\|L_{\id,\epsilon}-L_{\id,\eta}\|_2^2$ proves that
$L_{\id,\epsilon}$ is Cauchy in $L^2(\mathbf Q)$. Its limit is nonnegative,
has integral one, and has squared norm $\E_R[g_\rho^n]$.

Finally, in the band model one can write
$u_i^B=a_i u_i^A+\sqrt{1-a_i^2}\,w_i$, where $w_i$ is uniform on the unit
sphere orthogonal to $u_i^A$ and $a_i$ has density
$f_d\1_{I_\epsilon}/p_\epsilon$. As $\epsilon\to0$, we have $a_i\to\rho$,
so the Gram laws converge weakly to $\mathbf P_\rho$. Their $L^2$
density convergence also gives convergence in total variation.
The limit density is therefore $L_{\id}$, proving the identity.
\end{proof}

\begin{lemma}
\label{rotc-lem-kernel-envelope}
There is an absolute constant $C$ such that, for $d\ge6$, $|\rho|\le1/4$
and $-1<t<1$,
\begin{equation}
 h_\rho(t)\le\frac{C}{\sqrt{1-t^2}}
 \exp\bigl((d-4)\rho^2t+Cd\rho^4\bigr).
 \label{rotc-eq-pointwise-log-bound}
\end{equation}
Moreover, for Haar almost every $R\in O(d)$,
\begin{equation}
 g_\rho(R)\le CH(R)
 \exp\Bigl(\Bigl(1-\frac4d\Bigr)\rho^2\Tr R+Cd\rho^4\Bigr).
 \label{rotc-eq-diagonal-envelope}
\end{equation}
\end{lemma}

\begin{proof}
Since $f_d(a)=f_d(0)(1-a^2)^{(d-3)/2}$,
\[
 h_\rho(t)=\frac{d-2}{2\pi f_d(0)^2\sqrt{1-t^2}}
 \frac{\bigl(1-2\rho^2/(1+t)\bigr)_+^{(d-4)/2}}
 {(1-\rho^2)^{d-3}}.
\]
The prefactor $(d-2)/(2\pi f_d(0)^2)$ is at most $(d-2)/(d-3)\le2$,
because
$f_d(0)^{-1}\le\int_{\mathbb R}e^{-(d-3)x^2/2}\,dx$.
If the numerator vanishes there is nothing to prove. Otherwise, use
$1/(1+t)\ge1-t$, $\log(1-x)\le-x$, and
$-\log(1-\rho^2)\le\rho^2+\rho^4$ to obtain
\[
 \frac{d-4}{2}\log\left(1-\frac{2\rho^2}{1+t}\right)
 -(d-3)\log(1-\rho^2)
 \le\rho^2+(d-4)\rho^2t+d\rho^4.
\]
This proves \eqref{rotc-eq-pointwise-log-bound}.

The function $s_R$ is $2$-Lipschitz on the sphere and has mean
$\Tr R/d$. The spherical logarithmic Sobolev inequality and its
exponential-moment consequence
\cite[\S7.3, p.~206, and Proposition~2.3]{Ledoux1999} give
\begin{equation}
 \E_u\exp\left(\lambda\left(s_R(u)-\frac{\Tr R}{d}\right)\right)
 \le\exp\left(\frac{2\lambda^2}{d-1}\right),
 \qquad\lambda\in\mathbb R.
 \label{rotc-eq-centered-quadratic-mgf}
\end{equation}
With $z=(d-4)\rho^2$, Cauchy--Schwarz and this bound yield
\[
\begin{aligned}
 \E_u\left[\frac{e^{zs_R(u)}}{\sqrt{1-s_R(u)^2}}\right]
 &\le H(R)\exp\left(\frac z d\Tr R+\frac{4z^2}{d-1}\right)\\
 &\le H(R)\exp\left(\Bigl(1-\frac4d\Bigr)\rho^2\Tr R+4d\rho^4\right).
\end{aligned}
\]
Together with \eqref{rotc-eq-pointwise-log-bound}, this proves
\eqref{rotc-eq-diagonal-envelope}.
\end{proof}

\subsubsection{A likelihood bound in linear dimension}

Let $\mathfrak O(\sigma)$ be the orbits of $\sigma$ on unordered pairs
$\{i,j\}$ with $i\ne j$, and let
$f(\sigma)=n\ov(\sigma,\id)$ be its number of fixed vertices.

\begin{proposition}
\label{prop:permutation-sensitive-gram}
If $d\ge n+4$ and $|\rho|\le1/4$, all the likelihoods $L_\pi$ belong to
$L^2(\mathbf Q)$ and, for every $\sigma\in\mathfrak S_n$,
\begin{equation}
 \E_{\mathbf Q}[L_{\id}L_\sigma]
 \le\exp\left(\frac{2n(n-1)}d\right)
 \prod_{O\in\mathfrak O(\sigma)}(1-\rho^{4|O|})^{-1}.
 \label{eq:edge-orbit-likelihood-bound}
\end{equation}
In particular,
\begin{equation}
 \log\E_{\mathbf Q}[L_{\id}L_\sigma]
 \le\frac{2n(n-1)}d+f(\sigma)^2\rho^4+n\rho^4+\frac{n^2}{2}\rho^8.
 \label{eq:fixed-vertex-likelihood-bound}
\end{equation}
If $n\rho^4\le\log n$, the last bound is at most
$Cn+C f(\sigma)^2\rho^4$ for an absolute constant $C$.
\end{proposition}

\begin{proof}
We first express the mixed likelihood moment through invariant
harmonics. Put $a_k=P_k^{(d)}(\rho)$, with the normalization from
\S\ref{app:spherical-harmonics}. Functions of a Gram matrix identify
with common-rotation invariant functions of its cloud. On the invariant
tensor harmonic space
$\bigl(\bigotimes_{i=1}^n\mathcal H_{\ell_i}\bigr)^{O(d)}$, the conditional
expectation operator associated with $\mathbf P_\rho$ acts by
$\prod_i a_{\ell_i}$.

For completeness, these spaces have a basis indexed by loopless
multigraphs with degree sequence $(\ell_i)$. The first fundamental
theorem for $O(d)$ \cite[Theorem~3.1]{LZ2012} says that invariant
polynomials are generated by the inner products. When $d\ge n$, these
generators are algebraically independent, since the Gram map of
unrestricted vectors contains the open cone of positive definite
$n\times n$ matrices. Applying Fischer decomposition in each vector
variable \cite[Theorem~1.3]{DaiXu2013Chapter} identifies their direct sum,
as a graded vector space with its vertex-permutation action, with the
quotient by the diagonal generators $\|u_i\|^2$. This quotient is the
free polynomial algebra in the off-diagonal inner products.
In taking the quotient, any coefficients in a
representation $\sum_i\|u_i\|^2F_i$ can be Haar-averaged, so its invariant
kernel is exactly the ideal generated by the diagonal generators.
Consequently, the harmonic projections of
$\prod_{i<j}\langle u_i,u_j\rangle^{k_{ij}}$ form the asserted basis,
and relabeling the vertices permutes this basis.

On any finite truncation by total harmonic degree, the trace of the
squared conditional expectation operator followed by relabeling by
$\sigma$ therefore equals the sum over basis multigraphs fixed by
$\sigma$. Passing to the limit gives
\begin{equation}
 \E_{\mathbf Q}[L_{\id}L_\sigma]
 =\sum_{\substack{G\text{ loopless multigraph}\\\sigma G=G}}
       \prod_{i=1}^n a_{\deg_G(i)}^2.
 \label{eq:invariant-multigraph-character}
\end{equation}
The following nonnegative majorant, applied first with $\sigma=\id$,
justifies this limit: finiteness makes the conditional expectation
operator Hilbert--Schmidt, its $L^2(\mathbf Q)$ kernel is the Gram
likelihood, and its square is trace class. Thus the argument does not
presuppose square integrability.

Let $Z,Z'$ be independent
$\operatorname{Beta}(1/2,(d-2)/2)$ variables, and set
\[
 X=\rho^2+(1-\rho^2)Z,\qquad
 X'=\rho^2+(1-\rho^2)Z',\qquad Y=\sqrt{XX'}.
\]
The Laplace representation \eqref{eq:zonal-laplace-representation}
and the triangle inequality give
$a_k^2\le(\E X^{k/2})^2=\E Y^k$.
Take independent copies $(Z_i,Z_i',Y_i)$ for the vertices.
In a multigraph fixed by $\sigma$, edge multiplicities are constant on
each orbit. Summing the corresponding geometric series yields
\begin{equation}
 \E_{\mathbf Q}[L_{\id}L_\sigma]
 \le\E\prod_{O\in\mathfrak O(\sigma)}
 \left(1-\prod_{\{i,j\}\in O}Y_iY_j\right)^{-1}.
 \label{eq:orbit-moment-majorant}
\end{equation}
This inequality may initially be read for finite harmonic truncations;
Tonelli's theorem gives the stated majorant for their limits.

For an orbit $O$ of size $s$, let $d_O(i)$ be its degree at vertex $i$.
Concavity of $x\mapsto\log(1-e^x)$ and
$1-xy\ge\sqrt{(1-x^2)(1-y^2)}$ imply
\[
 1-\prod_{\{i,j\}\in O}Y_iY_j
 \ge\prod_i(1-Y_i^{2s})^{d_O(i)/(2s)}.
\]
Since $X_i=(1-Z_i)\rho^2+Z_i$, convexity gives
$1-X_i^{2s}\ge(1-\rho^{4s})(1-Z_i)$. Applying the same two-variable
inequality to $X_i^s,(X_i')^s$ and using $\sum_i d_O(i)=2s$ gives
\begin{equation}
 1-\prod_{\{i,j\}\in O}Y_iY_j
 \ge(1-\rho^{4s})
 \prod_i[(1-Z_i)(1-Z_i')]^{d_O(i)/(4s)}.
 \label{eq:orbit-decoupling}
\end{equation}
Put $b_i=\sum_{O\in\mathfrak O(\sigma)}d_O(i)/(4|O|)$ and
$b=(d-2)/2$. The edge orbits partition the complete graph, so
$b_i\le(n-1)/4$ and $\sum_i b_i\le n(n-1)/4$.
Independence and the beta integral now give
\[
 \E_{\mathbf Q}[L_{\id}L_\sigma]
 \le\prod_{O\in\mathfrak O(\sigma)}(1-\rho^{4|O|})^{-1}
 \prod_i\left[\frac{\mathrm B(1/2,b-b_i)}{\mathrm B(1/2,b)}\right]^2.
\]
Here $\mathrm B$ is the beta function. Since $d\ge n+4$,
$b-b_i\ge d/4\ge1$. Writing $\psi=(\log\Gamma)'$ and using
$\psi'(t)=\sum_{k\ge0}(t+k)^{-2}\le2/t$ for $t\ge1$, we obtain
\[
 \log\frac{\mathrm B(1/2,b-b_i)}{\mathrm B(1/2,b)}
 =\int_{b-b_i}^{b}\bigl(\psi(t+1/2)-\psi(t)\bigr)\,dt
 \le\frac{4b_i}{d}.
\]
The logarithm of the product of beta ratios is therefore at most
$8\sum_i b_i/d\le2n(n-1)/d$, proving
\eqref{eq:edge-orbit-likelihood-bound} and the required convergence.

Finally, an edge is fixed by $\sigma$ when both endpoints are fixed or
the endpoints form a transposition. There are at most
$f(\sigma)^2/2+n/2$ such edges, and at most $n^2/4$ other edge orbits,
each of size at least two. The inequalities
$-\log(1-\rho^4)\le2\rho^4$ and
$-\log(1-\rho^{4s})\le2\rho^8$ for $s\ge2$ prove
\eqref{eq:fixed-vertex-likelihood-bound}. Under $n\rho^4\le\log n$,
the remaining terms are $O(n)$.
\end{proof}

\subsubsection{Completion of the proof}

\begin{proof}[Proof of Lemma~\ref{rotc-lem-likelihood}]
Choose $C_0\ge7$ sufficiently large for
Lemma~\ref{rotc-lem-envelope-moments}. For $C_0\sqrt n\le d\le2n$,
that lemma and $H_1\le H$ justify
\eqref{rotc-eq-overlap-identity}. By
\eqref{rotc-eq-diagonal-envelope}, Cauchy--Schwarz, and
Lemma~\ref{rotc-lem-trace-mgf},
\begin{align*}
 1+\chi^2(\mathbf P_\rho\Vert\mathbf Q)
 &=\E_R[g_\rho(R)^n]\\
 &\le C^n e^{Cnd\rho^4}
    \bigl(\E_R H(R)^{2n}\bigr)^{1/2}
    \bigl(\E_R e^{2n(1-4/d)\rho^2\Tr R}\bigr)^{1/2}
 \le e^{Cn+Cn^2\rho^4}.
\end{align*}
For $d\ge n+4$, apply
\eqref{eq:edge-orbit-likelihood-bound} with $\sigma=\id$:
\[
 \log\bigl(1+\chi^2(\mathbf P_\rho\Vert\mathbf Q)\bigr)
 \le\frac{2n(n-1)}d+\binom n2\log\frac1{1-\rho^4}
 \le2n+n^2\rho^4.
\]
For $n\ge4$, the two ranges cover all $d\ge C_0\sqrt n$.
For $n=2,3$, the choice $C_0\ge7$ gives $d\ge n+4$ directly.
This proves the lemma.
\end{proof}

\subsection{Proof of Lemma~\ref{lem:restricted-replica}}
\label{subsec:proof-restricted-replica}

Let $\mu_d$ be uniform probability measure on $\mathbb S^{d-1}$,
and let $K_\rho$ be the latitude averaging operator from
Lemma~\ref{lem:spherical-harmonic-calculus}. It is a self-adjoint
Markov contraction on $L^2(\mu_d)$ and commutes with rotations.
For $R\in O(d)$, write $(U_RF)(u)=F(R^{-1}u)$.
The kernel of $K_\rho^2$ is $h_\rho(\langle u,v\rangle)$, where
\[
 h_\rho(t)=\frac{F_t(\rho,\rho)}{f_d(\rho)^2},
\]
with $f_d$ and $F_t$ as in
\eqref{eq:spherical-coordinate-density} and
\eqref{rotc-eq-two-projection-density}.
We first record the two consequences of this representation that we need.

\begin{lemma}
\label{lem:mixed-cycle-identity}
There is an absolute constant $C_0$ such that the following holds when
$d\ge C_0\sqrt n$ and $|\rho|\le1/4$.
For $\sigma\in\mathfrak S_n$, let $c_\ell(\sigma)$ be its number of
cycles of length $\ell$. Then
\[
 \E_{\mathbf Q}[L_{\id}L_\sigma]
 =\E_R\prod_{\ell\ge1}g_\ell(R)^{c_\ell(\sigma)},
\]
where $R$ is Haar distributed on $O(d)$,
\[
 g_1(R)=g_\rho(R),\qquad
 g_\ell(R)=\Tr(K_\rho^{2\ell}U_{R^\ell})\quad(\ell\ge2).
\]
Here $g_\rho$ is defined in \eqref{rotc-eq-exact-overlap}; all factors
are nonnegative, and the traces for $\ell\ge2$ are trace-class traces.
\end{lemma}

\begin{proof}
Use the normalized band kernel
\[
 K_\epsilon(u,v)=
 \frac{\1\{\langle u,v\rangle\in[\rho-\epsilon,\rho+\epsilon]\}}
 {\int_{\rho-\epsilon}^{\rho+\epsilon}f_d(t)\,dt}
\]
from the proof of Lemma~\ref{rotc-lem-overlap-identity}.
Evaluate the corresponding Gram likelihood $L_{\pi,\epsilon}$ on
the Gram matrices of two independent clouds
$(u_i^A)_{i\le n},(u_i^B)_{i\le n}$, which represent $\mathbf Q$.
Averaging over the target rotation gives
\[
 L_{\pi,\epsilon}
 =\int_{O(d)}\prod_{i=1}^n
       K_\epsilon(u_i^A,Ru_{\pi(i)}^B)\,dR,
\]
Expand the product of two likelihoods, use rotation invariance to keep
only their relative rotation, and integrate each source vector.
The remaining kernel is $K_\epsilon^2U_R$.
Integrating separately around each permutation cycle yields
\[
 \E_{\mathbf Q}[L_{\id,\epsilon}L_{\sigma,\epsilon}]
 =\E_R\prod_{\ell\ge1}
   \Tr(K_\epsilon^{2\ell}U_{R^\ell})^{c_\ell(\sigma)}.
\]
This identity involves bounded kernels, so Fubini's theorem applies;
the cycle integrals also show that every factor is nonnegative.

For completeness, the passage to the exact latitude is as follows.
The kernel $h_\epsilon(t)$ of $K_\epsilon^2$ converges to $h_\rho(t)$
almost everywhere and, for fixed $d,\rho$ and sufficiently small
$\epsilon$, satisfies
\[
 h_\epsilon(t)\le C_{d,\rho}(1-t^2)^{-1/2}.
\]
This follows directly from the two-projection density
\eqref{rotc-eq-two-projection-density}.
The square of this majorant is integrable against $f_d(t)\,dt$ for
$d\ge6$. Thus $K_\epsilon^2\to K_\rho^2$ in Hilbert--Schmidt norm.
Since these operators are contractions, their powers
$K_\epsilon^{2\ell}$ converge in trace norm for every $\ell\ge2$,
and the corresponding rotated traces converge uniformly in $R$.
Moreover, for $\ell\ge2$ their absolute values are at most
$\|K_\epsilon^2\|_{\mathrm{HS}}^2=O_{d,\rho}(1)$, uniformly in
$\epsilon$.
For $\ell=1$, the rotated-diagonal integral converges almost everywhere
to $g_\rho(R)$ and is bounded by $C_{d,\rho}H_1(R)$, as in
\eqref{rotc-eq-band-domination}.
Lemma~\ref{rotc-lem-envelope-moments} and $H_1\le H$ imply
$\E_RH_1(R)^n<\infty$ after enlarging $C_0$.
Since $H_1\ge1$, the entire cycle product is bounded by a constant
depending on $d,\rho,n$ times $H_1^n$. Dominated convergence therefore
applies.
Finally, Lemma~\ref{rotc-lem-overlap-identity} gives
$L_{\id,\epsilon}\to L_{\id}$ in $L^2(\mathbf Q)$; target relabeling
gives the same convergence for $L_{\sigma,\epsilon}$.
Their mixed moments converge as well, proving the identity.
\end{proof}

\begin{lemma}
\label{lem:latitude-fourth-moment}
For $d\ge6$ and $|\rho|\le1/4$,
\[
 \Tr(K_\rho^4)\le C\exp(Cd\rho^4).
\]
Consequently, $0\le g_\ell(R)\le C\exp(Cd\rho^4)$ for every
$\ell\ge2$ and every $R\in O(d)$.
\end{lemma}

\begin{proof}
The pointwise bound \eqref{rotc-eq-pointwise-log-bound} gives
\[
 h_\rho(t)\le\frac{C}{\sqrt{1-t^2}}
     \exp\bigl((d-4)\rho^2t+Cd\rho^4\bigr).
\]
Since $f_d(t)/(1-t^2)=(d-2)f_{d-2}(t)/(d-3)$, it follows that
\[
 \Tr(K_\rho^4)=\int_{-1}^1h_\rho(t)^2f_d(t)\,dt
 \le C e^{Cd\rho^4}
       \E\exp\bigl(2(d-4)\rho^2Z\bigr)
 \le C e^{Cd\rho^4},
\]
where $Z$ is a coordinate of a uniform point on $\mathbb S^{d-3}$.
The last inequality uses
$\E e^{sZ}\le\exp(s^2/(2(d-2)))$, obtained by expanding the
exponential and applying \eqref{eq:spherical-coordinate-moments}.
As $K_\rho$ is self-adjoint and contractive,
$\|K_\rho^{2\ell}\|_1\le\Tr(K_\rho^4)$ for $\ell\ge2$.
The trace inequality for the unitary $U_{R^\ell}$ proves the claim.
\end{proof}

\begin{proof}[Proof of Lemma~\ref{lem:restricted-replica}]
First suppose $C_0\sqrt n\le d\le2n$.
Put $w=C\exp(Cd\rho^4)\ge1$, with the constant from
Lemma~\ref{lem:latitude-fourth-moment}.
If $\sigma$ has $f$ fixed vertices and $J$ other cycles, the preceding
two lemmas imply
\begin{equation}\label{eq:moderate-crossmoment}
 \E_{\mathbf Q}[L_{\id}L_\sigma]
 \le w^J\E_R[g_\rho(R)^f]
 =w^J\bigl(1+\chi^2(\mathbf P_{\rho,f}\Vert\mathbf Q_f)\bigr).
\end{equation}
For $f\ge2$, the equality is the overlap identity
\eqref{rotc-eq-overlap-identity} with sample size $f$; for $f=1$ both
Gram matrices equal $(1)$ and the moment is one. We use the same
convention for $f=0$.

Write $m=n-f$ and $H_n=\sum_{j=1}^n1/j$.
The total weight $w^{\#\text{cycles}}$ of all permutations on $m$
vertices equals $w(w+1)\cdots(w+m-1)$: insertion of the last vertex
either creates a cycle of weight $w$ or uses one of $m-1$ existing
positions. The weighted count of derangements is no larger, so
\[
 \frac1{n!}\sum_{\sigma:c_1(\sigma)=f}w^{J(\sigma)}
 \le\frac1{f!}\prod_{j=1}^{m}\left(1+\frac{w-1}{j}\right)
 \le\frac{e^{wH_n}}{f!}.
\]
The empty product is one when $m=0$. Substituting into
\eqref{eq:restricted-relative-permutation} proves the reduction
\begin{equation}\label{eq:moderate-restricted-moment}
 S_\delta\le e^{wH_n}
 \sum_{f=\lceil\delta n\rceil}^{n}
 \frac{1+\chi^2(\mathbf P_{\rho,f}\Vert\mathbf Q_f)}{f!}.
\end{equation}
If $n\rho^4\le c\log n$ with an absolute $c>0$ small enough, then
$w\le Cn^{1/4}$ because $d\le2n$. Thus $wH_n\le Cn$.
Lemma~\ref{rotc-lem-likelihood}, applied with sample size $f$, now gives
\[
 S_\delta\le e^{Cn}
 \sum_{f=\lceil\delta n\rceil}^{n}
 \frac{\exp(Cf^2\rho^4)}{f!}.
\]

For $d\ge n+4$, Proposition~\ref{prop:permutation-sensitive-gram}
gives instead
\[
 \E_{\mathbf Q}[L_{\id}L_\sigma]
 \le\exp\!\left\{
 \frac{2n(n-1)}d+f^2\rho^4+n\rho^4+\frac{n^2}2\rho^8\right\}
 \le e^{Cn+f^2\rho^4}.
\]
Here $n\rho^4\le c\log n$ bounds the terms independent of $f$ by
$Cn$. A uniform permutation has exactly $f$ fixed vertices with
probability at most $1/f!$, so summing this inequality gives the same
bound for $S_\delta$. The two ranges cover all $d\ge C_0\sqrt n$
after increasing $C_0$ if necessary.
\end{proof}

\section{Technical tools}\label{app:technical}\label{app:technical-preliminaries}

This appendix collects the external concentration and harmonic-analysis results used in the proofs. We state them in the required normalizations and cite their sources directly. The final subsection proves the additional Haar envelope estimate needed for the Gram likelihood.

\subsection{Standard concentration bounds}
\label{sec:preliminaries}\label{sec:geometric-preliminaries}

Conditioning on the latent vectors often
leaves sums of independent bounded variables. Their exponential
moments are controlled by Hoeffding's lemma (see, e.g., \cite[Lemma~2.2]{BoucheronLugosiMassart2013}).

\begin{lemma}
\label{lem:bounded-mgf}
If $a\le X\le b$ almost surely, then, for every $t\in\R$,
\begin{equation}
 \log\E[\exp(t(X-\E[X]))]\le\frac{t^2(b-a)^2}{8}.
 \label{eq:bounded-mgf}
\end{equation}
\end{lemma}

We also need concentration for functions of a whole cloud, often
conditionally on the other cloud. Let $d\ge3$, $m\ge1$ and $r>0$, and
let $Z_1,\ldots,Z_m$ be independent and uniform on $rS^{d-1}$. The
product Euclidean distance is the square root of the sum of the
squared distances of the coordinates. The following bound is the
spherical logarithmic Sobolev inequality, after scaling and
tensorization; see \cite[\S7.3, p.~206, and Propositions~2.2--2.3]{Ledoux1999}.

\begin{lemma}
\label{lem:spherical-concentration}
For the independent uniform vectors $Z_1,\ldots,Z_m\in rS^{d-1}$ with
$d\ge3$, $m\ge1$ and $r>0$, every function $F$ that is $L$-Lipschitz
in the product Euclidean distance, with $L>0$, and every $t>0$,
\begin{equation}
 \P[|F(Z_1,\ldots,Z_m)-\E[F(Z_1,\ldots,Z_m)]|\ge t]
 \le2\exp\Big(-\frac{(d-1)t^2}{2r^2L^2}\Big).
 \label{eq:spherical-concentration}
\end{equation}
\end{lemma}

For spheres of radius $\sqrt d$, Lemma~\ref{lem:spherical-concentration}
gives a variance proxy of order $L^2$; for unit spheres it gives a
proxy of order $L^2/d$. When a Lipschitz estimate holds only on a good event, we apply
the lemma to a McShane extension \cite{McShane1934} and add the probability of the
exceptional event; the difference between the means of the function
and of its extension is bounded where the lemma is used.

Several edges can depend on projections of the same random direction.
The next inequality controls this dependence through the directions of
projection. Fix unit vectors $u_1,\ldots,u_m$ in a nonzero Euclidean
space $E$, with $m\ge1$, let $U$ be uniform on the unit sphere of $E$,
and let $S=\|\sum_{j=1}^m u_ju_j^\top\|_{\op}$. Allowing a general
space $E$ is needed after conditioning on a source vector, when the
remaining randomness is uniform on the unit sphere of its orthogonal
complement.

\begin{lemma}
\label{lem:spherical-product}
For $u_1,\ldots,u_m$, $U$ and $S$ as just defined, and nonnegative
measurable functions $f_j:[-1,1]\to[0,\infty]$,
\begin{equation}
 \E\Big[\prod_{j=1}^m f_j(\langle u_j,U\rangle)\Big]
 \le\prod_{j=1}^m
 \Big(\E[f_j(\langle u_j,U\rangle)^{2S}]\Big)^{1/(2S)}.
 \label{eq:spherical-product}
\end{equation}
\end{lemma}

Suppose first that $\dim E\ge2$. The lines $E_j=\operatorname{span}(u_j)$ with
weights $1/S$ form a geometric configuration in the sense of
\cite[Definition~1]{BCM2006}. Since $S^{-1}\sum_ju_ju_j^\top\preceq I_E$, its
configuration constant $\kappa$ satisfies $\kappa\le2$ by the remark after
\cite[Corollary~5]{BCM2006}. We apply \cite[Theorem~3]{BCM2006} to the
functions $x\mapsto f_j(\langle u_j,x\rangle)^{\kappa S}$, which depend only
on $E_j$, with exponents $1/(\kappa S)$. For unbounded $f_j$, we first truncate
and then use monotone convergence. This bounds the left side of
\eqref{eq:spherical-product} by
$\prod_j(\E[f_j(\langle u_j,U\rangle)^{\kappa S}])^{1/(\kappa S)}$. Since
$\kappa S\le2S$ and $L^q$ norms under a probability measure increase in $q$,
this gives \eqref{eq:spherical-product}. If $\dim E=1$, then $S=m$, and the
claim follows from H\"older's inequality and the same monotonicity.

\subsection{Spherical harmonics}
\label{app:spherical-harmonics}

Throughout this subsection, $d\ge3$ and $\mu$ is the uniform probability measure on $\mathbb S^{d-1}$.
Let $\mathcal H_\ell$ be the space of restrictions to $\mathbb S^{d-1}$ of homogeneous harmonic
polynomials of degree $\ell$ on $\R^d$, and let $D_\ell=\dim\mathcal H_\ell$. Let $P_\ell^{(d)}$
be the zonal polynomial, that is, the polynomial with $P_\ell^{(d)}(1)=1$ such that
$v\mapsto P_\ell^{(d)}(\langle u,v\rangle)$ lies in $\mathcal H_\ell$ for every $u\in \mathbb S^{d-1}$; it
is the normalized Gegenbauer polynomial; see \cite[Theorem~2.6]{DaiXu2013Chapter}. For real
$b\in L^2((-1,1),f_d(t)dt)$, define
\[
 T_bF(u)=\int b(\langle u,v\rangle)F(v)\mu(dv),
 \quad
 \lambda_\ell(b)=\int_{-1}^1b(t)P_\ell^{(d)}(t)f_d(t)dt.
\]
For $|\rho|\le1$, let $K_\rho F(u)$ be the average of $F$ over the latitude
$\{v:\langle u,v\rangle=\rho\}$ with respect to its uniform probability measure; for $\rho=\pm1$
the latitude is the single point $\pm u$.

\begin{lemma}
\label{lem:spherical-harmonic-calculus}
Let $d\ge3$. Then
\begin{equation}
 L^2(\mu)=\widehat\bigoplus_{\ell\ge0}\mathcal H_\ell,
 \quad D_\ell=\binom{d+\ell-1}{\ell}-\binom{d+\ell-3}{\ell-2},
 \label{eq:spherical-harmonic-decomposition}
\end{equation}
where the sum is orthogonal and a binomial coefficient with negative lower index is zero.
For every real orthonormal basis $(Y_{\ell,a})_{a\le D_\ell}$ of $\mathcal H_\ell$,
\begin{equation}
 \sum_{a=1}^{D_\ell}Y_{\ell,a}(u)Y_{\ell,a}(v)
       =D_\ell P_\ell^{(d)}(\langle u,v\rangle).
 \label{eq:spherical-addition-formula}
\end{equation}
Moreover, $T_b|_{\mathcal H_\ell}=\lambda_\ell(b)I$,
$K_\rho|_{\mathcal H_\ell}=P_\ell^{(d)}(\rho)I$, and
\begin{equation}
 \int_{-1}^1b(t)^2f_d(t)dt
       =\sum_{\ell\ge0}D_\ell\lambda_\ell(b)^2.
 \label{eq:spherical-multiplier-parseval}
\end{equation}
\end{lemma}

The orthogonal decomposition and dimension formula are
\cite[Theorems~1.2--1.3 and Corollary~1.4]{DaiXu2013Chapter};
the addition formula and the multiplier formula are
\cite[Theorems~2.6 and~2.9, Eq.~(2.8)]{DaiXu2013Chapter}.
The latitude identity follows from the same Funk--Hecke formula by
approximating the point mass at $\rho$ with normalized latitude bands
(and by continuity at $\rho=\pm1$).
The final identity is Parseval's identity in this normalization.

The next identities bound the multipliers $P_\ell^{(d)}(s)$ of band kernels and of the latitude
average $K_\rho$, which is the conditional law of a target vector given its source vector in our
model. For a random variable $S$, let
$\|S\|_{L^r}=(\E[|S|^r])^{1/r}$.

\begin{lemma}
\label{lem:zonal-coordinate-identities}
Let $d\ge3$. If $T$ is a coordinate of a uniform point on $\mathbb S^{d-2}$, then
\begin{equation}
 P_\ell^{(d)}(t)=\E[(t+\mathrm i\sqrt{1-t^2}T)^\ell],
 \quad -1\le t\le1,\quad\ell\ge0.
 \label{eq:zonal-laplace-representation}
\end{equation}
For a coordinate $S$ of a uniform point on $\mathbb S^{d-1}$,
\begin{equation}
 \E[S^{2j}]=\frac{(2j-1)!!}{d(d+2)\cdots(d+2j-2)},\quad j\ge1,
 \label{eq:spherical-coordinate-moments}
\end{equation}
and $\|S\|_{L^r}\le\sqrt{2r/d}$ for all real $r\ge2$.
\end{lemma}

The Laplace representation \eqref{eq:zonal-laplace-representation}
follows from \cite[Theorem~6.7.4]{AAR1999}
with $\alpha=(d-3)/2$, and the coordinate moment formula is
\cite[Proposition~2.5]{Meckes2019}, after rescaling to the unit sphere.
For the last bound, choose an integer $j$ with $r\le2j<r+2$ and use
$\|S\|_{L^r}\le\|S\|_{L^{2j}}\le\sqrt{2j/d}\le\sqrt{2r/d}$.

\subsection{Matrix and quadratic form bounds}
\label{app:matrix-tools}

For operators $A,B$, we write $A\preceq B$ if $B-A$ is positive semidefinite. The first bound
controls sums of independent positive operators, possibly on an infinite dimensional Hilbert space.

\begin{lemma}\label{rig-psd}
Let $Z_1,\ldots,Z_N$ be independent identically distributed random positive operators on a
separable Hilbert space with $0\preceq Z_j\preceq bI$ for some $b>0$, and suppose that
$M=\E[Z_j]$ has finite trace. For $0<\eta<1$, with probability at least $1-\eta$,
\begin{equation}\label{rig-psd-bound}
 \Big\|\sum_jZ_j\Big\|_{\op}
 \le (e-1)N\|M\|_{\op}+
 b\log\Big(1+\frac{(e-1)N\Tr M}{b\eta}\Big).
\end{equation}
If the Hilbert space has finite dimension $q$, then the simpler bound
\begin{equation}\label{rig-psd-finite}
 \Big\|\sum_jZ_j\Big\|_{\op}
 \le (e-1)\Big\|\sum_j\E[Z_j]\Big\|_{\op}+b\log(q/\eta)
\end{equation}
holds with probability at least $1-\eta$ for independent random operators with
$0\preceq Z_j\preceq bI$, $b>0$, which need not be identically distributed.
\end{lemma}

The finite-dimensional estimate \eqref{rig-psd-finite} is the matrix Chernoff bound of
\cite[Theorem~5.1.1 and \S5.4]{Tropp2015}, with exponential parameter $1/b$.
For \eqref{rig-psd-bound}, use the generalized matrix Laplace bound in
\cite[Proposition~7.4.1 and Eq.~(7.6.1)]{Tropp2015}, in the form
\[
 \P\Big[\Big\|\sum_jZ_j\Big\|_{\op}>t\Big]
 \le \frac{\Tr\big(\exp((e-1)NM/b)-I\big)}{e^{t/b}-1}.
\]
The displayed threshold follows from
$\Tr(e^A-I)\le(\Tr A)e^{\|A\|_{\op}}$ for positive trace-class $A$.
For a separable Hilbert space, apply the same bound to increasing finite-rank
compressions; their norms increase to the operator norm, while their mean traces
and mean norms are bounded by $\Tr M$ and $\|M\|_{\op}$.

The second bound is used for the centered score of the quadratic assignment in the proof of
Lemma~\ref{lem:reference-score-gap}. It requires independence between the rows of a random matrix and
allows dependence between the coordinates within each row. For random vectors
$Z_1,\ldots,Z_N\in\R^d$, let $Z$ be the $N\times d$ matrix with rows $Z_i^\top$. For a symmetric
$N\times N$ matrix $C$ and an $N\times d$ matrix $\mu$, define
\begin{equation}
 W=\langle C,(\mu+Z)(\mu+Z)^\top-\mu\mu^\top\rangle.
 \label{appD-eq-quadratic-score}
\end{equation}

\begin{lemma}
\label{itu-lem-block-hw}
Let $K>0$, and let $Z_1,\ldots,Z_N\in\R^d$ be independent centered random vectors with
\[
 \E[\exp(\langle a,Z_i\rangle)]\le\exp(K^2\|a\|^2/2)
 \quad\text{for every }a\in\R^d.
\]
Let $C$ be a deterministic symmetric $N\times N$ matrix with zero diagonal, let $\mu$ be a
deterministic $N\times d$ matrix, and let $W$ be given by \eqref{appD-eq-quadratic-score}. There is
an absolute constant $c>0$ such that, if $C\ne0$, every $t>0$ satisfies
\[
 \P[|W|\ge t]
 \le2\exp\Big(-c\min\Big\{
 \frac{t^2}{K^4d\|C\|_{\mathrm{F}}^2+K^2\|C\mu\|_{\mathrm{F}}^2},
 \frac{t}{K^2\|C\|_{\op}}\Big\}\Big).
\]
If $C=0$, then $W=0$.
\end{lemma}

This is a direct consequence of the Hilbert-space Hanson--Wright inequality
\cite[Proposition~2.5]{ChenYang2021}. To identify the parameters, write
\[
 W=2\langle C\mu,Z\rangle+
 \sum_{i\ne j}C_{ij}\langle Z_i,Z_j\rangle.
\]
Apply that proposition with Hilbert space $\R^d$, covariance proxy $I_d$, and
sub-Gaussian parameter at most $K$; the two operator norms of the proxy are
$\|I_d\|_{\mathrm{F}}^2=d$ and $\|I_d\|_{\op}=1$.
The linear term is sub-Gaussian with variance proxy
$4K^2\|C\mu\|_{\mathrm{F}}^2$ by independence. Combining the two tail bounds and adjusting
the absolute constant gives the stated form. The zero diagonal is essential:
no concentration assumption on the individual squared row norms is needed.

\subsection{Haar moments}
\label{app:haar-tools}

All Haar measures have total mass one. We use a standard trace-moment
bound and then prove the envelope estimate needed by the rotation argument.

\begin{lemma}
\label{rotc-lem-trace-mgf}
For Haar $R\in O(d)$, every $d\ge1$, and every real $\lambda$,
\begin{equation}
 \E_R[e^{\lambda\Tr R}]\le e^{\lambda^2/2}.
 \label{rotc-eq-trace-mgf}
\end{equation}
For $\lambda\ge0$, also
$\E_R[e^{\lambda|\Tr R|}]\le2e^{\lambda^2/2}$.
\end{lemma}

The first bound is the exponential-moment form of the Haar trace-moment
inequality in \cite[Theorem~3.16(2)]{Meckes2019}: odd moments vanish and
$\E[(\Tr R)^{2j}]\le(2j-1)!!$ for every $j\ge0$ and every $d\ge1$.
The absolute-value version uses $e^{\lambda|x|}\le e^{\lambda x}+e^{-\lambda x}$.

Recall from \eqref{rotc-eq-envelopes} that
$H(R)^2=\E_u[(1-s_R(u)^2)^{-1}]$, where $s_R(u)=u^\top Ru$
and $u$ is uniform on $\mathbb S^{d-1}$, independently of $R$.
A block with disjoint row and column sets controls both $R-I_d$ and
$R+I_d$. The matrix beta law of its Gram matrix gives the required tail.

\begin{lemma}
\label{rotc-lem-envelope-moments}
There are absolute constants $c,C,d_0>0$ such that, for Haar
$R\in O(d)$ with $d\ge d_0$ and every $x>0$,
\begin{equation}
 \P[H(R)>x]\le\min\{1,(C/x)^{cd^2}\}.
 \label{rotc-eq-envelope-tail}
\end{equation}
In particular, there are absolute constants $C_0,C_1$ such that,
for every $n\ge1$,
\begin{equation}
 d\ge C_0\sqrt n\Longrightarrow
 \E_R[H(R)^{2n}]\le C_1^{2n}.
 \label{rotc-eq-envelope-moment}
\end{equation}
\end{lemma}

\begin{proof}
We may take $d_0=128$.
Let $m=\lfloor3d/4\rfloor$, $k=\lfloor d/8\rfloor$,
$h=\lceil k/2\rceil$, and $r=k-h+1$.
Fix disjoint sets $I,J\subseteq[d]$ of sizes $m,k$.
Let $M=R_{I,J}$ and $s=\lambda_h(M)$, with singular values in decreasing order.
In this proof, $I_d$ denotes the identity matrix.
Since $\|(R\mp I_d)u\|^2=2(1\mp u^\top Ru)$ and
$1/(2(1-x))+1/(2(1+x))=1/(1-x^2)$,
\begin{equation}
 H(R)^2=\E_u[\|(R-I_d)u\|^{-2}]
       +\E_u[\|(R+I_d)u\|^{-2}].
 \label{rotc-eq-two-sign-inverse}
\end{equation}
For either $T=R\mp I_d$, we have $T_{I,J}=M$ because $I\cap J=\emptyset$.
The variational characterization of singular values gives $\lambda_h(T)\ge s$.
If $P$ projects onto the top $h$ right singular vectors of $T$, then
$\|Tu\|\ge s\|Pu\|$.
Moreover, $\|Pu\|^2\sim\operatorname{Beta}(h/2,(d-h)/2)$.
Integrating its density gives
$\E_u[\|Pu\|^{-2}]=(d-2)/(h-2)\le32$, since $h\ge(d-7)/16$ and $d\ge128$.
Thus \eqref{rotc-eq-two-sign-inverse} implies $H(R)^2\le64/s^2$, that is,
\begin{equation}
 H(R)\le8/s,
 \label{rotc-eq-block-controls-envelope}
\end{equation}
with the right side interpreted as $+\infty$ when $s=0$.

For Haar $R$, the matrix $B=M^\top M$ has the matrix beta law
$\mathrm B(m,d-m;I_k)$
(see, e.g., \cite[Lemma~2.12 and Eq.~(2.8)]{Meckes2019}).
Since $m-2k\ge k$ and $d-m\ge k$, multiplying its density by
$\det(B)^{-k}$ replaces the first parameter $m$ by $m-2k$.
Taking the ratio of the normalizing constants and using
$\Gamma(a)/\Gamma(a-k)=\prod_{\ell=1}^k(a-\ell)$ gives
\[
 \E[\det(B)^{-k}]
 =\prod_{j=1}^k\prod_{\ell=1}^k
   \frac{d-j+1-2\ell}{m-j+1-2\ell}
 \le3^{k^2}.
\]
Indeed, every denominator is at least
$m-3k+1\ge3d/8$, and every numerator is at most $d$.
All singular values of $M$ are at most one.
On $\{s\le t\}$, at least $r$ of them are at most $t$, so
$\det(B)\le t^{2r}$.
Markov's inequality and $2r\ge k$ yield, for every $t>0$,
\begin{equation}
 \P[s\le t]\le3^{k^2}t^{2kr}\le(3t)^{2kr}.
 \label{rotc-eq-block-small-ball}
\end{equation}
Here $2kr\ge k^2\ge d^2/128$.
For $t\le1/3$, \eqref{rotc-eq-block-small-ball} is at most
$(3t)^{d^2/128}$. For $t>1/3$, we use the bound one.
Combining this with \eqref{rotc-eq-block-controls-envelope} proves
\eqref{rotc-eq-envelope-tail} with $c=1/128$ and $C=24$.

Let $\alpha=cd^2$.
Integrating \eqref{rotc-eq-envelope-tail} gives
$\E[H(R)^q]\le C^q\alpha/(\alpha-q)$ for $0<q<\alpha$.
Choose $C_0$ large enough that $d\ge C_0\sqrt n$ implies
$d\ge d_0$ and $2n\le\alpha/2$.
Then $\E_R[H(R)^{2n}]\le2C^{2n}\le(2C)^{2n}$,
which proves \eqref{rotc-eq-envelope-moment}.
\end{proof}

\end{document}